\documentclass[11pt,letterpaper,reqno]{amsart}
\usepackage[margin=1.05in]{geometry}
\usepackage[T1]{fontenc}
\usepackage{lmodern}
\usepackage[expansion=false]{microtype}
\usepackage{amssymb,mathtools}
\usepackage{longtable,booktabs,tabularx}
\usepackage{xcolor}
\usepackage[colorlinks=true,linkcolor=blue!60!black,citecolor=blue!60!black,urlcolor=blue!60!black,hypertexnames=false,linktoc=all]{hyperref}
\hypersetup{
  pdftitle={High-Dimensional Moderate Deviations and Gaussian Bootstrap over Rectangles},
  pdfauthor={Victor Chernozhukov and Denis Chetverikov}
}

\makeatletter
\@namedef{subjclassname@2020}{\textup{2020} Mathematics Subject Classification}
\makeatother

\newcommand{\Pp}{\mathbb P}
\newcommand{\E}{\mathbb E}
\newcommand{\R}{\mathbb R}
\newcommand{\phib}{\overline\Phi}
\newcommand{\norm}[1]{\left\lVert#1\right\rVert}

\numberwithin{equation}{section}
\allowdisplaybreaks[2]
\theoremstyle{plain}
\newtheorem{theorem}{Theorem}[section]
\newtheorem{proposition}[theorem]{Proposition}
\newtheorem{corollary}[theorem]{Corollary}
\newtheorem{lemma}[theorem]{Lemma}

\theoremstyle{remark}
\newtheorem{remark}[theorem]{Remark}

\begin{document}

\title[High-Dimensional Moderate Deviations over Rectangles]{High-Dimensional Moderate Deviations and Gaussian Bootstrap over Rectangles}
\author{Victor Chernozhukov}
\author{Denis Chetverikov}
\thanks{This paper was developed in collaboration with AI systems Neon, Astra, and Sol.
The human authors assume full responsibility for the content of this paper.
The Lean verification code for the first version is at \url{https://github.com/VC2015/moderate-deviations-rectangles}.}
\date{December 6, 2026. Revised December 12, 2026}

\begin{abstract}
In this paper, we establish Cram\'er-type relative Gaussian approximations over high-dimensional rectangles for both ordinary sums and coordinatewise self-normalized sums, together with the corresponding Gaussian multiplier bootstrap. Our starting point is a simple replication device that turns an additive high-dimensional central limit theorem over rectangles into a relative approximation for a rare rectangular exit. Under an arbitrary correlation matrix, we derive joint dimension and tail-level ranges for bounded and sub-Weibull (\(\psi_\gamma\), \(\gamma \ge 1\)) vectors for both sums, and for self-normalized sums under finite-moment envelope conditions, and we show that the finite-moment range is sharp. Under a fixed one-sided correlation gap, we replace envelope moments by marginal moments for self-normalized sums and recover the classical scalar moderate-deviation ranges for one-sided and absolute maxima uniformly in dimension. Under a two-sided correlation gap, we further recover the bounded-observation error rate at nearby positive thresholds under a finite third envelope moment. We also establish relative consistency of the Gaussian multiplier bootstrap over rectangles and relative size validity for same-sample multiplier critical values, and extend both the sampling and bootstrap bounds to finite polyhedra.
\end{abstract}

\maketitle

\begingroup
\setcounter{tocdepth}{1}
\small
\tableofcontents
\endgroup
\clearpage

\section{Introduction}\label{sec:intro}
Let \(X_1,\ldots,X_n\) be independent random vectors in \(\R^d\), 
where \(d = d_n\) may be large or even much larger than \(n\).
Denote by \(X_{ij}\) the \(j\)th coordinate of \(X_i\), so that
\(X_i = (X_{i1},\ldots,X_{id})^\top\).
We assume that each \(X_i\) is centered, that is, 
\(\E[X_{ij}] = 0\) for all \(i = 1,\ldots,n\) and 
\(j = 1,\ldots,d\), and that the coordinates are normalized 
so that \(n^{-1}\sum_{i=1}^n \E[X_{ij}^2] = 1\) for all 
\(j = 1,\ldots,d\).
Define the ordinary normalized sum
\[
 W := (W_1,\ldots,W_d)^\top
 := \frac{1}{\sqrt{n}}\sum_{i=1}^n X_i
\]
and the coordinatewise self-normalized sum
\[
 T := (T_1,\ldots,T_d)^\top, \qquad
 T_j := \frac{\sum_{i=1}^n X_{ij}}
 {\sqrt{\sum_{i=1}^n X_{ij}^2}},
 \quad j = 1,\ldots,d,
\]
with the convention \(0/0 := 0\).
We consider Gaussian approximations to the distributions of 
\(W\) and \(T\), and to this end, let \(G\) be a centered 
Gaussian random vector in \(\R^d\) with the same covariance 
matrix as \(W\), that is,
\[
 G \sim N(0,R), \qquad
 R := \frac{1}{n}\sum_{i=1}^n \E[X_iX_i^\top].
\]
Let \(\mathcal R_d\) denote the class of all hyperrectangles 
in \(\R^d\), that is, all sets of the form
\[
 A = \{w\in\R^d: a_j\leq w_j\leq b_j
       \text{ for all } j=1,\ldots,d\},
\]
where \(-\infty\leq a_j\leq b_j\leq\infty\) for all
\(j=1,\ldots,d\).
In contrast to the existing literature on high-dimensional central limit
theorems, which focuses on bounding {\em absolute} approximation
errors, in this paper we consider bounding {\em relative}
approximation errors. Specifically, for \(\alpha\in(0,1]\),
we are interested in bounding the quantities
\begin{equation}\label{eq:relative-errors}
 \sup_{\substack{A\in\mathcal R_d\colon\\ \Pp(G\notin A)\geq\alpha}}
 \left|\frac{\Pp(W\notin A)}{\Pp(G\notin A)}-1\right|
 \quad\text{and}\quad
 \sup_{\substack{A\in\mathcal R_d\colon\\ \Pp(G\notin A)\geq\alpha}}
 \left|\frac{\Pp(T\notin A)}{\Pp(G\notin A)}-1\right|,
\end{equation}
which gives \emph{Cram\'er-type moderate deviation} approximations over rectangles.
In particular, we are interested in the case where the probability level $\alpha = \alpha_n$ can approach zero, potentially very fast, as $n$ gets large, which is the case where existing bounds on the absolute approximation errors become uninformative. Throughout the paper, we refer to $\Pp(G\notin A)$ as the {\em Gaussian exit probability} and to $\Pp(W\notin A)$ and $\Pp(T\notin A)$ as the {\em sampling exit probabilities}.

Our starting point is a simple observation that allows us to
convert bounds on absolute approximation errors into bounds on
relative approximation errors by increasing the dimension of the
problem. To explain, focus on $W$ and a particular rectangle
\(A\in\mathcal R_d\). Denote
\(
 p := \Pp(G\notin A)
 \)
 and
 \(
 s := \Pp(W\notin A)
\)
and, assuming that \(p>0\), let \(k=\lfloor 1/p\rfloor\).
Now, consider \(k\) independent copies \(W^{(1)},\ldots,W^{(k)}\)
of \(W\) and \(k\) independent copies \(G^{(1)},\ldots,G^{(k)}\)
of \(G\). Then
\[
 \Pp\big((W^{(1)},\ldots,W^{(k)})\in A^k\big)=(1-s)^k,\qquad
 \Pp\big((G^{(1)},\ldots,G^{(k)})\in A^k\big)=(1-p)^k,
\]
where \(A^k=A\times\cdots\times A\) is a rectangle in
\(\R^{kd}\). Thus, applying a high-dimensional central limit
theorem in dimension \(kd\), we can obtain a bound of the form
\begin{equation}\label{eq:expanded-clt}
 |(1-s)^k-(1-p)^k|\leq\delta_{n,kd},
\end{equation}
where \(\delta_{n,kd}\) is a bound on the absolute approximation
error over rectangles in \(\R^{kd}\). Provided that $\delta_{n,kd}$ is sufficiently small, it is then straightforward to show that \eqref{eq:expanded-clt} implies
\[
 \left|s/p-1\right|\leq C\delta_{n,kd}
\]
for some absolute constant $C>0$. Importantly, although the dimension \(kd\) can be much larger than the original dimension \(d\), the bounds available in the
literature on high-dimensional central limit theorems for rectangles typically
depend on the dimension only through its logarithm.
Hence, since $\log(kd)\leq\log d+\log(1/p)$, the replication
argument allows us to obtain bounds on relative approximation
errors even when $d$ is exponentially large and $p$ is
exponentially small in a fractional power of the sample size.
A version of this argument for independent scalar sums has previously appeared
in Das and Lahiri~\cite[Lemma~2]{dl}.

Our first group of results concerns an arbitrary correlation
matrix $R$. Denoting $H:=\log(end/\alpha)$, we show that for both
ordinary and self-normalized sums, the relative approximation
errors in \eqref{eq:relative-errors} converge to zero provided
that 
\[
 H=o(n^{1/3})
\]
when the coordinates
$X_{ij}$ are uniformly bounded and
\[
 H=o\left(\frac{n^{1/3}}{\{\log(en)\}^{2/(3\gamma)}}\right)
\]
when the coordinates have uniformly bounded Orlicz $\psi_\gamma$
norms for some $\gamma\geq 1$. In addition, we present a
result for self-normalized sums under finite-moment conditions
on the envelope $\|X_i\|_\infty=\max_{1\leq j\leq d}|X_{ij}|$.
Self-normalization is particularly important in this setting,
as it mitigates the effect of large individual $X_{ij}$ values
that would otherwise dominate small Gaussian exit probabilities.
Specifically, we show that if $\E\|X_i\|_\infty^q$ is uniformly
bounded for some fixed $q>2$, then the relative approximation
error for $T$ in \eqref{eq:relative-errors} converges to zero
provided that
\[
 H=o\left(n^{(q-2)/(3q-2)}\right).
\]
Thus, for self-normalized sums, finite-moment conditions on
the envelope are sufficient to obtain accurate relative
Gaussian approximations in high dimensions even when $\alpha$
is exponentially small in a fractional power of $n$.
Moreover, we establish the sharpness of this range. Specifically, when $\log d$ and
$\log(1/\alpha)$ are of the same order, we construct an example
in which the relative Gaussian approximation fails at the
critical rate $\log d\asymp n^{(q-2)/(3q-2)}$.

Our second group of results concerns the case where the
pairwise correlations $R_{jk}$, $j\ne k$, are bounded away
from one. Under this condition, which we refer to as the
{\em one-sided correlation gap}, we can replace moment
conditions on the envelope for self-normalized sums by moment
conditions on individual coordinates. Specifically, if
$\E|X_{ij}|^q$ is uniformly bounded for some $2<q\leq 3$,
then the relative approximation error converges to zero
provided that
\(
 H=o(n^{(q-2)/q}).
\)
Thus, imposing a one-sided correlation gap allows us to
substantially relax both the moment conditions and the
restrictions on the dimension $d$ and the Gaussian exit
probability $\alpha$.

An interesting implication of these results concerns the
Gaussian approximation of the tail probabilities of the
one-sided and absolute maxima, that is,
\[
 \Pp\left(\max_{1\leq j\leq d} Z_j>x\right)
 \quad\text{and}\quad
 \Pp\left(\max_{1\leq j\leq d}|Z_j|>x\right),
\]
where $Z$ stands for either $W$ or $T$. Under a one-sided
correlation gap, we show that the relative approximation
errors for these probabilities converge to zero uniformly
over thresholds $0\leq x\leq b_n$ and uniformly in the
dimension $d$, for suitably chosen sequences $b_n\to\infty$.
In particular, for self-normalized sums under the marginal
$q$th moment condition above, we can take
$b_n=o(n^{(q-2)/(2q)})$, thereby recovering the optimal
moderate-deviation range in the scalar case without
imposing any restriction on the dimension.

We also show that further improvements in the bounds on relative approximation
errors for self-normalized sums under finite-moment conditions
are possible under the {\em two-sided correlation gap}, that is,
when the pairwise correlations are bounded away from both
minus one and one. In particular, for certain classes of
rectangles, we recover the rates available for bounded
observations even when the envelope has only a finite third
moment. Our lower bounds demonstrate that the improvement
is indeed due to the additional restriction on the correlation
matrix.

Our third group of results concerns the Gaussian multiplier
bootstrap. Since the Gaussian approximations in the preceding
results depend on the covariance matrix,
which is typically unknown in statistical applications, we develop
their feasible counterparts using unstandardized multipliers
for ordinary sums and empirically standardized multipliers
for self-normalized sums.
Under the moment conditions considered above and suitable
restrictions on the growth of $H$, we show that the
bootstrap exit probability consistently estimates the
sampling exit probability of any prespecified rectangle
with Gaussian exit probability bounded below by $\alpha$
in relative terms. Under additional conditions, we establish
this consistency simultaneously over all such rectangles.

As a further result concerning the Gaussian multiplier
bootstrap, we consider tests of joint hypotheses on the
means of high-dimensional random vectors. Such tests
are commonly based on the absolute maximum of ordinary
or self-normalized sums in the case of moment equalities
and on the one-sided maximum in the case of moment
inequalities. We establish conditions under which the
rejection probability at the boundary of the null
hypothesis is $\alpha\{1+o(1)\}$ even when the critical
value is estimated using the same observations as the
test statistic. In particular, when the coordinates
$X_{ij}$ are uniformly bounded, the condition
$H=o(n^{1/5})$ suffices under an arbitrary correlation
matrix $R$, whereas under a fixed one-sided correlation
gap, this condition can be relaxed to $H=o(n^{1/3})$.

To illustrate the importance of controlling relative rather
than absolute approximation errors in statistical applications,
consider a multiple testing problem in which each hypothesis
specifies that the means of all coordinates of a
high-dimensional random vector are equal to zero.
A natural test statistic for each hypothesis is the maximum
of the absolute values of the corresponding individual
$t$-statistics. If we use the Benjamini--Hochberg procedure
to control the false discovery rate across these hypotheses,
we need to compute $p$-values that are accurate even at
levels that approach zero as the number of hypotheses
increases. Standard high-dimensional central limit theorems
may be uninformative at such levels because the absolute
approximation errors may be large relative to the $p$-values
themselves. Although scalar moderate-deviation results can
be used in this problem to construct conservative $p$-values via the union
bound, our relative Gaussian and bootstrap approximations
allow us to account for correlations across coordinates
within each hypothesis, leading to less conservative inference.

The rest of the paper is organized as follows.
Section~\ref{sec:gaussian} develops relative Gaussian
approximations for ordinary and self-normalized sums over
rectangles and establishes the sharpness of some of the
bounds. Section~\ref{sec:bootstrap} develops the corresponding
Gaussian multiplier bootstrap approximations and establishes
the validity of bootstrap-based tests at vanishing significance
levels. Section~\ref{sec:polyhedra} extends the Gaussian and
bootstrap approximations to convex polyhedra.
Section~\ref{sec:student-applications} discusses applications
of our results to the construction of simultaneous confidence
intervals, testing many moment inequalities, calibration of
group $p$-values in multiple testing procedures, choice of
penalty parameters in high-dimensional estimation, and
simultaneous testing across many groups of moment conditions.
Appendix~\ref{app:notation} collects the notation used
throughout the paper, and
Appendices~\ref{app:onegap}--\ref{app:boot} contain the proofs.

\subsection{Related Literature}
For a single Student $t$-statistic based on iid observations
with a finite third absolute moment, Shao~\cite{shao99}
established that the relative Gaussian approximation error
for the upper tail probability converges to zero uniformly
over thresholds $0\leq x\leq b_n$ for any sequence
$b_n=o(n^{1/6})$. More generally, for a scalar
self-normalized sum of independent centered variables
with unit aggregate variance and uniformly bounded
$q$th absolute moments, $2<q\leq3$, Jing, Shao, and
Wang~\cite{jsw} established the same conclusion for any
sequence $b_n=o(n^{(q-2)/(2q)})$.
For iid random vectors with uniformly bounded marginal
$q$th moments, Qiu, Chen, and Shao~\cite[Theorem~2.1]{qcs}
extended this result to the tail probabilities of the
one-sided and absolute maxima of coordinatewise
self-normalized sums, uniformly over thresholds
$0\leq x\leq b_n$ with $b_n=o(n^{(q-2)/(2q)})$ and
uniformly in the dimension $d$, provided that distinct
coordinates are uncorrelated. Their Theorem~2.2 also
accommodates correlated coordinates but requires
$x=o(n^{(q-2)/(2q)})$ and $d\{1-\Phi(x)\}\to0$, where $\Phi$ denotes the standard
normal distribution function. Under these conditions,
a fixed two-sided correlation gap, and restrictions on
the sum of absolute pairwise correlations, they show that
the tail probabilities of the one-sided and absolute
maxima are asymptotically equivalent to
$d\{1-\Phi(x)\}$ and $2d\{1-\Phi(x)\}$, respectively.
Under stronger restrictions on the correlation matrix,
their Theorem~2.3 removes the condition
$d\{1-\Phi(x)\}\to0$ and establishes a relative Gaussian
approximation with independent Gaussian coordinates
for thresholds satisfying $x\to\infty$ and
$x=o(n^{(q-2)/(2q)})$. In their Remark~2.4, Qiu, Chen,
and Shao conjecture that, with the Gaussian reference
retaining the population correlation matrix $R$, the
relative Gaussian approximation errors for the tail
probabilities of both maxima converge to zero uniformly
over thresholds $0\leq x\leq b_n$ for any sequence
$b_n=o(n^{(q-2)/(2q)})$ and uniformly in the dimension
$d$, under an arbitrary correlation matrix $R$.
Our results establish this conjecture under a one-sided
correlation gap.

Without restrictions on the correlation matrix, however,
the conjecture of Qiu, Chen, and Shao does not hold in
general. In particular, Wu~\cite{wu} constructed examples
with pairwise correlations approaching one in which the
Gaussian approximation errors for the distributions of
maxima of coordinatewise self-normalized sums do not
converge to zero even at fixed thresholds.
In a related paper, Kock~\cite{kock26} considered the problem
of constructing a statistic whose distribution can be
approximated by a centered Gaussian distribution with
the population covariance or correlation matrix.
He showed that, under uniformly bounded marginal $q$th
absolute moments, $q>2$, and marginal variances bounded
away from zero, but without restrictions on the correlation
matrix, the condition
\[
 \log d=o\left(n^{(q-2)/(3q-2)}\right)
\]
is necessary for the absolute Gaussian approximation
error to converge to zero uniformly over rectangles and
over the class of distributions satisfying these moment
conditions, regardless of the choice of the statistic.
He also showed that this condition is sufficient for
appropriately normalized quantile-winsorized means when
$2<q\leq4$, and sufficient up to an additional logarithmic
factor when $q>4$.

For ordinary normalized sums, Kuchibhotla, Mukherjee, and
Banerjee~\cite{kmb} obtained bounds on relative Gaussian
approximation errors for the tail probabilities of the
absolute maximum under exponential moment conditions.
Even without restrictions on the correlation matrix,
our results substantially improve the dependence of
these bounds on the dimension $d$ and extend the
approximation to general rectangles. Under a one-sided
correlation gap, we further recover the classical scalar
moderate-deviation range for the tail probabilities of
the one-sided and absolute maxima uniformly in the
dimension $d$. From a methodological perspective, our
replication argument is related to that of Das and
Lahiri~\cite[Lemma~2]{dl}, who used a high-dimensional
central limit theorem for independent coordinates to
obtain a relative Gaussian approximation for scalar sums.
In contrast, by replicating entire random vectors rather
than individual coordinates, we are able to retain the
dependence structure across coordinates.

There is also an extensive literature on bounding absolute
Gaussian approximation errors for ordinary normalized sums
over rectangles, including Chernozhukov, Chetverikov, and
Kato~\cite{cck13}, Lopes and Masini~\cite{lm}, and
Chernozhukov, Chetverikov, Kato, and Koike~\cite{cckk}.
Under an arbitrary correlation matrix, our analysis builds
on the sharpest available bounds, due to Chernozhukov,
Chetverikov, Kato, and Koike~\cite{cckk}. Under a one-sided
correlation gap, we also use bounds established
in the companion paper~\cite{onesidedgap}.

The literature on bounding absolute Gaussian approximation
errors for high-dimensional self-normalized sums is more
recent. Das~\cite{das} established Gaussian approximation
results over rectangles under the assumption that the
coordinates of each random vector are iid. Allowing for
dependence across coordinates, Chang, Takatsu, Urban, and
Kuchibhotla~\cite{chang} showed that the absolute Gaussian
approximation error for the distribution of the absolute
maximum converges to zero when the envelope has a bounded
third moment and $\log d=o(n^{1/10})$. More recently,
Su and Zhao~\cite{sz} obtained sharp bounds on absolute
Gaussian approximation errors over rectangles under
marginal moment conditions and a one-sided correlation
gap. Building on their results, we obtain bounds on
relative approximation errors over general rectangles
and recover the optimal scalar moderate-deviation range
for the tail probabilities of the one-sided and absolute
maxima uniformly in the dimension $d$.

Our bootstrap results are related to the literature on
simultaneous inference in high dimensions.
Fan, Hall, and Yao~\cite{fhy} studied the validity of
simultaneous tests based on marginal tail approximations,
while Chernozhukov, Chetverikov, and Kato~\cite{cck13}
established the validity of the Gaussian multiplier
bootstrap for maxima of ordinary normalized sums.
For a review of high-dimensional central limit theorems,
bootstrap approximations, and their applications to
simultaneous inference, see Chernozhukov, Chetverikov,
Kato, and Koike~\cite{cckk23}.
Our contribution to this literature is to establish
the validity of the Gaussian multiplier bootstrap
in terms of relative rather than absolute approximation
errors. To establish simultaneous relative consistency
over rectangles, we build on the Gaussian comparison
results of Lopes and Masini~\cite{lm} and Chernozhukov
and Koike~\cite{intrinsic}.

\subsection{Notation}\label{sec:notation}

Throughout the paper, we assume \(n \ge 2\) and \(d \ge 1\). For a vector \(z = (z_1, \ldots, z_d)^\top \in \R^d\), we write \(\|z\|_\infty := \max_{1 \le j \le d} |z_j|\) and \(\|z\|_2 := (\sum_{j=1}^d z_j^2)^{1/2}\). For a matrix \(S = (S_{jk})\), we write \(\|S\|_{\max} := \max_{j,k} |S_{jk}|\), and we write \(\mathbf{1}\) for the vector of all ones of conformable dimension. We write \(\Phi\), \(\phi\), and \(\phib := 1 - \Phi\) for the standard normal distribution function, density, and upper tail function. We adopt the convention \(0/0 := 0\). For any real random variable \(Y\) and \(u \in (0, 1)\), its \(u\)-quantile is defined by \(\inf\{t \in \R : \Pp(Y \le t) \ge u\}\). For sequences of positive numbers \(a_n\) and \(b_n\), we write \(a_n \lesssim b_n\) if \(a_n \le C b_n\) for a universal constant \(C > 0\) (or a constant depending only on the parameters fixed in the surrounding statement), and \(a_n \asymp b_n\) if both \(a_n \lesssim b_n\) and \(b_n \lesssim a_n\) hold. Throughout, \(C, c > 0\) denote universal constants whose values may change from line to line, while subscripted constants such as \(C_{B,c_0}\) or \(C_{K,q}\) depend only on the indicated parameters. Appendix~\ref{app:notation} collects the main recurring symbols in a reference table.

\section{Gaussian Approximation}\label{sec:gaussian}

In this section, we establish relative Gaussian approximations over rectangles and maxima for both ordinary and self-normalized sums. We organize the section into three subsections. Subsection~2.1 treats bounded observations under either a fixed one-sided correlation gap or an arbitrary correlation matrix. Subsection~2.2 extends the results to observations with sub-Weibull tails or finite moments, develops the Gaussian hazard comparison used in the proofs, and establishes the sharpness of the finite-moment exponent. Subsection~2.3 derives sharp relative-error rates under a two-sided correlation gap when all finite face thresholds lie near a common positive level.

Recall from Section~\ref{sec:intro} that \(X_1,\ldots,X_n\) are independent centered random vectors in \(\R^d\) normalized so that \(n^{-1}\sum_{i=1}^n \E X_{ij}^2 = 1\) for each \(j = 1,\ldots,d\). This normalization is without loss of generality for self-normalized statistics by scale invariance, and places all coordinates of ordinary sums on a common variance scale. As before, \(W\) denotes the ordinary normalized sum, \(T_j := W_j/\sqrt{V_j}\) denotes the self-normalized ratio with \(V_j := n^{-1}\sum_{i=1}^n X_{ij}^2\), and \(G \sim N(0, R)\) is the centered Gaussian counterpart with correlation matrix \(R := \operatorname{Cov}(W)\). Throughout the section, \(M(z)\) denotes either the one-sided or the absolute maximum (with the same choice applied to \(W\), \(T\), and \(G\)), and \(p(x)\) denotes the corresponding Gaussian tail probability:
\[
 M(z) \in \Bigl\{\max_{1 \le j \le d} z_j,\; \max_{1 \le j \le d} |z_j|\Bigr\},
 \qquad
 p(x) := \Pp\{M(G) > x\}.
\]
For either choice of \(M\), the sublevel set \(\{z \in \R^d : M(z) \le x\}\) belongs to the class \(\mathcal R_d\) of closed axis-aligned rectangles in \(\R^d\).

For our bounded-observation results, it is useful to measure how far distinct coordinates stay from correlation \(+1\). Define
\[
 c_+(R) := 1 - \max\bigl(\{0\} \cup \{R_{jk} : 1 \le j < k \le d\}\bigr).
\]
We say that \(R\) has a \emph{fixed one-sided correlation gap} if \(c_+(R) \ge c_0\) for some fixed \(0 < c_0 \le 1\). Note that this condition still allows singular covariance matrices, including pairs of coordinates with correlation \(-1\).

\subsection{Bounded observations under a one-sided gap or arbitrary covariance}

In this subsection, we derive relative rectangle and moderate-deviation bounds for bounded observations. Our starting point is the elementary replication lemma that converts an additive approximation on independent copies into a relative approximation for a single rectangle exit. We apply this lemma first to ordinary sums and then use empirical variance concentration to pass to self-normalized sums.

\begin{lemma}[From additive bounds on copies to relative tail bounds]\label{lem:root}
Let \(0 < p \le 1\) and \(0 \le s \le 1\). Set \(k := \lfloor 1/p \rfloor\). If
\[
 \bigl|(1 - s)^k - (1 - p)^k\bigr| \le \varepsilon
\]
for some \(\varepsilon \le 1/8\), then \(|s/p - 1| \le 16\varepsilon\).
\end{lemma}

In words, if \((1 - p)^k\) and \((1 - s)^k\) are \(k\)-period survival probabilities with single-period exit probabilities \(p\) and \(s\), then closeness of the \(k\)-period survival probabilities in additive terms implies closeness of \(p\) and \(s\) in relative terms.

\begin{proof}
When \(p > 1/2\), we have \(k = 1\) and \(|s/p - 1| = |s - p|/p \le 2\varepsilon\). Suppose now that \(p \le 1/2\), so that \(k = \lfloor 1/p \rfloor \ge 2\). Since \(1 - p \ge 4^{-p}\) on \((0, 1/2]\) and \(k \le 1/p\), it follows that \((1 - p)^k \ge 1/4\). Because \(\varepsilon \le 1/8\), both \((1 - s)^k\) and \((1 - p)^k\) lie in \([1/8, 1]\). On that interval, the map \(u \mapsto u^{1/k}\) has derivative \(k^{-1} u^{(1/k) - 1} \le k^{-1} u^{-1} \le 8/k\). The mean value theorem gives
\[
 |s - p| = \bigl|(1 - s) - (1 - p)\bigr| \le \frac{8}{k}\,\varepsilon.
\]
Since \(kp \ge 1/2\) for \(p \le 1/2\), dividing by \(p\) yields \(|s/p - 1| \le 16\varepsilon\).
\end{proof}

Das and Lahiri~\cite[Lemma~2]{dl} use a similar root calculation to recover a scalar tail bound from a maximum CLT with independent coordinates, whereas CCKK~\cite[Appendix~F.2]{cckk} use independent coordinates in the opposite direction in their skewness lower bound. Here each replicated block retains the full \(d\)-dimensional dependence of the original vector.

The rectangle bounds below depend on the Gaussian width \(g_R\), which can be much smaller than \(\sqrt{\log(ed)}\) when the coordinates are strongly correlated. Given a rectangle \(A \subset \R^d\) and a lower bound \(0 < \alpha \le 1\) on its Gaussian exit probability, define
\[
\begin{aligned}
 g_R &:= \E\|G\|_\infty, &
 p_A &:= \Pp(G \notin A), &
 \ell &:= \log(en),\\
 H_\alpha &:= \log(e n d / \alpha), &
 g_\alpha &:= g_R + \sqrt{2\log(1/\alpha)}. &
\end{aligned}
\]
Our first main result gives relative rectangle bounds for ordinary sums of bounded vectors. The bound depends on the width of the replicated Gaussian vector and holds for arbitrary \(R\).

\begin{theorem}[Relative rectangle probabilities for ordinary sums of bounded vectors]\label{thm:bounded-ordinary}
Let \(X_1,\ldots,X_n\) be independent centered random vectors in \(\R^d\) with unit aggregate coordinate variances. Suppose \(\|X_i\|_\infty\le B\) almost surely for each \(i\), where \(B\) may depend on \(n\). For \(0<\alpha\le1\), set \(r_\alpha:=B g_\alpha H_\alpha/\sqrt n\). For arbitrary \(R\), if \(r_\alpha\le c\), then
\begin{equation}\label{eq:rect-ordinary}
 \sup_{A:\,p_A\ge\alpha}\left|\frac{\Pp(W\notin A)}{p_A}-1\right|
 \le C\,r_\alpha,
\end{equation}
where \(c,C>0\) are universal constants.
\end{theorem}

\begin{proof}
Fix a rectangle \(A \subset \R^d\) with \(p := p_A \ge \alpha\), write \(s_W := \Pp(W \notin A)\), and choose \(k\) as in Lemma~\ref{lem:root}. Taking \(k\) independent copies of the entire \(n \times d\) data array and of \(G\), the joint no-exit probabilities on the product rectangle \(A^k\) are \((1 - s_W)^k\) and \((1 - p)^k\). By Lemma~\ref{lem:root}, it suffices to bound the additive difference \(\bigl|(1 - s_W)^k - (1 - p)^k\bigr|\) on \(A^k\).

Form an enlarged \(n \times D\) array of dimension \(D := kd\) by concatenating the \(k\) independent copies at each observation index. This concatenation leaves the almost sure envelope \(B\) unchanged. The covariance matrix of the concatenated Gaussian vector \((G^{(1)}, \ldots, G^{(k)})\) is block diagonal with \(k\) copies of \(R\), and coordinates in different blocks have correlation zero. Thus, the replicated one-sided gap equals \(c_+(R)\).

We next bound the Gaussian width \(g_D := \E \max_{1 \le r \le k} \|G^{(r)}\|_\infty\) of the enlarged vector. Writing \(G^{(r)} = R^{1/2} Z\) with \(Z \sim N(0, I_d)\), each row of \(R^{1/2}\) has unit Euclidean norm because \(R\) has unit diagonal. Hence each coordinate of \(G^{(r)}\) is \(1\)-Lipschitz in \(Z\), and so is \(\|G^{(r)}\|_\infty\). By Borell--TIS Gaussian concentration, \(\|G^{(r)}\|_\infty - g_R\) has sub-Gaussian variance proxy \(1\). A standard maximal inequality across the \(k\) copies gives
\[
 g_D \le g_R + \sqrt{2\log k} \le g_R + \sqrt{2\log(1/\alpha)} = g_\alpha.
\]
For arbitrary \(R\), we apply CCKK~\cite[Corollary~1]{cckk} to the replicated sum, whose normalized summands have envelope \(B/\sqrt n\). Its additive error over all rectangles in \(\R^D\) is at most \(C B g_D\log(eD)/\sqrt n\). Since \(D=kd\le d/\alpha\) and \(g_D\le g_\alpha\), this error is at most \(C r_\alpha\). Applying Lemma~\ref{lem:root} on \(A^k\) yields~\eqref{eq:rect-ordinary}.
\end{proof}

We next transfer Theorem~\ref{thm:bounded-ordinary} from the ordinary sum \(W\) to the self-normalized sum \(T\). Controlling the empirical variances on the replicated array adds a perturbation of order \(r_\alpha\), so the leading relative error rates remain unchanged.

\begin{theorem}[Relative rectangle probabilities for self-normalized bounded coordinates]\label{prop:bounded}
Under the assumptions and notation of Theorem~\ref{thm:bounded-ordinary}, if \(r_\alpha\le c\), then
\begin{equation}\label{eq:rect}
 \sup_{A:\,p_A\ge\alpha}\left|\frac{\Pp(T\notin A)}{p_A}-1\right|
 \le C\bigl(r_\alpha+n^{-2}\bigr).
\end{equation}
Here \(c,C>0\) are universal constants.
\end{theorem}

\begin{proof}
Fix a rectangle \(A \subset \R^d\) with \(p := p_A \ge \alpha\), write \(s := \Pp(T \notin A)\), choose \(k\) as in Lemma~\ref{lem:root}, and form the replicated \(n \times D\) array of dimension \(D := kd\) as in the proof of Theorem~\ref{thm:bounded-ordinary}. Write \(H := H_\alpha\), so that \(\log(eD) \le H\) and \(g_D \le g_\alpha\). With a slight abuse of notation, we also write \(W\), \(V\), and \(T\) for the corresponding \(D\)-dimensional replicated vectors throughout this proof.

Because \(\|X_i\|_\infty \le B\) and \(n^{-1}\sum_{i=1}^n \E X_{ij}^2 = 1\), we have \(\sum_{i=1}^n \E X_{ij}^4 \le B^2 n\). Applying Bernstein's inequality to each of the \(D\) coordinates of the replicated ordinary sum \(W\) and empirical second-moment vector \(V - \mathbf{1}\), together with a union bound using \(\log(eD) \le H\), shows that on an event of probability \(1 - O(n^{-2})\),
\[
 \|W\|_\infty \le C\bigl(\sqrt{H} + B H / \sqrt{n}\bigr), \qquad
 \|V - \mathbf{1}\|_\infty \le C\bigl(B\sqrt{H/n} + B^2 H / n\bigr).
\]
Since \(g_\alpha\ge\E|G_1|=\sqrt{2/\pi}\), smallness of \(r_\alpha\) keeps \(B\sqrt{H/n}\) small and bounds all \(V_j\) away from zero. On this high-probability event, the elementary bound \(|V_j^{-1/2} - 1| \le C|V_j - 1|\) yields
\[
 \|T - W\|_\infty \le \|W\|_\infty \max_{1 \le j \le D} |V_j^{-1/2} - 1|
 \le C\,\frac{B H}{\sqrt{n}}.
\]

Set \(\eta := C B H / \sqrt{n}\). On this event, \(T \in A^k\) is sandwiched between \(W \in A^k_{-\eta}\) and \(W \in A^k_{+\eta}\), where \(A^k_{\pm\eta}\) denotes the rectangle obtained by moving every face of \(A^k\) outward or inward by \(\eta\). Comparing the replicated \(W\) to the replicated \(G\) on \(A^k_{\pm\eta}\) via the ordinary-sum bound from the proof of Theorem~\ref{thm:bounded-ordinary} leaves the Gaussian probability of the thickened boundary shell \(A^k_{+\eta} \setminus A^k_{-\eta}\). By Gaussian anti-concentration (CCKK Lemma~1, as in their equation~(D.6)), thickening every face of a rectangle by \(\eta\) adds Gaussian probability at most \(C \eta g_D \le C B H g_\alpha / \sqrt{n}\), giving the required additive error on \(A^k\). Applying Lemma~\ref{lem:root} yields~\eqref{eq:rect}.
\end{proof}

For ordinary sums whose aggregate third-order mixed moments all vanish, Theorem~1(ii) of the companion paper~\cite{onesidedgap} gives a sharper additive rectangle bound under a fixed two-sided gap.

As an immediate consequence of Theorems~\ref{thm:bounded-ordinary} and~\ref{prop:bounded}, we obtain dimension-uniform moderate deviations for maxima under a fixed one-sided correlation gap. For a single bounded coordinate, the classical moderate-deviation range is \(0\le x=o(n^{1/6})\) (Jing, Shao, and Wang~\cite{jsw}). Since the sublevel sets of the one-sided and absolute maxima are the rectangles \((-\infty,x]^d\) and \([-x,x]^d\), the next corollary shows that both maxima attain this exact scalar range uniformly in the dimension \(d\).

\begin{corollary}[Maxima under a fixed one-sided correlation gap]\label{thm:gap}
Under the assumptions of Theorem~\ref{thm:bounded-ordinary}, suppose \(B<\infty\) is fixed and \(c_+(R)\ge c_0\) for a fixed \(0<c_0\le1\). For any \(0\le b=b_n=o(n^{1/6})\), set \(J:=\log(en)+b^2\). For either the one-sided or the absolute maximum \(M\), and for all sufficiently large \(n\),
\[
 \sup_{0\le x\le b}\left|\frac{\Pp\{M(T)>x\}}{p(x)}-1\right|
 \le C_{B,c_0}\frac{J^{3/2}}{\sqrt n},
\]
uniformly over \(d\ge1\) and all arrays satisfying these assumptions. The same bound holds for \(M(W)\).
\end{corollary}

\begin{proof}[Proof of Corollary~\ref{thm:gap}]
Set \(m := \lceil \exp(C_1 J) \rceil\), where \(C_1 > 0\) is a large constant depending only on \(c_0\) to be chosen shortly. We consider two cases according to whether \(d \le m\) or \(d > m\).

Suppose first that \(d \le m\). Because \(M(G) \ge G_1\) and \(G_1 \sim N(0,1)\), we have \(p(x) \ge \phib(b)\) for every \(0 \le x \le b\). By Mills' inequality, \(\log(1/\phib(b)) \le C(1 + b^2)\). Taking \(\alpha := \phib(b)\) therefore gives
\[
 H_\alpha = \log(e n d / \alpha) \le C_{c_0} J, \qquad
 g_\alpha \le \sqrt{2\log(2d)} + \sqrt{2\log(1/\alpha)} \le C_{c_0} \sqrt{J}.
\]
Since \(b=o(n^{1/6})\), we have \(r_\alpha\le C_{B,c_0}J^{3/2}/\sqrt n=o(1)\). Applying Theorem~\ref{prop:bounded} under the one-sided gap yields the claimed bound.

Suppose next that \(d > m\). It suffices to show that the first \(m\) coordinates already yield an exceedance probability close to \(1\). By Slepian's inequality, decreasing off-diagonal correlations makes the maximum of an equal-variance Gaussian vector stochastically larger. Because \(R_{jk} \le 1 - c_0\) for all \(j \ne k\), the one-sided maximum \(\max_{1 \le j \le m} G_j\) stochastically dominates the maximum of \(m\) equicorrelated standard normals with common correlation \(1 - c_0\), which can be written as
\[
 \sqrt{1 - c_0}\,Z_0 + \sqrt{c_0}\,\max_{1 \le j \le m} Z_j,
\]
where \(Z_0, Z_1, \ldots, Z_m\) are independent standard normals. Outside an event of probability \(O(n^{-2})\), we have both \(Z_0 \ge -\sqrt{6\log n}\) and \(\max_{1 \le j \le m} Z_j \ge \frac{1}{2}\sqrt{\log m}\). Since \(\log m \ge C_1 J = C_1(\log(en) + b^2)\), choosing \(C_1\) sufficiently large in terms of \(c_0\) makes the displayed quantity strictly exceed \(b\) on that event. Consequently, for either the one-sided or the absolute maximum, the first \(m\) coordinates of \(G\) exceed \(x\) with probability at least \(1 - O(n^{-2})\).

Applying Theorem~\ref{prop:bounded} to the \(m\)-dimensional subvector with \(\alpha = 1/2\), and noting that \(\log(enm) \le C_{c_0} J\) and \(g_{1/2} \le C_{c_0} \sqrt{J}\), we find that the self-normalized maximum of the first \(m\) coordinates exceeds \(x\) with probability at least \(1 - C_{B,c_0} J^{3/2}/\sqrt{n}\). Since adding the remaining \(d - m\) coordinates can only increase the maximum, both \(\Pp\{M(T) > x\}\) and \(p(x)\) lie between \(1 - C_{B,c_0} J^{3/2}/\sqrt{n}\) and \(1\). Their ratio therefore differs from \(1\) by at most \(C'_{B,c_0} J^{3/2}/\sqrt{n}\). The same two-case argument with Theorem~\ref{thm:bounded-ordinary} in place of Theorem~\ref{prop:bounded} yields the bound for \(M(W)\).
\end{proof}

\begin{table}[!htbp]\centering\small
\caption{Gaussian approximation ranges and relative error bounds at the transition}\label{tab:ranges}
\renewcommand{\arraystretch}{1.14}
\setlength{\tabcolsep}{3pt}
\begin{tabularx}{\linewidth}{@{}>{\raggedright\arraybackslash}Xllll@{}}
\toprule
\multicolumn{5}{@{}l}{\emph{A. Rectangles with Gaussian exit probability at least \(\alpha\)}}\\[2pt]
Assumption & Statistic & Sufficient range & Relative error & Result\\
\midrule
Bounded, arbitrary \(R\) & \(W,T\) & \(H=o(n^{1/3})\) & $n^{-1/2}\ell^{3/2}$ & \ref{thm:bounded-ordinary}, \ref{prop:bounded}\\
Marginal \(\psi_\gamma\), arbitrary \(R\) & \(W,T\) & \(H=o(n^{1/3}/\ell^{2/(3\gamma)})\) & $n^{-1/2}\ell^{3/2+1/\gamma}$ & \ref{prop:psi-rect}\\
Uniform envelope, arbitrary \(R\) & \(T\) & \(H=o(n^{(q-2)/(3q-2)})\) & $n^{-1/6}\ell^{7/6}$ & \ref{thm}\\
Marginal \(q\)th moments, one-sided gap & \(T\) & \(H=o(n^{(q-2)/q})\) & $\ell^{-1/2}$ & \ref{thm:marginal-gap}\\
Averaged envelope, two-sided gap, nearby thresholds$^\dagger$ & \(T\) & \(H=o(n^{(q-2)/q})\) & $n^{-1/2}\ell^{3/2}$ & \ref{thm:transition}\\
\midrule
\multicolumn{5}{@{}l}{\emph{B. One-sided and absolute maxima}}\\[2pt]
Assumption & Statistic & Sufficient range & Relative error & Result\\
\midrule
Bounded, one-sided gap & \(M(W),M(T)\) & \(b_n=o(n^{1/6})\) & $n^{-1/2}\ell^{3/2}$ & \ref{thm:gap}\\
Marginal \(\psi_\gamma\), one-sided gap & \(M(W),M(T)\) & \(b_n=o(n^{1/6}/\ell^{1/(3\gamma)})\) & $n^{-1/2}\ell^{3/2+1/\gamma}$ & \ref{prop:psi-onegap}\\
Marginal \(q\)th moments, one-sided gap & \(M(T)\) & \(b_n=o(n^{(q-2)/(2q)})\) & $\ell^{-1/2}$ & \ref{thm:marginal-gap}\\
Uniform envelope, one-sided gap & \(M(T)\) & \(b_n=o(n^{(q-2)/(6q-4)})\) & $n^{-1/6}\ell^{7/6}$ & \ref{cor:finite-onegap}\\
Averaged envelope, two-sided gap$^\dagger$ & \(M(T)\) & \(b_n=o(n^{(q-2)/(2q)})\) & $n^{-1/2}\ell^{3/2}$ & \ref{cor:transition}\\
\bottomrule
\end{tabularx}
\par\smallskip
\begin{minipage}{\linewidth}\footnotesize
Throughout the table, the envelope, marginal moment, and marginal $\psi_\gamma$ norm bounds are independent of $n,d$, and each stated gap has a fixed positive lower bound. The $X_i$ are independent and centered, may have different laws, and satisfy $n^{-1}\sum_i\E X_{ij}^2=1$ for each $j$. Write $\ell:=\log(en)$, $H:=\log(e n d/\alpha)$, and $U_i:=\|X_i\|_\infty$. The uniform envelope rows bound $\max_i\E U_i^q$ for fixed $q>2$. The averaged envelope rows bound $n^{-1}\sum_i\E U_i^q$ and the marginal moment rows bound $\max_{i,j}\E|X_{ij}|^q$, both for fixed $2<q\le3$. The marginal $\psi_\gamma$ rows take fixed $\gamma\ge1$.
\par\smallskip\noindent The error column gives upper bounds, up to constants, for the self-normalized statistic at $d\asymp n^\kappa$ and $x^2\asymp\log d$ for fixed $\kappa>0$. It specializes the finite-moment rows to $q=3$. Panel~A compares the same rectangles with nearby thresholds, taking $\alpha=p_A=\Pp(G\notin A)$. Panel~B takes $b_n=x$ for this comparison. Its unmarked ranges hold uniformly in $d$ and $0\le x\le b_n$ for either maximum $M$.
\par\smallskip\noindent $^\dagger$These ranges apply at $x^2\asymp\log(ed)\gtrsim\log(en)$. In panel~A, every finite signed face threshold $b_f$ satisfies $|b_f-x|\le\delta_c x$, where one may take $\delta_c=c/1024$ for the gap $|R_{jk}|\le1-c$ between distinct coordinates. In this regime, the relative error is $O(n^{1-q/2}(1+x)^q)$ in both panels. Theorem~\ref{thm:transition} and Corollary~\ref{cor:transition} give the dependence on a growing averaged envelope moment.
\end{minipage}
\end{table}

\subsection{Envelope conditions under arbitrary covariance}

In this subsection, we extend the relative rectangle and moderate-deviation bounds beyond bounded observations to sub-Weibull tails and finite moments, and we establish the sharpness of the finite-moment exponent. Without a correlation gap, all \(d\) coordinates can be nearly identical, so increasing the dimension need not increase the exit probability appreciably. For rectangles with \(p_A\ge\alpha\), we therefore control dimension and tail level jointly through \(H:=\log(e n d/\alpha)\). For maxima on \(0\le x\le b\), taking \(\alpha=\phib(b)\) gives the scale \(H:=\log(e n d)+b^2\). Table~\ref{tab:ranges} summarizes all sufficient ranges and transition error rates established across Section~\ref{sec:gaussian}, both under arbitrary covariance and under correlation gaps.

To read the trade-offs in Table~\ref{tab:ranges}, compare the finite-moment rows for \(2<q\le3\). The marginal-moment result (Theorem~\ref{thm:marginal-gap}) reaches the full scalar range for maxima uniformly in \(d\) and permits arbitrary face thresholds for rectangles, with transition relative error \(O(\ell^{-1/2})\) at \(q=3\). Under a uniform third envelope moment, the truncation bound gives \(O(n^{-1/6}\ell^{7/6})\) under arbitrary correlation (Theorem~\ref{thm}). The corresponding range is \(H=o(n^{1/7})\) when \(q=3\) and \(H=o(n^{1/5})\) when \(q=4\). Under a two-sided gap, an averaged third envelope moment improves the transition rate to \(O(n^{-1/2}\ell^{3/2})\) for either maximum and for rectangles with nearby thresholds (Theorem~\ref{thm:transition} and Corollary~\ref{cor:transition}), matching the rate for bounded observations and the lower bound in Appendix~\ref{sec:matching-transition-lower}.

Before turning to unbounded observations, note how the bounded arbitrary-covariance range in panel~A follows from Section~2.1. Using the universal bound \(g_\alpha \le C\sqrt{H_\alpha}\) in Theorem~\ref{thm:bounded-ordinary} (for \(W\)) and Theorem~\ref{prop:bounded} (for \(T\)) yields the range \(H = o(n^{1/3})\). For either maximum we set \(\alpha = \phib(b)\), which gives \(H_\alpha \le C H\). In the proofs below, we also apply this bounded comparison to subsamples of size \(m \in [n/2, n]\) with an envelope \(B\) that may grow with \(n\). In that setting, the relative error (as well as the additive rectangle error on the replicated array) is at most
\begin{equation}\label{eq:bounded}
 C\,\frac{B H^{3/2}}{\sqrt{n}} + O(n^{-2})
\end{equation}
whenever the leading term is sufficiently small.

We first consider observations with uniform marginal sub-Weibull tails. Fix \(\gamma \ge 1\) and define the sub-Weibull Orlicz norm
\[
 \|Y\|_{\psi_\gamma} := \inf\bigl\{s > 0 : \E\exp(|Y|^\gamma/s^\gamma) \le 2\bigr\},
\]
which covers sub-exponential (\(\gamma = 1\)) and sub-Gaussian (\(\gamma = 2\)) coordinates as special cases. Because replicating the array into \(k\) independent copies preserves a uniform marginal \(\psi_\gamma\) bound, clipping each entry at scale \(\ell^{1/\gamma}\) and applying CCKK~\cite[Corollary~1]{cckk} yields a relative rectangle theorem for both \(W\) and \(T\) under arbitrary covariance.

\begin{theorem}[Relative rectangle probabilities for \(\psi_\gamma\) coordinates]\label{prop:psi-rect}
Fix \(\gamma \ge 1\) and \(K < \infty\). Suppose the independent centered random vectors \(X_1, \ldots, X_n\) have unit aggregate coordinate variances and uniform marginal sub-Weibull tails, that is, \(\max_{1 \le i \le n,\, 1 \le j \le d} \|X_{ij}\|_{\psi_\gamma} \le K\), while allowing an arbitrary correlation matrix \(R\). For \(0 < \alpha \le 1\), set \(H := H_\alpha = \log(e n d / \alpha)\) and define the ordinary-sum and self-normalized error scales
\[
 \rho_n^{(W)} := \frac{H^{3/2}\ell^{1/\gamma}}{\sqrt{n}} + n^{-2},
 \qquad
 \rho_n^{(T)} := \frac{H^{3/2}\ell^{1/\gamma}}{\sqrt{n}} + \frac{H^{1 + 2/\gamma}}{n} + n^{-2}.
\]
Then there exist constants \(c_{K,\gamma}, C_{K,\gamma} > 0\) depending only on \(K\) and \(\gamma\) such that the following relative rectangle bounds hold uniformly over all rectangles \(A\) with \(p_A := \Pp(G \notin A) \ge \alpha\).
\begin{enumerate}
\item Whenever \(\rho_n^{(W)} \le c_{K,\gamma}\), the ordinary normalized sum \(W\) satisfies
\[
 \sup_{A:\, p_A \ge \alpha} \left| \frac{\Pp(W \notin A)}{p_A} - 1 \right|
 \le C_{K,\gamma}\,\rho_n^{(W)}.
\]
\item Whenever \(\rho_n^{(T)} \le c_{K,\gamma}\), the self-normalized vector \(T\) satisfies
\[
 \sup_{A:\, p_A \ge \alpha} \left| \frac{\Pp(T \notin A)}{p_A} - 1 \right|
 \le C_{K,\gamma}\,\rho_n^{(T)}.
\]
\end{enumerate}
In particular, both relative errors vanish uniformly whenever \(H = o\bigl(n^{1/3}/\ell^{2/(3\gamma)}\bigr)\), which gives \(H = o(n^{1/3}/\ell^{2/3})\) at \(\gamma = 1\), sharpens to \(H = o(n^{1/3}/\ell^{1/3})\) at \(\gamma = 2\), and approaches the bounded range as \(\gamma \to \infty\).
\end{theorem}

\begin{proof}
We first treat \(W\). For \(\gamma = 1\), CCKK~\cite[Corollary~2]{cckk} gives the ordinary-sum comparison directly. To obtain the dependence on \(\gamma \ge 1\), we apply the clipping argument of CCKK~\cite[Appendix~D.1]{cckk} on the replicated array of dimension \(D := kd\), where \(k := \lfloor 1/p_A \rfloor\), so that \(\log(e n D) \le H\).

Cap each entry at magnitude \(u := K(4\ell)^{1/\gamma}\), preserving its sign, and write \(Q_{ij} := (|X_{ij}| - u)_+\) for the discarded magnitude. Since \((u + s)^\gamma \ge u^\gamma + s^\gamma\) for \(s \ge 0\), we obtain
\[
 \Pp(Q_{ij} > s) \le 2e^{-4\ell}e^{-(s/K)^\gamma},\qquad
 \E e^{Q_{ij}/(2K)} \le 1 + C_\gamma e^{-4\ell},\qquad
 \E Q_{ij}^2 \le C_\gamma K^2 e^{-4\ell},
\]
where the last two inequalities follow by integration. Independence of the summands, Chernoff's inequality, and a union bound over the \(D\) columns give \(\max_j\sum_i Q_{ij} \le C_{K,\gamma}H\) outside an event of probability \(O(n^{-2})\). The deterministic recentering costs at most \(n\max_{ij}\E Q_{ij} = O_{K,\gamma}(1)\) per column before division by \(\sqrt{n}\). Thus, clipping and recentering move the ordinary sum by at most \(C_{K,\gamma}H/\sqrt{n}\) in maximum norm.

Couple the original and clipped Gaussian vectors using the joint covariance of the original and centered clipped sums. Each coordinate difference has variance at most \(\max_{ij}\E Q_{ij}^2\). Consequently, the clipped marginal standard deviations are \(1 + O_{K,\gamma}(n^{-2})\), and the Gaussian displacement is \(O_{K,\gamma}(n^{-2}\sqrt{H})\) outside probability \(O(n^{-2})\). After coordinatewise rescaling, CCKK~\cite[Corollary~1]{cckk} applies to the clipped sum with envelope \(O_{K,\gamma}(\ell^{1/\gamma})\). Gaussian rectangle anti-concentration for the original vector costs at most \(C\sqrt{H}\) times the two displacements. Together these bounds give an ordinary-sum rectangle error of order \(C_{K,\gamma}H^{3/2}\ell^{1/\gamma}/\sqrt{n} + O(n^{-2})\) on the replicated array. Applying Lemma~\ref{lem:root} establishes the first claim.

We now pass from \(W\) to \(T\), writing \(W\), \(V\), and \(T\) for the \(D\)-dimensional replicated vectors. Bernstein's inequality applies to each coordinate sum because a marginal \(\psi_\gamma\) bound with \(\gamma \ge 1\) implies a \(\psi_1\) bound. For \(1 \le \gamma \le 2\), we apply the sub-Weibull sum inequality of Kuchibhotla and Chakrabortty~\cite[Theorem~3.1]{kc} with index \(\gamma/2 \le 1\) to the centered squares \(X_{ij}^2 - \E X_{ij}^2\). For \(\gamma > 2\), the squares themselves have bounded \(\psi_1\) norms, and the linear Bernstein term \(H/n\) is absorbed by \(\sqrt{H/n}\) for \(H \le n\). A union bound over the \(D\) replicated coordinates shows that, outside an event of probability \(O(n^{-2})\),
\[
 \|W\|_\infty \le C_{K,\gamma}\sqrt{H}, \qquad
 \|V - \mathbf{1}\|_\infty \le C_{K,\gamma}\bigl(\sqrt{H/n} + H^{2/\gamma}/n\bigr)
\]
whenever \(\rho_n^{(T)} \le c_{K,\gamma}\). The displacement \(\|T - W\|_\infty\) is therefore at most \(C_{K,\gamma}(H/\sqrt{n} + H^{1/2 + 2/\gamma}/n)\), which by Gaussian anti-concentration adds a boundary error of at most \(C_{K,\gamma}(H^{3/2}/\sqrt{n} + H^{1 + 2/\gamma}/n)\). Applying Lemma~\ref{lem:root} yields the second claim. Finally, since \(1 + 2/\gamma \le 3\) for all \(\gamma \ge 1\), both error scales vanish whenever \(H = o\bigl(n^{1/3}/\ell^{2/(3\gamma)}\bigr)\).
\end{proof}

Under a fixed one-sided gap, we can combine the rectangle bounds of Theorem~\ref{prop:psi-rect} with the dimension reduction of Corollary~\ref{thm:gap} to obtain dimension-uniform moderate deviations for both maxima.

\begin{corollary}[One-sided correlation gap for \(\psi_\gamma\) coordinates]\label{prop:psi-onegap}
Under the assumptions of Theorem~\ref{prop:psi-rect}, suppose further that \(R_{jk}\le1-c_0\) for all \(j\ne k\), where \(0<c_0\le1\) is fixed. For \(h\ge1\), set
\[
 r_W(h):=\frac{h^{3/2}\ell^{1/\gamma}}{\sqrt n}+n^{-2},
 \qquad
 r_T(h):=r_W(h)+\frac{h^{1+2/\gamma}}{n}.
\]
Let \(Z\) stand for either \(W\) or \(T\), and use the corresponding function \(r_Z\). There exist constants \(c,C>0\) depending only on \(K,\gamma,c_0\) such that, for \(0<\alpha\le1\) and \(H_\alpha=\log(e n d/\alpha)\),
\[
 \sup_{A:\,p_A\ge\alpha}
 \left|\frac{\Pp(Z\notin A)}{p_A}-1\right|
 \le C r_Z(H_\alpha)
 \qquad\text{whenever } r_Z(H_\alpha)\le c.
\]
For either the one-sided or the absolute maximum \(M\) and any \(b_n\ge0\), set \(J:=\ell+b_n^2\). Then, uniformly over all dimensions \(d\ge1\),
\[
 \sup_{0\le x\le b_n}
 \left|\frac{\Pp\{M(Z)>x\}}{p(x)}-1\right|
 \le C r_Z(J)
 \qquad\text{whenever } r_Z(J)\le c .
\]
In particular, the relative error vanishes for both maxima when \(b_n=o(n^{1/6}/\ell^{1/(3\gamma)})\).
\end{corollary}

\begin{proof}
The rectangle bounds follow directly from Theorem~\ref{prop:psi-rect}.

For the maxima, set \(m:=\lceil\exp(C_1J)\rceil\) as in Corollary~\ref{thm:gap}. If \(d\le m\), take \(\alpha=\phib(b_n)\) in the rectangle bound, so that \(H_\alpha\le C_{c_0}J\). If \(d>m\), Slepian's inequality gives a Gaussian one-sided exceedance probability of at least \(1-O(n^{-2})\) at \(b_n\) on the first \(m\) coordinates. Applying the rectangle bound to those coordinates with \(\alpha=1/2\) gives a sampling exceedance probability of at least \(1-Cr_Z(J)\). Both full maxima dominate the restricted one-sided maximum, which proves the dimension-uniform bound. Finally, \(1+2/\gamma\le3\), so \(J=o(n^{1/3}/\ell^{2/(3\gamma)})\) implies \(r_T(J)\to0\) throughout the stated range.
\end{proof}

We next turn to heavy-tailed observations under an arbitrary correlation matrix \(R\). Here we control the envelopes \(U_i := \|X_i\|_\infty\) through the finite-moment bound \(\max_i\E U_i^q \le K\) for some \(q > 2\), which is stronger than a marginal moment bound \(\max_{i,j} \E|X_{ij}|^q \le K\) but requires no exponential tails. The intuitive reason this setting needs a different proof is that replicating the full observation vector \(k\) times can inflate the \(q\)th moment of the replicated envelope by a factor growing with \(k\). Following CCKK~\cite[\S3.1 and Appendix~E.1]{cckk}, we condition on the observations whose maximum norm exceeds a cutoff \(\tau\) \emph{before} replicating the retained bounded array, and then control how restoring the discarded observations perturbs both the numerators and the denominators of the self-normalized sums. To explain the resulting exponent, note that truncating observations at \(\tau\) yields a bounded-sum error of order \(\tau H^{3/2}/\sqrt{n}\) from~\eqref{eq:bounded}, while restoring the discarded observations shifts the statistics by an error of order \(\sqrt{H/n}\sum_i\E[U_i\mathbf{1}_{\{U_i > \tau\}}] \lesssim \sqrt{n H}\,\tau^{1-q}\). Balancing these two terms gives \(\tau = (n/H)^{1/q}\), and substituting that choice back in makes both errors vanish when \(H^{3q-2} = o(n^{q-2})\).

\begin{theorem}[Finite envelope moment]\label{thm}
Let \(X_1, \ldots, X_n\) be independent centered random vectors in \(\R^d\) with unit aggregate coordinate variances. Fix \(q > 2\) and \(K < \infty\), and suppose \(\max_{i\le n}\E\|X_i\|_\infty^q \le K\). The aggregate correlation matrix \(R=n^{-1}\sum_{i=1}^n\operatorname{Cov}(X_i)\) is otherwise unrestricted. For \(0 < \alpha \le 1\), set \(H := H_\alpha = \log(e n d / \alpha)\) and define
\begin{equation}\label{eq:condition}
 A_n := \left(\frac{H^{3q-2}}{n^{q-2}}\right)^{1/(2q)}.
\end{equation}
Then there exist constants \(c_{K,q}, C_{K,q} > 0\) depending only on \(K\) and \(q\) such that whenever \(A_n \le c_{K,q}\),
\begin{equation}\label{eq:result}
 \sup_{A:\, p_A \ge \alpha} \left| \frac{\Pp(T \notin A)}{p_A} - 1 \right|
 \le C_{K,q}\bigl(A_n + n^{-2}\bigr).
\end{equation}
In particular, taking \(\alpha := \phib(b)\) yields the same finite-sample bound for either the one-sided or the absolute maximum \(M\) with \(H := \log(e n d) + b^2\): whenever \(A_n \le c_{K,q}\),
\[
 \sup_{0 \le x \le b} \left| \frac{\Pp\{M(T) > x\}}{p(x)} - 1 \right|
 \le C_{K,q}\bigl(A_n + n^{-2}\bigr).
\]
In both settings, the relative error tends to zero uniformly whenever \(H^{3q-2} = o(n^{q-2})\).
\end{theorem}

Our next result shows that under a fixed one-sided correlation gap, we can replace the envelope moment condition in Theorem~\ref{thm} by a marginal moment condition on individual coordinates and simultaneously enlarge the threshold range. To allow the observations to have different laws, we match each observation to a Gaussian vector with its own covariance, imposing the separation condition only on the aggregate correlation matrix \(R\).

\begin{theorem}[Self-normalized moderate deviations under a one-sided gap]\label{thm:marginal-gap}
Let \(X_1,\ldots,X_n\) be independent centered random vectors in \(\R^d\). Suppose \(R:=n^{-1}\sum_{i=1}^n\operatorname{Cov}(X_i)\) has unit diagonal and \(R_{jk}\le1-c_0\) for all \(j\ne k\), where \(0<c_0\le1\). Fix \(2<q\le3\) and suppose \(\max_{i,j}\E|X_{ij}|^q\le K\). For \(h\ge1\) and \(r>0\), write
\[
 r_q(h):=n^{1-q/2}h^{q/2},\qquad \omega(r):=\{\log(e+1/r)\}^{-1/2}.
\]
There exist constants \(c,C>0\) depending only on \(q,K,c_0\) with the following properties.

For \(0<\alpha\le1\), set \(H:=\log(e n d/\alpha)\). Whenever \(r_q(H)\le c\), the relative exit probability satisfies
\[
 \sup_{A:\,p_A\ge\alpha}\left|\frac{\Pp(T\notin A)}{p_A}-1\right|
 \le C\,\omega\bigl(r_q(H)\bigr).
\]
For either the one-sided or the absolute maximum \(M\), set \(J:=\log(en)+b_n^2\). Whenever \(r_q(J)\le c\), we have uniformly in \(d\)
\[
 \sup_{0\le x\le b_n}
 \left|\frac{\Pp\{M(T)>x\}}{\Pp\{M(G)>x\}}-1\right|
 \le C\,\omega\bigl(r_q(J)\bigr).
\]
In particular, the relative error vanishes uniformly over the indicated laws for rectangles when \(\log(ed/\alpha)=o(n^{(q-2)/q})\), and uniformly in dimension for maxima when \(b_n=o(n^{(q-2)/(2q)})\). For \(K>1\), this threshold power cannot be increased in general, even in dimension one (Su and Zhao~\cite[Lemmas~3.4 and~6.2]{sz}). A marginal moment of order \(q>3\) implies the stated third-moment bound and hence gives the range \(b_n=o(n^{1/6})\).

More generally, suppose the gap holds within each group of a prescribed partition \(C_1,\ldots,C_s\), with unrestricted correlations between groups. The relative rectangle error tends to zero whenever
\[
 \sum_{g=1}^s\{\log(e|C_g|/\alpha)\}^{q/2}=o(n^{(q-2)/2}).
\]
The same dimension-uniform threshold range for maxima holds if \(s\) is bounded.
\end{theorem}

\begin{proof}
Appendix~\ref{app:hetero} establishes an additive rectangle error at most \(C\omega(r_q(\log(2enD)))\) for the self-normalized vector in dimension \(D\) under the single-gap assumption. Fix \(A\) with \(p_A\ge\alpha\) and take \(k:=\lfloor1/p_A\rfloor\) independent copies. Concatenating the copies at each observation index preserves the marginal moments. The aggregate covariance is block diagonal with \(k\) copies of \(R\), so the gap is preserved as well. Since \(D=kd\le d/\alpha\), we have \(\log(2enD)\le2H\). Multiplying \(r\) by a fixed constant changes \(\omega(r)\) by at most a constant factor. Choosing \(c\) sufficiently small, we may apply Lemma~\ref{lem:root} to the product rectangle \(A^k\), which gives the first bound. For a prescribed partition, collect the copies of \(C_g\) in one group of size \(k|C_g|\). The grouped additive comparison in Appendix~\ref{app:hetero} then gives \(o(1)\) on \(A^k\), since \(\log(ek|C_g|)\le\log(e|C_g|/\alpha)\).

For maxima, set \(m:=\lceil\exp(C_1J)\rceil\), choosing \(C_1\) as in Corollary~\ref{thm:gap}. If \(d\le m\), take \(\alpha=\phib(b_n)\) in the rectangle bound, so that \(H\le C_{c_0}J\). If \(d>m\), Slepian's inequality on the first \(m\) coordinates gives a Gaussian one-sided exceedance probability at \(b_n\) of at least \(1-O(n^{-2})\). The additive comparison on these coordinates transfers this lower bound to the sample with error \(C\omega(r_q(J))\). Both full maxima dominate the restricted one-sided maximum throughout \(0\le x\le b_n\), and \(n^{-2}\le C\omega(r_q(J))\). This proves the second bound. For bounded \(s\), the same argument uses the grouped rectangle conclusion when \(d\le m\). When \(d>m\), retain \(\lceil m/s\rceil\) coordinates from a largest group and increase \(C_1\) if necessary. Their logarithmic dimension is \(O(J)\), so the grouped additive error tends to zero and Slepian's inequality gives the claimed range.
\end{proof}

Although Theorem~\ref{thm:marginal-gap} attains the full scalar range under marginal moments, its error rate \(\omega(\cdot)\) is logarithmic. Under the stronger uniform envelope moment bound of Theorem~\ref{thm}, the truncation argument yields a polynomial error rate in \(n\) (up to powers of \(\log n\)) over a smaller range of thresholds.

\begin{corollary}[One-sided correlation gap under a finite envelope moment]\label{cor:finite-onegap}
Under the assumptions of Theorem~\ref{thm}, suppose further that distinct coordinates satisfy a fixed one-sided correlation gap away from \(+1\), that is, \(R_{jk} \le 1-c_0\) for all \(j\ne k\), where \(0<c_0\le1\) is fixed. For any \(b_n\ge0\), set \(J:=\ell+b_n^2\) and
\[
 \widetilde A_n := \left(\frac{J^{3q-2}}{n^{q-2}}\right)^{1/(2q)}.
\]
Then there exist constants \(c_{K,q,c_0},C_{K,q,c_0}>0\) such that whenever \(\widetilde A_n\le c_{K,q,c_0}\), the relative tail bound
\[
 \sup_{0\le x\le b_n}
 \left|\frac{\Pp\{M(T)>x\}}{p(x)}-1\right|
 \le C_{K,q,c_0}\bigl(\widetilde A_n+n^{-2}\bigr)
\]
holds uniformly in \(d\) for either the one-sided or the absolute maximum \(M\). In particular, the relative error vanishes whenever \(b_n=o\bigl(n^{(q-2)/(6q-4)}\bigr)\), giving \(b_n=o(n^{1/14})\) when \(q=3\) and \(b_n=o(n^{1/10})\) when \(q=4\).
\end{corollary}

\begin{proof}
To pass from Theorem~\ref{thm} to dimension-uniform bounds for maxima, set \(m:=\lceil\exp(C_1J)\rceil\), with \(C_1\) chosen as in Corollary~\ref{thm:gap}. If \(d\le m\), take \(\alpha=\phib(b_n)\) in the rectangle bound. Then \(H\le C_{c_0}J\), and the rectangles \((-\infty,x]^d\) and \([-x,x]^d\) give the two claims. If \(d>m\), the first \(m\) coordinates inherit the envelope and gap assumptions. By Slepian's inequality as in Corollary~\ref{thm:gap}, their Gaussian one-sided maximum exceeds \(b_n\) with probability at least \(1-O(n^{-2})\). Applying the rectangle bound on these coordinates with \(\alpha=1/2\) gives a sample exceedance probability at least \(1-C_{K,q,c_0}(\widetilde A_n+n^{-2})\), since \(\log(2 e n m)\le C_{c_0}J\). Both full maxima dominate this restricted one-sided maximum, which yields the stated relative bound throughout \(0\le x\le b_n\).
\end{proof}

The proof of Theorem~\ref{thm} is given in Appendix~\ref{app:finite}. Both that proof and the later conversion to ordinary Student \(t\)-statistics rely on a Gaussian hazard comparison: a small shift in the threshold changes the tail probability of a Gaussian maximum by at most the same relative factor as for a single standard normal. Specifically, for any \(u \le v\),
\begin{equation}\label{eq:hazard}
 \frac{p(u)}{p(v)} \le \frac{\phib(u)}{\phib(v)}.
\end{equation}

To explain why~\eqref{eq:hazard} holds, consider first a nonsingular equal-variance Gaussian vector and its one-sided maximum. As shown by Chernozhukov, Chetverikov, and Kato~\cite{cck}, its density has the form \(f(t) = \phi(t) w(t)\), where \(w(t)\) is nondecreasing in \(t\). Conditioning on which coordinate achieves the maximum makes this monotonicity clear: given \(G_j = t\), the conditional distribution of \(G_k - t\) has mean \(-(1 - R_{jk})t\) and variance independent of \(t\), and since \(1 - R_{jk} \ge 0\), the probability that all other coordinates remain below \(t\) increases with \(t\). Consequently,
\[
 p(t) = \int_t^\infty \phi(s) w(s)\,ds \ge w(t)\int_t^\infty \phi(s)\,ds = w(t)\phib(t),
\]
so the hazard rate \(f(t)/p(t)\) of \(M(G)\) is at most the standard normal hazard rate \(\phi(t)/\phib(t)\). Integrating \(-\frac{d}{dt}\log p(t) \le -\frac{d}{dt}\log\phib(t)\) from \(u\) to \(v\) yields~\eqref{eq:hazard}. For the absolute maximum, we adjoin the negated coordinates \(-G_j\). Any singular Gaussian vector \(Y\) with unit marginal variances is the limit of \((Y+\eta Z)/\sqrt{1+\eta^2}\), where \(Z\) is an independent standard Gaussian of the same dimension, and continuity of the maximum passes the inequality to the limit.

Because general rectangles have different thresholds on different faces, both Theorem~\ref{thm} and Theorem~\ref{prop:bootstrap-psi} require the following unequal-threshold extension of~\eqref{eq:hazard}.

\begin{lemma}[Gaussian hazard comparison for rectangles]\label{lem:rect-hazard}
Let \(\widetilde G\) be a centered Gaussian vector in \(\R^m\) with unit coordinate variances, and define the standard normal cumulative hazard and rectangle exit probability by
\[
 \Lambda(t) := -\log\phib(t), \qquad
 p(t_1, \ldots, t_m) := \Pp\bigl(\exists j \le m : \widetilde G_j > t_j\bigr)
\]
for thresholds \(t_1, \ldots, t_m \in \R\). Lowering the thresholds to \(t_1', \ldots, t_m'\) so that \(\Lambda(t_j) - \Lambda(t_j') \le z\) for every \(j\) (with \(z > 0\)) increases the exit probability by at most a factor of \(e^z\):
\[
 p(t_1', \ldots, t_m') \le e^z\,p(t_1, \ldots, t_m).
\]
\end{lemma}

\begin{proof}
If \(z\ge\min_j \Lambda(t_j)\), then \(p(t)\ge\max_j\phib(t_j)=\exp\{-\min_j \Lambda(t_j)\}\), so \(e^zp(t)\ge1\). Suppose \(z<\min_j \Lambda(t_j)\). By the same Gaussian regularization as above, we may assume that the covariance matrix \(R\) of \(\widetilde G\) is nonsingular. By coordinatewise monotonicity, it suffices to prove the bound when \(\Lambda(t_j) - \Lambda(t_j') = z\) for every \(j\). For any threshold vector \(t\), let \(w_j(s)\) be the conditional probability that coordinate \(j\) maximizes \(\widetilde G_k - t_k\), given \(\widetilde G_j = t_j + s\). As in the equal-threshold proof of~\eqref{eq:hazard}, the regression slopes \(1 - R_{jk} \ge 0\) make \(w_j(s)\) nondecreasing in \(s\). In the winning-face decomposition of Su and Zhao~\cite[Lemma~5.4, equation~(5.12)]{sz}, the sum of the face integrals equals the exit probability itself, giving
\[
 p(t_1, \ldots, t_m) = \sum_{j=1}^m \int_0^\infty \phi(t_j + s) w_j(s)\,ds
 \ge \sum_{j=1}^m \phib(t_j) w_j(0).
\]
Now deform the thresholds along the path \(t_j(u)\) defined by \(\Lambda(t_j(u)) = \Lambda(t_j) - u\) for \(0\le u<\min_j \Lambda(t_j)\), so that \(t_j'(u) = -\phib(t_j(u))/\phi(t_j(u))\). Writing \(w_j(\cdot; u)\) for \(w_j(\cdot)\) evaluated at the deformed threshold vector \(t(u)\), the exit probability \(F(u) := p(t_1(u), \ldots, t_m(u))\) satisfies
\[
 F'(u) = -\sum_{j=1}^m \phi(t_j(u)) w_j(0; u)\,t_j'(u)
       = \sum_{j=1}^m \phib(t_j(u)) w_j(0; u) \le F(u).
\]
Integrating \(\frac{d}{du}\log F(u) \le 1\) from \(0\) to \(z\) gives \(F(z)\le e^z F(0)\), as claimed.
\end{proof}

Finally, we show that the power of \(n\) in the finite-moment condition~\eqref{eq:condition} cannot be improved in general when \(\log d\) and \(\log(1/\alpha)\) are of the same order. To construct the counterexample, we adapt the Bernoulli activation scheme of CCKK~\cite[Appendix~F.4, equation~(F.14)]{cckk} to self-normalized sums by switching off the shared random sign whenever an observation is activated. This modification makes the squared magnitude of every coordinate identical within each observation, so all \(d\) empirical denominators are exactly equal. The intuitive reason for the resulting tail discrepancy is straightforward: roughly \(L\) observations are activated with amplitude \(a\), so in the sample at least one coordinate out of \(d \approx e^L\) receives \(+a\) in every activated observation and gains a numerator shift of \(L a\), whereas in the Gaussian limit the independent component has maximum \(\sqrt{2L}\) rather than \(L\), producing a factor of \(\sqrt{2}\) difference in the exponent.

Specifically, fix \(q > 2\) and \(K > 1\), and pick \(\kappa > 0\) with \(1 + \kappa^q < K\). Set
\[
 L := n^{(q-2)/(3q-2)}, \qquad d := \lfloor e^L \rfloor, \qquad
 x := \sqrt{L}, \qquad \pi_n := L/n, \qquad a := \kappa \pi_n^{-1/q}.
\]
In each independent observation, draw a \(\operatorname{Bernoulli}(\pi_n)\) indicator \(I\) together with mutually independent Rademacher signs \(\xi_0, \eta_1, \ldots, \eta_d\) independent of \(I\), and define
\[
 Y_j := (1 - I) \xi_0 + I a \eta_j, \qquad
 \sigma^2 := 1 - \pi_n + \pi_n a^2, \qquad
 X_j := Y_j / \sigma.
\]
Each coordinate of \(X\) has mean zero and variance \(1\), and its envelope satisfies \(\E\|X\|_\infty^q = (1 - \pi_n + \kappa^q)/\sigma^q \to 1 + \kappa^q < K\). Write \(M_T := \max_{j \le d} T_j\) and \(M_G := \max_{j \le d} G_j\), where \(G \sim N(0, \operatorname{Cov}(X))\). To compare these two tails with the bootstrap, write \(M^* := \max_{j\le d}T_j^*\) for the centered Gaussian multiplier maximum defined in Section~\ref{sec:bootstrap} and \(\Pp^*\) for probability conditional on the data. Relative to the scalar Gaussian tail, Appendix~\ref{app:sharp} establishes the three limits
\[
 \frac{\Pp(M_T>x)}{\phib(x)}\to e^\kappa,\qquad
 \frac{\Pp(M_G>x)}{\phib(x)}\to e^{\sqrt{2}\,\kappa},\qquad
 \frac{\Pp^*(M^*>x)}{\phib(x)}\xrightarrow{\Pp} e^{\sqrt{2/\pi}\,\kappa}.
\]
Thus, the sampling-to-Gaussian tail ratio tends to \(e^{-(\sqrt2-1)\kappa}<1\), and the conditional multiplier tail differs from both benchmarks. Because both \(\log d\) and \(\log(1/\Pp(M_G > x))\) have order \(L = n^{(q-2)/(3q-2)}\) in this construction, no uniform enlargement of the exponent of \(n\) in condition~\eqref{eq:condition} can hold, even for the one-sided maximum. Appendix~\ref{app:sharp} also records analogous constructions for \(\psi_\gamma\) (\(\gamma \ge 1\)) and bounded envelopes.

\begin{remark}[Why self-normalization does not relax envelope moments under arbitrary covariance]\label{rem:selfnorm-sharp}
In one dimension, or in high dimensions when distinct coordinates are uncorrelated or separated by a fixed correlation gap, self-normalization eliminates exponential moment assumptions: a finite third moment suffices for relative Gaussian tail accuracy throughout \(x = o(n^{1/6})\), and a finite \(q\)th moment (\(2 < q \le 3\)) suffices throughout \(x = o(n^{(q-2)/(2q)})\) (Shao~\cite{shao99}, Jing, Shao, and Wang~\cite{jsw}, and Qiu, Chen, and Shao~\cite{qcs}). Once the correlation matrix \(R\) is unrestricted, however, self-normalization can no longer neutralize large observations uniformly across all coordinates. If \(k\) observations are activated, the unscaled columns in the construction above share the same empirical denominator \(\sqrt{n - k + k a^2}\), so the denominator inflation \(k a^2 / n\) remains negligible relative to the numerator shift \(k a / \sqrt{n}\) achieved by the largest coordinate. Thus, under \(\max_i\E\|X_i\|_\infty^q \le K\), the exponent \((q - 2)/(3q - 2)\) in Theorem~\ref{thm} is sharp for self-normalized maxima, and under a \(\psi_\gamma\) (\(\gamma \ge 1\)) envelope, the lower bound at \(L = (n/(\log n)^{2/\gamma})^{1/3}\) matches the range in Table~\ref{tab:ranges}.

Moreover, this critical exponent \((q - 2)/(3q - 2)\) coincides with the universal dimension barrier \(\log d = o(n^{(q-2)/(3q-2)})\) established by Kock~\cite{kock26} for additive uniform Gaussian approximation by arbitrary statistics under marginal \(q\)th moments and unrestricted covariance. The construction above shows that for the unmodified self-normalized statistic, the same exponent cannot be improved even under the stronger envelope moment bound \(\E\|X\|_\infty^q \le K\) when \(\log d\) and \(\log(1/\alpha)\) are of the same order.
\end{remark}

\subsection{Sharp relative error at nearby positive thresholds}
\label{sec:transition}

In this subsection, we derive sharp relative-error rates under a two-sided correlation gap when all finite face thresholds lie near a common positive level. In contrast to the logarithmic error rate of Theorem~\ref{thm:marginal-gap} and the \(n^{-1/6}\) rate of Corollary~\ref{cor:finite-onegap}, imposing a two-sided gap and restricting attention to nearby positive thresholds allows us to recover the \(n^{-1/2}\) rate of bounded observations even under a finite third envelope moment. A simultaneous test often compares all signed coordinates to a single Gaussian critical value, and here we allow the thresholds to vary slightly across faces of the rectangle. Because several coordinates may exceed simultaneously at thresholds of order $\sqrt{\log d}$, an approximation by a sum of marginal tails need not be accurate, so we compare the two joint exit probabilities directly.

Let $\mathcal I$ be a nonempty subset of $\{1,\ldots,d\}\times\{-1,1\}$. A face $f=(j,\sigma)$ imposes the constraint $\sigma y_j\le b_f$. Define
\[
 A(b) := \{y : \sigma y_j\le b_f\text{ for } f=(j,\sigma)\in\mathcal I\},
 \qquad p_R(b) := \Pp\{G\notin A(b)\}.
\]
An omitted sign leaves that side of its coordinate unrestricted. To track the row envelope as the dimension or the row laws vary, define
\[
 M_q := \left(\frac1n\sum_{i=1}^n\E\|X_i\|_\infty^q\right)^{1/q},
 \qquad R_q := \sum_{i=1}^n\E\|X_i/\sqrt n\|_\infty^q
           = n^{1-q/2}M_q^q .
\]
Because the coordinates are standardized to have unit aggregate variances, Jensen's inequality gives $M_q\ge1$, and $M_q$ may increase with $n$ or $d$.

\begin{theorem}[Rectangle exits at nearby thresholds]\label{thm:transition}
Let the rows be independent and centered, and let $R=n^{-1}\sum_i\operatorname{Cov}(X_i)$ have unit diagonal and satisfy $|R_{jk}|\le 1-c$ for $j\ne k$, with $0<c\le1$. Fix $a>0$ and $2<q\le3$. There is a relative threshold tolerance $\delta_c>0$ depending only on $c$, and one admissible choice is $\delta_c=c/1024$. The following bound holds with constants $C,\eta_0>0$ depending only on $a,c,q$. Suppose $x\ge1$, $x^2\ge a\log(ed)$, and $|b_f-x|\le\delta_c x$ on every included face. Set
\[
 H_x := \log(end)+x^2,\qquad z := 1+x,\qquad \eta := n^{1-q/2}(M_q H_x/z)^q .
\]
If $\eta\le\eta_0$, then
\[
 \left|\frac{\Pp\{T\notin A(b)\}}{p_R(b)}-1\right|\le C\eta .
\]
At $x^2\asymp\log(ed)\gtrsim\log(en)$, we have $H_x\asymp (1+x)^2$, so the relative error is $O(M_q^q n^{1-q/2}(1+x)^q)$ whenever this quantity is sufficiently small. The implied constant depends only on $a,c,q$ and the comparison constants.
\end{theorem}

Table~\ref{tab:ranges} takes the envelope moment bound to be fixed. When $M_q$ grows, the sufficient rectangle range becomes $H=o(n^{(q-2)/q}/M_q^2)$, since $H=\log(e n d/\alpha)\ge\log(ed)\asymp x^2$ in the transition. Note that the bound itself uses the actual face thresholds and does not depend on the prescribed floor $\alpha$: any included face gives $p_R(b)\ge\phib((1+\delta_c)x)$, so taking $\alpha=p_R(b)$ yields $H\asymp x^2$ and recovers the threshold condition up to constants.

Note also that the two-sided gap still permits a singular correlation matrix $R$, and the restriction on the finite face thresholds enters through the Gaussian geometry. To explain, suppose $G_1,G_2$ are independent standard normals and $G_3=(G_1+G_2)/\sqrt2$. Then the faces with thresholds $x,x,\sqrt2 x$ meet on the Gaussian support. When all thresholds are sufficiently close to $x>0$, however, a nearly singular triple of faces can meet only where its Gaussian density is small. Appendix~\ref{app:transition} uses this geometric property to control the comparison in units of $p_R(b)$, including when $p_R(b)$ tends to zero.

Taking all upper faces, or all upper and lower faces, in Theorem~\ref{thm:transition} yields the sharp relative error at the critical values of both maxima.
\begin{corollary}[Relative error for maxima at the transition]\label{cor:transition}
Under the assumptions of Theorem~\ref{thm:transition}, suppose $x^2\asymp\log(ed)\gtrsim\log(en)$. For either maximum $M$,
\[
 \left|\frac{\Pp\{M(T)>x\}}{\Pp\{M(G)>x\}}-1\right|
 \le C M_q^q n^{1-q/2}(1+x)^q
\]
whenever $M_q(1+x)/n^{1/2-1/q}$ is sufficiently small. The bound vanishes if
\[
 M_q x=o(n^{1/2-1/q}),\qquad\text{equivalently}\qquad
 M_q^2\log(ed)=o(n^{1-2/q})
\]
in this transition. With its comparison constants fixed, the bound hence vanishes uniformly over transition thresholds $x\le b_n$ if $b_n=o(n^{(q-2)/(2q)}/M_q)$.
\end{corollary}
\begin{proof}
Set $b_f=x$ for each included face. Taking all upper faces gives $A(b)=(-\infty,x]^d$, and taking all upper and lower faces gives $A(b)=[-x,x]^d$.
\end{proof}

To illustrate the gain from the two-sided gap, consider $q=3$, $d=n^\kappa$ with fixed $\kappa>0$, and $x^2\asymp\log d$. Corollary~\ref{cor:transition} gives $O(M_3^3(\log n)^{3/2}/\sqrt n)$, which vanishes for $M_3=o(n^{1/6}/\sqrt{\log n})$. With a fixed uniform third envelope moment, the one-sided-gap bound in Corollary~\ref{cor:finite-onegap} is of order $n^{-1/6}(\log n)^{7/6}$, whereas under the two-sided gap Corollary~\ref{cor:transition} improves this to $n^{-1/2}(\log n)^{3/2}$. The example in Appendix~\ref{sec:matching-transition-lower} attains the latter rate for both maxima, even with identity correlation, at fixed significance and at vanishing tail probabilities. In addition, Appendix~\ref{sec:transition-antipodal} shows that an absolute maximum under a one-sided gap can have error of order $n^{-1/6}\sqrt{\log n}$ at the same threshold scale, demonstrating that the improvement is indeed due to the two-sided gap. Since both common-threshold rectangles belong to the class in Theorem~\ref{thm:transition}, the matching lower bound applies to that rectangle class as well.

\section{Bootstrap Approximation}\label{sec:bootstrap}

In this section, we develop Gaussian multiplier bootstrap approximations for the rectangle exit probabilities and critical values studied in Section~\ref{sec:gaussian}. We organize the section into three subsections. Subsection~3.1 establishes simultaneous relative bootstrap bounds over all rare rectangles via relative contrast discrepancies. Subsection~3.2 drops all contrast assumptions and establishes conditional relative consistency for any prescribed deterministic rectangle under the observation envelopes of Section~\ref{sec:gaussian}. Subsection~3.3 establishes relative size validity when the critical value is estimated from the same sample as the test statistic, together with a dimension-uniform conditional bound under a fixed one-sided correlation gap.

The results in Section~\ref{sec:gaussian} approximate the distributions of the ordinary sum \(W\) and the self-normalized vector \(T\) over rectangles by a Gaussian vector \(G \sim N(0, R)\) whose correlation matrix \(R\) is unknown in practice. To estimate these Gaussian tail probabilities from the sample, let \(e_1, \ldots, e_n\) be independent standard normal multipliers, independent of the data \(X_1, \ldots, X_n\). Writing \(\bar X := n^{-1}\sum_{i=1}^n X_i\), we define the centered Gaussian multiplier statistic
\[
 T_j^* := \frac{\sum_{i=1}^n e_i (X_{ij} - \bar X_j)}{\bigl\{\sum_{i=1}^n (X_{ij} - \bar X_j)^2\bigr\}^{1/2}},
\]
again setting \(0/0 := 0\). Let \(\Pp^*(\cdot) := \Pp(\cdot \mid X_1, \ldots, X_n)\) denote probability conditional on the sample. Holding \(X_1, \ldots, X_n\) fixed, the denominator does not depend on the normal weights \(e_i\), so whenever all empirical variances are positive, the conditional distribution of \(T^*\) given the sample is centered Gaussian with the sample correlation matrix. Thus, validating the bootstrap reduces to comparing two Gaussian vectors, one with the sample correlation matrix and one with the population correlation matrix \(R\).

In what follows, we also use \(G^*\) for unstandardized multiplier sums (divided by \(\sqrt{n}\), matching the ordinary sum \(W\)) and variants that omit centering at \(\bar X_j\). Throughout this section, the observations are independent and centered, and their aggregate covariance \(R = n^{-1}\sum_i\operatorname{Cov}(X_i)\) has unit diagonal. Together with Proposition~\ref{prop:oneboot} in Appendix~\ref{app:onegap} (which handles bounded observations under a fixed one-sided gap), Theorems~\ref{thm:bridge} and~\ref{prop:bootstrap-psi} below show that all three unrestricted-covariance ranges in panel~A of Table~\ref{tab:ranges} carry over to the conditional multiplier law.

\subsection{Simultaneous comparison over rectangles}\label{sec:simultaneous}

In this subsection, we establish a single high-probability event on which the conditional multiplier distribution is simultaneously accurate in relative terms for all rectangles with Gaussian exit probability at least \(\alpha\). When two coordinates of \(G\) are highly correlated, a small additive error in their covariance can distort the relative probability that \(G\) crosses one face of a rectangle without crossing the other. To measure how accurately the sample resolves nearby faces, let \(\mathbf{e}_1, \ldots, \mathbf{e}_d\) denote the standard basis vectors in \(\R^d\), collect all individual coordinates and pairwise sums and differences into the contrast set
\[
 \mathcal V := \{\mathbf{e}_j : 1 \le j \le d\} \cup \{\mathbf{e}_j - \mathbf{e}_k, \mathbf{e}_j + \mathbf{e}_k : 1 \le j < k \le d\},
\]
and write \(\sigma_v^2 := v^\top R v\) for the population variance of contrast \(v\). Including both differences \(\mathbf{e}_j - \mathbf{e}_k\) and sums \(\mathbf{e}_j + \mathbf{e}_k\) accounts for both nearly identical pairs (\(R_{jk} \approx +1\)) and nearly opposite pairs (\(R_{jk} \approx -1\)), both of which affect two-sided rectangles.

For \(G \sim N(0, R)\), recall the Gaussian width \(g_R = \E\norm{G}_\infty\), and define the standardized contrast width and the tail-adjusted squared width by
\[
 s_R := \E \max_{v \in \mathcal V:\, \sigma_v > 0} \frac{|v^\top G|}{\sigma_v}, \qquad
 \Gamma_\alpha := \bigl(g_R + \sqrt{2\log(1/\alpha)}\bigr)^2.
\]
Here \(g_R\) measures the effective size of the coordinate set itself, whereas \(s_R\) measures the effective complexity of the standardized contrast set \(\mathcal V\) and governs the difficulty of estimating all contrast variances from the data. Under \(k\)-fold replication, the Gaussian width increases from \(g_R\) to at most \(\sqrt{\Gamma_\alpha}\), whereas the sample estimates the covariance matrix only once, in the original dimension \(d\).

Our starting point is a general relative Gaussian comparison in terms of contrast discrepancies. For any candidate covariance matrix \(S\), define its relative contrast discrepancy by
\[
 \Delta_{\mathcal V}(S, R) := \inf\bigl\{ h \ge 0 : |v^\top (S - R) v| \le h\,\sigma_v^2 \text{ for every } v \in \mathcal V \bigr\},
\]
with \(\inf \emptyset := +\infty\), so that any contrast with \(\sigma_v = 0\) must also satisfy \(v^\top S v = 0\) for \(\Delta_{\mathcal V}(S, R)\) to be finite. Lopes and Masini~\cite{lm} introduced this family of contrasts to measure covariance error for Gaussian comparison. For \(Z_S \sim N(0, S)\), combining Chernozhukov and Koike~\cite[Proposition~5]{intrinsic} with Lemma~\ref{lem:root} yields
\begin{equation}\label{eq:intrinsicrelative}
 \sup_{A:\, p_A \ge \alpha}
 \left| \frac{\Pp(Z_S \notin A)}{p_A} - 1 \right|
 \le C\,\Gamma_\alpha\, \Delta_{\mathcal V}(S, R)
\end{equation}
whenever the right-hand side is sufficiently small. The intuitive reason~\eqref{eq:intrinsicrelative} holds without inflating \(\Delta_{\mathcal V}(S, R)\) is that in a block-diagonal replication \(I_k \otimes S\) versus \(I_k \otimes R\), the variance of any signed contrast connecting two different blocks is simply the sum of the two marginal variances, so the maximum relative contrast error over the \(kd\)-dimensional replicated space equals \(\Delta_{\mathcal V}(S, R)\). At the same time, the squared Gaussian width in the replicated space is at most \(\Gamma_\alpha\). Applying~\eqref{eq:intrinsicrelative} conditionally to the raw empirical second-moment matrix \(\widehat S_{\mathrm{raw}} := n^{-1}\sum_{i=1}^n X_i X_i^\top\) or the centered empirical covariance matrix \(\widehat S := n^{-1}\sum_{i=1}^n (X_i - \bar X)(X_i - \bar X)^\top\) therefore yields simultaneous relative control over all rectangles.

We next apply~\eqref{eq:intrinsicrelative} to unbounded observations whose standardized contrasts have uniform \(\psi_\gamma\) tails. Specifically, for each \(v\in\mathcal V\) with \(\sigma_v>0\), write \(Z_{iv}:=v^\top X_i/\sigma_v\) and suppose \(\max_i\|Z_{iv}\|_{\psi_\gamma}\le K\), where \(\gamma\ge1\). By the definition of \(R\), we have \(n^{-1}\sum_i\E Z_{iv}^2=1\). For \(u\ge1\), set \(L_u:=\log(ed)+u\). With probability at least \(1-2e^{-u}\), both the raw and centered empirical covariance matrices satisfy
\begin{equation}\label{eq:unboundedcontrast}
 \Delta_{\mathcal V}(\widehat S, R) \le C_{K,\gamma} \bigl\{\sqrt{L_u / n} + L_u^{2/\gamma} / n\bigr\},
 \qquad L_u\le n.
\end{equation}
To verify~\eqref{eq:unboundedcontrast}, for \(1\le\gamma\le2\) we apply the sum inequality of Kuchibhotla and Chakrabortty~\cite[Theorem~3.1]{kc} with index \(\gamma/2\) to the independent centered squares \(Z_{iv}^2-\E Z_{iv}^2\). For \(\gamma>2\), the centered squares have bounded \(\psi_1\) norms, so Bernstein's inequality applies and its linear term \(L_u/n\) is at most \(\sqrt{L_u/n}\). Because the \(Z_{iv}\) have bounded \(\psi_1\) norms for every \(\gamma\ge1\), a second application of Bernstein's inequality bounds the squared sample mean \((n^{-1}\sum_i Z_{iv})^2\), the term subtracted by centering, by \(C_{K,\gamma}L_u/n\). A union bound over at most \(d^2\) contrasts gives~\eqref{eq:unboundedcontrast}. If \(\sigma_v=0\), then \(\sum_i\E(v^\top X_i)^2=0\), so this contrast vanishes almost surely in every observation. Thus, combining~\eqref{eq:intrinsicrelative} and~\eqref{eq:unboundedcontrast} gives a simultaneous relative bootstrap bound under arbitrary covariance, and empirical coordinate standardization contributes the same order by the weighted face-shift argument in Appendix~\ref{app:boot}.

As an illustration with only fourth moments, consider elliptical observations \(X_i=A(r_i\Theta_i)\) with a common deterministic matrix \(A\), where the pairs \((r_i,\Theta_i)\) are independent and each direction \(\Theta_i\) is uniform on the unit sphere in \(\R^m\) and independent of its nonnegative radius \(r_i\) (whose law may vary with \(i\)). Normalize \(n^{-1}\sum_i\E r_i^2=m\), so that \(R=AA^\top\), and write \(\kappa_4:=(nm^2)^{-1}\sum_i\E r_i^4\). The equal-weight mixture of the observation laws is elliptical with the same matrix \(A\) and standardized radial fourth moment \(\kappa_4\). Applying the expectation form of~\eqref{eq:mixture-transfer} to the squared standardized contrasts transfers the bound of Chernozhukov and Koike~\cite[Appendix~F]{intrinsic} for this mixture to the original observations, giving
\[
 \E\Delta_{\mathcal V}(\widehat S_{\mathrm{raw}},R)
 \le C(1+s_R)^2\sqrt{\kappa_4/n}.
\]
By~\eqref{eq:intrinsicrelative}, the raw multiplier exit probabilities are therefore simultaneously relatively consistent for their Gaussian targets whenever \(\Gamma_\alpha(1+s_R)^2\sqrt{\kappa_4/n}\to0\).

Our main simultaneous result for bounded observations accommodates standardized contrasts \(v^\top X_i / \sigma_v\) that may grow logarithmically as \(\sigma_v\) approaches zero. Following Chernozhukov and Koike~\cite[Theorem~3]{intrinsic}, clustering nearly coincident faces at a fine resolution on \(k\) replicated blocks yields the following theorem.

\begin{theorem}[Intrinsic multiplier comparison]\label{prop:intrinsic-multiplier}
Let \(X_1,\ldots,X_n\) be independent centered vectors whose aggregate covariance \(R=n^{-1}\sum_i\operatorname{Cov}(X_i)\) has unit diagonal. Suppose \(\|X_i\|_\infty\le B\) almost surely for every \(i\). Assume further that every nonzero pairwise sum or difference contrast is bounded by a logarithmic multiple of its standard deviation, in the sense that for some \(K \ge 1\) and \(a \ge 0\),
\[
 \max_{i\le n}\norm{v^\top X_i}_{L^\infty} \le
 K \sigma_v \bigl\{\log(e + 1/\sigma_v)\bigr\}^a,
 \qquad v = \mathbf{e}_j \pm \mathbf{e}_k,\quad j < k,\quad \sigma_v > 0.
\]
Define
\[
 \eta_n(u) := \ell^a\,\frac{s_R + \sqrt{u}}{\sqrt{n}}
         + \ell^{2a}\,\frac{s_R^2 \ell + u}{n}, \qquad u \ge 1.
\]
Let \(G^*\) be generated using either the raw or the centered empirical covariance matrix, optionally standardized by its own coordinate standard deviations. Then there exist constants \(c_{B,K,a}, C_{B,K,a} > 0\) depending only on \(B, K, a\) such that with probability at least \(1 - 2 e^{-u}\), simultaneously for all of these choices and for all \(0 < \alpha \le 1\) satisfying \(\Gamma_\alpha \eta_n(u) \le c_{B,K,a}\),
\[
 \Delta_\alpha^*
 := \sup_{A:\, p_A \ge \alpha}
 \left| \frac{\Pp^*(G^* \notin A)}{p_A} - 1 \right|
 \le C_{B,K,a}\,\Gamma_\alpha \eta_n(u),
\]
where \(A\) ranges over all rectangles in \(\R^d\).
\end{theorem}

In Theorem~\ref{prop:intrinsic-multiplier}, the extra cost of moving into the rare tail is borne entirely by \(\Gamma_\alpha = (g_R + \sqrt{2\log(1/\alpha)})^2\), while the contrast width \(s_R\) remains in the original dimension \(d\) because the empirical covariance is estimated once from the sample. In particular, when \(a = 0\), every standardized contrast is uniformly bounded by \(K\) and \(\eta_n(u)\) reduces to \((s_R + \sqrt{u})/\sqrt{n} + (s_R^2\ell + u)/n\) with no extra \(\ell^a\) factors. Appendix~\ref{app:boot} gives the complete proof.

\subsection{Conditional probabilities of prescribed tails}

In this subsection, we drop all contrast assumptions and establish conditional relative consistency of the multiplier bootstrap for any prescribed deterministic rectangle \(A\). Write \(\widehat p_A := \Pp^*(T^* \notin A)\). The main difficulty in applying replication here is that every conditional replicate of \(T^*\) must use the same observed sample \(X_1, \ldots, X_n\), so the replicated blocks are conditionally independent given the data but not unconditionally independent. To explain how we bridge this gap, we truncate the observations to bounded vectors \(Y_1, \ldots, Y_n\) (with population and empirical second-moment matrices \(S\) and \(\widehat S\)) and introduce independent Rademacher signs \(\epsilon_{ir}\) across observations \(i\) and replicates \(r = 1, \ldots, \nu\) to form signed sums \(W^{(r)} := n^{-1/2}\sum_{i=1}^n \epsilon_{ir} Y_i\). Holding the sample fixed and averaging over the signs makes \((W^{(1)}, \ldots, W^{(\nu)})\) approximate \(\nu\) conditionally independent bootstrap draws with covariance \(I_\nu \otimes \widehat S\). Averaging unconditionally over both the data and the signs keeps the summands independent while the signs eliminate cross-block correlations, yielding covariance \(I_\nu \otimes S\). Comparing both views via CCKK gives \(\E[(1 - \widehat p_A)^\nu] \to (1 - p_A)^\nu\) for \(\nu = k\) and \(\nu = 2k\), which drives the mean squared error \(\E\bigl[\{(1 - \widehat p_A)^k - (1 - p_A)^k\}^2\bigr]\) to zero.

\begin{theorem}[Conditional Gaussian approximation for a prescribed rectangle]\label{thm:bridge}
Let \(X_1, \ldots, X_n\) be independent centered vectors with unit aggregate coordinate variances, \(n^{-1}\sum_i \E X_{ij}^2=1\) for every \(j\), and set \(H := \log(e n d / \alpha)\) for \(0 < \alpha \le 1\).
\begin{enumerate}
\item In the bounded-envelope case, suppose \(\max_{i\le n}\|X_i\|_\infty \le B\) almost surely for a fixed \(B < \infty\), and define \(\delta_n := H^{3/2}/\sqrt{n} + n^{-2}\). Then there exist constants \(c_B, C_B > 0\) such that whenever \(\delta_n \le c_B\) and \(0 < \varepsilon \le 1/2\),
\[
 \sup_P\ \sup_{A:\, p_A \ge \alpha}
 \Pp_P\!\left( \left| \frac{\widehat p_A}{p_A} - 1 \right| > \varepsilon \right)
 \le \frac{C_B}{\varepsilon^2}\,\delta_n.
\]
\item In the finite-moment case, suppose \(n^{-1}\sum_{i=1}^n \E\|X_i\|_\infty^q \le K\) for fixed constants \(q > 2\) and \(K < \infty\), and define \(\delta_n := \bigl(H^{3q-2}/n^{q-2}\bigr)^{1/(2q)} + n^{-2}\). Then there exist constants \(c_{K,q}, C_{K,q} > 0\) such that whenever \(\delta_n \le c_{K,q}\) and \(0 < \varepsilon \le 1/2\),
\[
 \sup_P\ \sup_{A:\, p_A \ge \alpha}
 \Pp_P\!\left( \left| \frac{\widehat p_A}{p_A} - 1 \right| > \varepsilon \right)
 \le \frac{C_{K,q}}{\varepsilon^2}\,\delta_n.
\]
\end{enumerate}
In both statements, \(P\) ranges over the stated laws and both suprema sit outside the probability. In particular, \(\widehat p_A / p_A \to 1\) in probability whenever \(H^3 = o(n)\) in the bounded case or \(H^{3q-2} = o(n^{q-2})\) in the finite-moment case. Both concentration bounds also hold with \(\widehat p_A\) replaced by \(\Pp^*(G^* \notin A)\) for the unstandardized raw or centered Gaussian multiplier \(G^*\). In the bounded case, Theorems~\ref{thm:bounded-ordinary} and~\ref{prop:bounded} also give convergence relative to the corresponding sampling exit probability for \(W\) or \(T\). In the finite-moment case, Theorem~\ref{thm} gives convergence relative to \(\Pp_P(T\notin A)\) when \(\max_i\E\|X_i\|_\infty^q\le K\) and \(H^{3q-2}=o(n^{q-2})\).
\end{theorem}

Thus, Theorem~\ref{thm:bridge} applies uniformly to any prescribed sequence of rectangles whose exit probabilities may vanish as \(n \to \infty\). Appendix~\ref{app:boot} carries out the two-moment comparison for \(\nu = k\) and \(\nu = 2k\) and applies Lemma~\ref{lem:root} to recover \(\widehat p_A / p_A \to 1\) in probability.

We next show that under marginal \(\psi_\gamma\) tails with \(\gamma \ge 1\), the truncation cutoff need depend only on \(n\), at scale \(\ell^{1/\gamma}\), even when \(d\) grows exponentially in a power of \(n\). Such a small cutoff cannot be justified by a union bound over \(d \approx \exp(n^{1/3})\) columns, which cannot keep \(\max_{i,j}|X_{ij}| \le C\ell^{1/\gamma}\). Instead, we rely on a conditional property of Gaussian multipliers: even conditional on the rare event that \(G^*\) leaves the rectangle \(A\), the largest absolute multiplier \(\max_i |e_i|\) remains at most \(O(\sqrt{\log(en)})\) with probability tending to \(1\), allowing us to control the total contribution of the truncated observations coordinate by coordinate.

\begin{theorem}[Marginal \(\psi_\gamma\) multiplier approximation]\label{prop:bootstrap-psi}
Fix \(\gamma \ge 1\) and \(K < \infty\). Suppose the random vectors \(X_1, \ldots, X_n\) are independent and centered, with unit aggregate coordinate variances (\(n^{-1}\sum_{i=1}^n \E X_{ij}^2 = 1\)) and uniform marginal sub-Weibull tails (\(\max_{i,j} \|X_{ij}\|_{\psi_\gamma} \le K\)). For any deterministic sequence of rectangles \(A\) with \(p_A \ge \alpha = \alpha_n > 0\), let \(H := \log(e n d / \alpha)\). If \(H = o\bigl(n^{1/3}/\ell^{2/(3\gamma)}\bigr)\), then
\[
 \frac{\Pp^*(G^* \notin A)}{p_A} \longrightarrow 1
 \qquad \text{in probability}.
\]
Here \(G^*\) may use either the raw or the centered empirical covariance matrix, with optional empirical coordinate standardization. The convergence in probability is uniform over all distributions satisfying the stated assumptions and all deterministic rectangles \(A\) with \(p_A \ge \alpha\).
\end{theorem}

Thus, a uniform marginal \(\psi_\gamma\) bound (\(\gamma \ge 1\)) gives prescribed-tail multiplier consistency throughout the arbitrary-covariance \(\psi_\gamma\) range in panel~A of Table~\ref{tab:ranges}. Appendix~\ref{app:boot} proves this result by tilting the Gaussian multipliers conditional on a rectangle exit to justify truncation at order \(\ell^{1/\gamma}\).

\subsection{Critical values estimated from the same sample}

In this subsection, we establish relative size validity when the critical value is estimated from the same sample as the test statistic. Convergence \(\widehat p_A / p_A \to 1\) in probability is not by itself enough to validate such a test, because the event that the bootstrap quantile is inaccurate can depend on \(M(T)\).

To explain the additional control needed, fix \(0 < \alpha \le 1/4\) and let \(q^*_{1-\alpha}\) be the conditional \((1-\alpha)\)-quantile of \(M(T^*)\). Suppose first that the sampling relative error between \(M(T)\) and \(M(G)\) is at most \(r\) at all thresholds whose Gaussian tail probability lies in \([\alpha/2, 2\alpha]\). Suppose also that, outside an exceptional event of probability at most \(\beta\), the bootstrap relative error is at most \(\delta < 1/4\) at the two deterministic population quantiles \(q_- < q_+\) defined by
\[
 p(q_-) = \frac{\alpha}{1 - \delta}, \qquad p(q_+) = \frac{\alpha}{1 + \delta}.
\]
Both quantiles are positive and uniquely defined: for any nontrivial centered Gaussian vector (even with a singular covariance matrix), the maximum \(M(G)\) is positively homogeneous, and the Gaussian law assigns positive probability to every relatively open neighborhood in its support. Its distribution function is therefore continuous and strictly increasing on \((0, \infty)\).

On the good event where the bootstrap relative error at \(q_-\) and \(q_+\) is at most \(\delta\), we have
\[
 \Pp^*\{M(T^*) > q_+\} \le (1 + \delta) p(q_+) = \alpha = (1 - \delta) p(q_-) \le \Pp^*\{M(T^*) > q_-\}.
\]
On this event, the conditional maximum has a positive upper tail at \(q_-\). At least one conditional coordinate variance is therefore positive, so the conditional Gaussian tail is strictly decreasing at positive thresholds by the same support argument. This inequality brackets the bootstrap quantile between the two deterministic thresholds, \(q_- \le q^*_{1-\alpha} \le q_+\). On that event, the rejection event \(\{M(T) > q^*_{1-\alpha}\}\) is sandwiched between \(\{M(T) > q_+\}\) and \(\{M(T) > q_-\}\). Applying the sampling approximation at \(q_-\) and \(q_+\) and adding the failure probability \(\beta\) gives
\begin{equation}\label{eq:bootsize}
 \left| \frac{\Pp\{M(T) > q^*_{1-\alpha}\}}{\alpha} - 1 \right|
 \le C(r + \delta) + \frac{\beta}{\alpha}.
\end{equation}
The term \(\beta/\alpha\) reflects the reuse of the same sample for both \(M(T)\) and \(q^*_{1-\alpha}\): on the exceptional event of probability \(\beta\) where the bootstrap quantile is inaccurate, the test can reject with conditional probability up to \(1\), adding up to \(\beta\) to the overall rejection probability. When \(\alpha \to 0\), this additive leak is negligible relative to \(\alpha\) only if \(\beta = o(\alpha)\). Under Theorem~\ref{prop:intrinsic-multiplier}, we may take \(\beta = 2 e^{-u}\), so relative size validity follows whenever \(r = o(1)\), \(e^{-u} = o(\alpha)\), and \(\Gamma_{\alpha/2} \eta_n(u) = o(1)\).

For a nested family of rectangles \(\{A(x)\}_{x>0}\), write \(p(x)\) and \(p^*(x)\) for the population Gaussian and conditional bootstrap exit probabilities. Even when \(p\) is continuous and strictly decreasing, \(p^*\) can be constant at \(\alpha\) on an interval. Choose \(\delta<\varepsilon<1/4\) and positive brackets satisfying \(p(q_-)=\alpha/(1-\varepsilon)\) and \(p(q_+)=\alpha/(1+\varepsilon)\). If the bootstrap relative error is at most \(\delta\) at these two rectangles on the good event, then
\[
 p^*(q_-)\ge (1-\delta)p(q_-)>\alpha,
 \qquad p^*(q_+)\le (1+\delta)p(q_+)<\alpha.
\]
Monotonicity now brackets the left conditional quantile, so the right side of~\eqref{eq:bootsize} becomes \(C(r+\varepsilon)+\beta/\alpha\). For \(\delta>0\) one can choose \(\varepsilon\le 2\delta\), retaining the stated order. Weighted maxima \(\max_{1\le j\le d}|T_j|/w_j\) with \(w_j>0\) give one such family for unequal-width simultaneous confidence bands.

Combining~\eqref{eq:bootsize} with our rectangle sampling theorems and exponential covariance concentration yields the following relative size validity theorem for same-sample multiplier critical values.

\begin{theorem}[Relative size validity of same-sample multiplier critical values]\label{thm:same-sample-size}
Let \(X_1, \ldots, X_n\) be independent centered random vectors with unit aggregate coordinate variances, let \(0 < \alpha = \alpha_n \le 1/4\), and set \(H := \log(e n d / \alpha)\). Let \(q^*_{1-\alpha}\) be the conditional \((1-\alpha)\)-quantile of \(M(T^*)\) for either the one-sided or the absolute maximum \(M\). Then
\[
 \Pp\{M(T) > q^*_{1-\alpha}\} = \alpha\{1 + o(1)\}
\]
under each of the following regimes:
\begin{enumerate}
\item \emph{Bounded coordinates, arbitrary covariance:} \(\|X_i\|_\infty \le B\) almost surely for a fixed \(B < \infty\), and \(H = o(n^{1/5})\).
\item \emph{Bounded coordinates with a fixed one-sided correlation gap:} for fixed \(B<\infty\) and \(0<c_0\le1\), \(\|X_i\|_\infty\le B\) almost surely, \(R_{jk}\le1-c_0\) for \(j\ne k\), and \(H=o(n^{1/3})\).
\item \emph{Sub-Weibull contrasts, arbitrary covariance:} for fixed \(K<\infty\) and \(\gamma\ge1\), every \(v\in\mathcal V\) with \(\sigma_v>0\) satisfies \(\max_i\|v^\top X_i/\sigma_v\|_{\psi_\gamma}\le K\), and \(H = o\bigl(n^{1/3}/\ell^{2/(3\gamma)}\bigr)\).
\end{enumerate}
In all three regimes, the same relative size accuracy holds for the maximum \(M(W)\) of the ordinary sum calibrated by the unstandardized centered multiplier \(G^*\).
\end{theorem}

\begin{proof}
For the first regime, let \(\widehat R\) be the centered empirical correlation matrix. By Bernstein's inequality for the coordinate means and pairwise products, outside an event of probability at most \(C d^2 e^{-4H} = o(\alpha)\), all centered empirical marginal variances are at least \(1/2\) and \(\Delta := \|\widehat R - R\|_{\max} \le C_B\sqrt{H/n}\). On this event, fix a rectangle \(A\) with \(p_A \ge \alpha/2\) and take \(k := \lfloor 1/p_A \rfloor\) independent copies of each Gaussian vector, conditionally on the sample for the multiplier copies. The event that all copies belong to \(A\) is an orthant event on their signed coordinates in dimension \(D = 2kd\). Signing the coordinates preserves the maximum entrywise covariance error \(\Delta\), and entries between distinct blocks are zero for both vectors. The Gaussian comparison of Chernozhukov, Chetverikov, Kato, and Koike~\cite[Proposition~2.1]{cckk22} therefore bounds the additive probability error on \(A^k\) by \(C\sqrt{\Delta}\log(eD) \le C_B(H^5/n)^{1/4}\). Lemma~\ref{lem:root} gives the same order of relative error simultaneously over these rectangles. The same Bernstein bound controls \(\|\widehat S - R\|_{\max} \le C_B\sqrt{H/n}\) for the centered empirical covariance \(\widehat S\) of the unstandardized multiplier \(G^*\). Theorem~\ref{prop:bounded} (for \(T\)) and Theorem~\ref{thm:bounded-ordinary} (for \(W\)) give \(r = o(1)\) at the two bracketing thresholds, so~\eqref{eq:bootsize} yields relative size accuracy for both \(M(T)\) and \(M(W)\) whenever \(H = o(n^{1/5})\).

For the second regime, apply Proposition~\ref{prop:oneboot} at tail level \(\alpha/2\) with \(u=2\log(en/\alpha)\). Then \(L_u=O(H)\), \(H_{\alpha/2}=O(H)\), and \(g_{\alpha/2}=O(\sqrt H)\). The conditional relative error is at most \(C_{B,c_0}(H^{3/2}/\sqrt n+n^{-2})=o(1)\) outside an event of probability \(2e^{-u}=o(\alpha)\). Theorems~\ref{thm:bounded-ordinary} and~\ref{prop:bounded} give the same order of sampling error at the two bracketing thresholds, and~\eqref{eq:bootsize} yields the claim.

For the third regime, taking \(v = \mathbf{e}_j \in \mathcal V\) supplies the uniform marginal \(\psi_\gamma\) bound needed for Theorem~\ref{prop:psi-rect}. Set \(u:=2\log(en/\alpha)\), so that \(L_u=O(H)\) and the exceptional probability is \(o(\alpha)\). Since \(\Gamma_{\alpha/2}=O(H)\), the contrast bound~\eqref{eq:unboundedcontrast} gives relative multiplier error \(O_{K,\gamma}(H^{3/2}/\sqrt n+H^{1+2/\gamma}/n)\). Both terms vanish in the stated range for \(H\), and Theorem~\ref{prop:psi-rect} gives the corresponding sampling approximation. Applying~\eqref{eq:bootsize} completes the proof.
\end{proof}

\begin{remark}[Same-sample versus split-sample critical values at vanishing \(\alpha\)]\label{rem:same-sample-tails}
At a fixed significance level \(\alpha\), the standard high-dimensional bootstrap argument of Chernozhukov, Chetverikov, and Kato~\cite{cck13} uses the same deterministic quantile sandwich as~\eqref{eq:bootsize} in additive form, yielding an error of order \(r + \delta + \beta\) so that convergence in probability (\(\beta = o(1)\)) suffices. When \(\alpha = \alpha_n \to 0\), dividing by \(\alpha\) turns \(\beta\) into \(\beta/\alpha\), creating a gap between prescribed-tail consistency in probability and relative size validity. Under a finite \(q\)th moment of the envelope, applying Theorem~\ref{thm:bridge} at the two deterministic quantiles \(q_-\) and \(q_+\), with Gaussian exit probabilities at least \(\alpha/2\), gives \(\beta \le C_{K,q}\delta^{-2}\delta_n\) with \(H=\log(2 e n d/\alpha)\). Whenever \(\delta_n=o(\alpha)\), we may choose \(\delta\to0\) slowly enough that \(\beta/\alpha\to0\). For example, when \(\max_i\E\|X_i\|_\infty^q\le K\) and \(H=O(\ell)\), Theorem~\ref{thm} gives \(r=o(1)\) and the test has relative size accuracy at every polynomial level \(\alpha=n^{-c}\) with \(0<c<(q-2)/(2q)\).

Let \(\mathcal E\) denote the event on which \(q_- \le q^*_{1-\alpha} \le q_+\). Estimating \(q^*_{1-\alpha}\) on an independent subsample removes same-sample dependence for the lower bound on rejection probability, since \(\Pp(\{M(T) > q^*_{1-\alpha}\} \cap \mathcal E) \ge (1 - \beta)\Pp(M(T) > q_+)\) incurs a relative loss of only \(\beta\) rather than \(\beta/\alpha\). For the upper bound on Type~I error, however, a downward collapse of \(q^*_{1-\alpha}\) on \(\mathcal E^c\) can still add up to \(\beta\) to the unconditional rejection probability even under independence. Controlling over-rejection in the far tail therefore still requires \(\beta = o(\alpha)\), which exponential contrast concentration supplies directly.
\end{remark}

As a final consequence of Proposition~\ref{prop:oneboot}, we obtain a conditional counterpart to Corollary~\ref{thm:gap}. Specifically, under the same fixed one-sided correlation gap, both multiplier maxima admit a relative approximation throughout the scalar range \(0\le x\le b_n=o(n^{1/6})\), uniformly in the dimension \(d\).

\begin{corollary}[Dimension-uniform conditional multiplier tails under a fixed one-sided gap]\label{cor:boot-gap}
Under the assumptions of Corollary~\ref{thm:gap}, let \(0\le b=b_n=o(n^{1/6})\) and \(J:=\log(en)+b^2\). Let \(G^*\) be a raw or centered Gaussian multiplier vector, optionally standardized by its empirical coordinate standard deviations. For either the one-sided or the absolute maximum \(M\), put \(p(x):=\Pp\{M(G)>x\}\). For all sufficiently large \(n\), with probability at least \(1-2(en)^{-2}\),
\[
 \sup_{0\le x\le b}
 \left|\frac{\Pp^*\{M(G^*)>x\}}{p(x)}-1\right|
 \le C_{B,c_0}\,\frac{J^{3/2}}{\sqrt n}
\]
simultaneously for these choices, uniformly in \(d\ge1\).
\end{corollary}

\begin{proof}
Set \(m:=\lceil\exp(C_1J)\rceil\) as in the proof of Corollary~\ref{thm:gap}, and take \(u:=2\log(en)\). If \(d\le m\), a single coordinate gives \(p(x)\ge\phib(b)=:\alpha\) throughout \([0,b]\). Then \(L_u=O_{c_0}(J)\), \(H_\alpha=O_{c_0}(J)\), and \(g_\alpha=O_{c_0}(\sqrt J)\), so Proposition~\ref{prop:oneboot} gives the bound. If \(d>m\), the Gaussian one-sided maximum over the first \(m\) coordinates exceeds \(b\) with probability \(1-O(n^{-2})\) by the Slepian comparison in the proof of Corollary~\ref{thm:gap}. Applying Proposition~\ref{prop:oneboot} on these \(m\) coordinates with \(\alpha=1/2\) gives a conditional exceedance probability of at least \(1-C_{B,c_0}J^{3/2}/\sqrt n\). Both full maxima dominate this restricted one-sided maximum, for the Gaussian vector and for each multiplier vector. Their tail probabilities therefore remain within \(C_{B,c_0}J^{3/2}/\sqrt n\) of \(1\) throughout \([0,b]\), which proves the relative bound.
\end{proof}

\section{Extensions to Polyhedral and Convex Sets}\label{sec:polyhedra}

In this section, we extend the rectangle results of Sections~\ref{sec:gaussian} and~\ref{sec:bootstrap} to closed convex polyhedra and face-wise self-normalized linear contrasts. Because linear projection commutes with summation, every rectangle theorem for ordinary sums transfers directly to arbitrary closed convex polyhedra, and the same reduction covers face-wise self-normalized linear contrasts.

Specifically, let \(P \subset \R^d\) be a closed convex polyhedron defined by \(m \ge 1\) linear constraints,
\[
 P := \bigl\{ z \in \R^d : l_j \le a_j^\top z \le b_j \text{ for all } 1 \le j \le m \bigr\},
\]
where \(a_1,\ldots,a_m\in\R^d\) are deterministic face normals and \(-\infty\le l_j\le b_j\le+\infty\). Taking \(l_j=-\infty\) gives a one-sided half-space, and opposite parallel faces can be represented by one two-sided interval. Suppose every face direction has positive aggregate variance \(\sigma_j^2 := n^{-1}\sum_{i=1}^n \E[(a_j^\top X_i)^2] > 0\). Define the standardized face observations, their ordinary normalized sum, and their face-wise self-normalized ratios by
\[
 \widetilde X_{ij} := \frac{a_j^\top X_i}{\sigma_j},
 \qquad
 \widetilde W_j := n^{-1/2}\sum_{i=1}^n \widetilde X_{ij},
 \qquad
 \widetilde T_j := \frac{n^{-1/2}\sum_{i=1}^n a_j^\top X_i}{\bigl\{n^{-1}\sum_{i=1}^n (a_j^\top X_i)^2\bigr\}^{1/2}}
\]
for \(1 \le j \le m\), with the convention \(0/0 := 0\). Each coordinate \(\widetilde T_j\) is invariant to positive rescaling of \(a_j\) and equals the self-normalized ratio built from \(\widetilde X_{ij}\). Let \(\widetilde G\sim N(0,\widetilde R)\), where \(\widetilde R:=\operatorname{Cov}(\widetilde W)\) is the correlation matrix of the standardized face projections, and impose any correlation-gap hypothesis on \(\widetilde R\). The corresponding rectangle is
\[
 \widetilde A := \prod_{j=1}^m [l_j/\sigma_j,\, b_j/\sigma_j] \subset \R^m.
\]

\begin{corollary}[Relative exit probabilities for convex polyhedra]\label{cor:polyhedra}
Let \(X_1, \ldots, X_n\) be independent centered random vectors in \(\R^d\) (not necessarily with unit coordinate variances), let \(G \sim N(0, \operatorname{Cov}(W))\) where \(W := n^{-1/2}\sum_{i=1}^n X_i\), and let \(P\), \(\widetilde X_i \in \R^m\), \(\widetilde W\), \(\widetilde T\), \(\widetilde G\), and \(\widetilde A\) be as defined above. Write \(p_P := \Pp(G \notin P) = \Pp(\widetilde G \notin \widetilde A)\).
\begin{enumerate}
\item \emph{Ordinary sums over polyhedra:} Suppose the \(m\)-dimensional projected vectors \(\widetilde X_1, \ldots, \widetilde X_n\) satisfy the hypotheses of Theorem~\ref{thm:bounded-ordinary} or Theorem~\ref{prop:psi-rect} with dimension \(m\) in place of \(d\) and correlation matrix \(\widetilde R\) in place of \(R\). Then the ordinary normalized sum \(W\) satisfies the same relative exit-probability bound over \(P\), with \(|\Pp(W \notin P) / p_P - 1|\) bounded by the corresponding right-hand side uniformly over all polyhedra with \(p_P \ge \alpha\) sharing those face-projection bounds.
\item \emph{Face-wise self-normalized contrasts:} Suppose \(\widetilde X_1, \ldots, \widetilde X_n\) satisfy the hypotheses of Theorem~\ref{prop:bounded}, Theorem~\ref{prop:psi-rect}, Theorem~\ref{thm}, or Theorem~\ref{thm:marginal-gap} with dimension \(m\) in place of \(d\) and correlation matrix \(\widetilde R\) in place of \(R\). Then the face-wise self-normalized vector \(\widetilde T\) satisfies the same relative exit-probability bound for \(|\Pp(\widetilde T \notin \widetilde A) / p_P - 1|\) uniformly over all \(\widetilde A\) with \(p_P \ge \alpha\). Under the corresponding hypotheses on the projected observations, the Gaussian multiplier bootstrap theorems in Section~\ref{sec:bootstrap} also apply to the projected unstandardized multiplier vector \(\widetilde G^*\) (with coordinates \(n^{-1/2}\sum_{i=1}^n e_i (\widetilde X_{ij} - \bar{\widetilde X}_j)\), where \(\bar{\widetilde X}_j := n^{-1}\sum_{i=1}^n \widetilde X_{ij}\)) and to the face-wise self-normalized multiplier vector \(\widetilde T^*\) built from \(\widetilde X_1, \ldots, \widetilde X_n\).
\end{enumerate}
\end{corollary}

\begin{proof}
By linearity of the projection \(z \mapsto (a_1^\top z / \sigma_1, \ldots, a_m^\top z / \sigma_m)^\top\), we have \(W \in P\) if and only if \(\widetilde W \in \widetilde A\), and likewise \(G \in P\) if and only if \(\widetilde G \in \widetilde A\). Consequently, \(\Pp(W \notin P) = \Pp(\widetilde W \notin \widetilde A)\) and \(p_P = \Pp(\widetilde G \notin \widetilde A)\). Because the projected vectors \(\widetilde X_1, \ldots, \widetilde X_n \in \R^m\) are independent, centered, and have unit aggregate coordinate variances \(n^{-1}\sum_{i=1}^n \E \widetilde X_{ij}^2 = 1\), applying the cited rectangle theorems in Section~\ref{sec:gaussian} and the multiplier theorems in Section~\ref{sec:bootstrap} directly to \(\widetilde X_1, \ldots, \widetilde X_n\) on \(\widetilde A \subset \R^m\) yields both claims.
\end{proof}

\begin{remark}[Convex sets and coordinatewise self-normalized polyhedra]\label{rem:polyhedra-caveats}
For a closed convex set \(\mathcal K\) represented as the intersection of supporting half-spaces, let \(P_m\) be decreasing finite intersections of these half-spaces converging to \(\mathcal K\). If \(p_{\mathcal K}:=\Pp(G\notin\mathcal K)\ge\alpha\), then \(\Pp(G\notin P_m)\uparrow p_{\mathcal K}\), so any relative polyhedral bound whose constants hold uniformly over \(P_m\) at level \(\alpha/2\) passes to the limit for \(\mathcal K\). For example, this applies conditionally to the ordinary Gaussian multiplier sum when the projected observations satisfy Theorem~\ref{prop:intrinsic-multiplier} with common bounds on the standardized contrasts and Gaussian widths. For the polyhedral approximation of sparsely convex sets and additive bounds for both sampling and multiplier probabilities, see Chernozhukov, Chetverikov, and Kato~\cite[Propositions~3.2 and~4.2]{cck17sets}.

For a polyhedron placed on the coordinatewise self-normalized vector \(T\), a projected coordinate \(a_j^\top T\) involves several empirical denominators. In the unit coordinate variance setting, the displacement of the \(j\)th face in its own standard deviation units satisfies
\[
 \max_{j\le m}\frac{|a_j^\top(T-W)|}{\sigma_j}
 \le \left(\max_{j\le m}\frac{\|a_j\|_1}{\sigma_j}\right)\|T-W\|_\infty .
\]
The factor governing the boundary error thus depends on the scale of each contrast as well as its coefficients. For a difference \(a=e_k-e_l\), for example, it equals \(2/\sqrt{2(1-R_{kl})}\). In contrast, the face-wise statistic in Corollary~\ref{cor:polyhedra} uses the empirical second moment of each contrast itself.
\end{remark}

\section{Applications to Simultaneous Inference, Group Testing, and Penalty Calibration}\label{sec:student-applications}

In this section, we translate the self-normalized theory to ordinary Student \(t\)-statistics and illustrate its use in five simultaneous-inference settings where vanishing significance levels meet correlated coordinates. In each setting, additive central limit theorems break down at vanishing levels, whereas scalar moderate deviations discard cross-coordinate dependence. We organize the section into five subsections. Subsection~5.1 connects self-normalized sums to Student \(t\)-statistics and constructs simultaneous confidence intervals. Subsection~5.2 treats simultaneous moment inequalities and familywise error rate control. Subsection~5.3 studies ultra-small significance levels, online FWER, and multi-stage union bounds. Subsection~5.4 applies relative calibration to group-level FDR testing and related error criteria. Subsection~5.5 considers data-driven penalty calibration in high-dimensional penalized estimation.

\subsection{Student \texorpdfstring{\(t\)}{t}-statistics and simultaneous confidence intervals}

In this subsection, we connect self-normalized sums to ordinary Student \(t\)-statistics and construct simultaneous confidence intervals. Let \(Y_1,\ldots,Y_n\) be independent random vectors in \(\R^d\) with common coordinate means \(\E Y_{ij}=\mu_j\) and positive aggregate variances \(\sigma_j^2:=n^{-1}\sum_i\operatorname{Var}(Y_{ij})\). For each coordinate \(j\) and any candidate mean \(m \in \R\), define the sample mean, sample variance, and ordinary Student \(t\)-statistic by
\[
 \bar Y_j := \frac{1}{n}\sum_{i=1}^n Y_{ij}, \qquad
 s_j^2 := \frac{1}{n-1}\sum_{i=1}^n (Y_{ij} - \bar Y_j)^2, \qquad
 t_j(m) := \frac{\sqrt{n}(\bar Y_j - m)}{s_j}.
\]
At the true mean \(m = \mu_j\), the self-normalized statistic \(T_j\) from Section~\ref{sec:gaussian} is built from the centered observations \(Y_{ij} - \mu_j\), and dividing each summand by \(\sigma_j\) leaves \(T_j\) unchanged.

An exact algebraic identity relates \(t_j(\mu_j)\) directly to \(T_j\). Because centering at the sample mean \(\bar Y_j\) reduces the sum of squares by \(n(\bar Y_j - \mu_j)^2\),
\[
 (n - 1) s_j^2 = \sum_{i=1}^n (Y_{ij} - \mu_j)^2 - n(\bar Y_j - \mu_j)^2
 = \left(1 - \frac{T_j^2}{n}\right)\sum_{i=1}^n (Y_{ij} - \mu_j)^2.
\]
Taking square roots yields the strictly increasing, odd transformation
\[
 t_j(\mu_j) = h_n(T_j), \qquad
 h_n(z) := \frac{\sqrt{n - 1}\,z}{\sqrt{n - z^2}}, \qquad
 h_n^{-1}(x) = x\sqrt{\frac{n}{n - 1 + x^2}},
\]
where we set \(h_n(\pm\sqrt{n}) := \pm\infty\). When \(s_j = 0\), we define \(t_j(m)\) to be \(0\) if \(\bar Y_j = m\) and \(\pm\infty\) (matching the sign of \(\bar Y_j - m\)) otherwise, which preserves the usual zero-length confidence interval upon inversion.

In the joint dimension and level ranges of panel~A of Table~\ref{tab:ranges}, setting \(t_j(m)=0\) whenever \(s_j=0\) gives the same relative asymptotics. To verify this, fix \(j\), write \(X_i:=(Y_{ij}-\mu_j)/\sigma_j\), and pair consecutive observations. For \(D_k:=X_{2k}-X_{2k-1}\), \(1\le k\le\lfloor n/2\rfloor\), the uniform bound \(\max_i\E|X_i|^q\le K\) (\(q>2\)) gives \(\E|D_k|^q\le 2^qK\). Independence and zero means give \(\sum_k\E D_k^2\ge n-K^{2/q}\), allowing for an unpaired observation. Since each second moment is bounded, at least \(c_{K,q} n\) pairs have \(\E D_k^2\ge1/2\) for large \(n\). For each such pair, H\"older's inequality bounds \(\Pp(D_k\ne0)\) below by a positive constant depending only on \(K\) and \(q\). The pairs are independent, so \(\Pp(s_j=0)\le e^{-c_{K,q}n}\) and \(\Pp(\min_j s_j=0)=o(\alpha)\) whenever \(\log(d/\alpha)=o(n)\).

Because \(h_n\) is odd and strictly increasing, it commutes with both maxima: \(M(t(\mu)) = h_n(M(T))\). Thus, any critical value \(c \in (0, \sqrt{n})\) for \(M(T)\) maps to the exact critical value \(h_n(c)\) for \(M(t(\mu))\), and this equivalence holds even when \(c\) is random and computed from the same sample.

One may also retain the untransformed cutoff \(c\) directly. Specifically, for any deterministic \(x \ge 0\) with \(x = o(\sqrt{n})\), a direct expansion shows that \(|h_n^{-1}(x) - x| \le C(1 + x)^3 / n\). By the Gaussian hazard inequality~\eqref{eq:hazard}, shifting the threshold by this amount alters the tail probability by a relative factor of \(O((1 + x)^4 / n)\) whenever that quantity vanishes, in particular whenever \(x = o(n^{1/4})\), which covers the entire \(o(n^{1/6})\) moderate-deviation range. For a random bootstrap cutoff, the same argument applies at the two deterministic bracketing quantiles \(q_-\) and \(q_+\) used in~\eqref{eq:bootsize}.

To construct simultaneous confidence intervals, recall the centered multiplier statistic \(T^*\) from Section~\ref{sec:bootstrap}, and let \(c^*\) be the conditional \((1-\alpha)\)-quantile of the two-sided multiplier maximum \(\max_{j \le d} |T_j^*|\). Because each coordinate is centered at \(\bar Y_j\) in \(T^*\), its conditional distribution does not depend on the unknown mean vector \(\mu\). Under the same-sample conditions of Theorem~\ref{thm:same-sample-size} (or more generally~\eqref{eq:bootsize}), the simultaneous intervals
\[
 \left[ \bar Y_j - h_n(c^*)\frac{s_j}{\sqrt{n}},\;
        \bar Y_j + h_n(c^*)\frac{s_j}{\sqrt{n}} \right], \qquad 1 \le j \le d,
\]
fail to cover at least one true mean \(\mu_j\) with probability \(\alpha\{1 + o(1)\}\). Within the joint dimension and level ranges in panel~A of Table~\ref{tab:ranges}, the conditional Gaussian union bound guarantees \(c^* \le \sqrt{2\log(2d/\alpha)} < \sqrt{n}\) for large \(n\), so \(h_n(c^*)\) is well defined. In a paired gene-expression study, for instance, \(Y_{ij}\) represents the within-subject expression change for gene \(j\) in subject \(i\): each subject contributes one independent vector, and multiplying all genes for subject \(i\) by the same normal weight \(e_i\) preserves the cross-gene dependence structure.

\subsection{Simultaneous moment inequalities and FWER control}

In this subsection, we apply the one-sided maximum to simultaneous moment inequalities and familywise error rate (FWER) control. For testing \(H_0 : \mu_j \le m_j\) for all \(1 \le j \le d\) (Chernozhukov, Chetverikov, and Kato~\cite{cckmi}), one typically takes \(Y_{ij} = g_j(Z_i, \theta)\) for data vectors \(Z_i\) and candidate parameter \(\theta\) with \(m_j = 0\), tests all \(d\) inequalities at each candidate \(\theta\), and collects the nonrejected values into a confidence set. Using the one-sided centered multiplier quantile \(c^*\), the test rejects \(H_0\) whenever
\[
 \max_{1 \le j \le d} \frac{\sqrt{n}(\bar Y_j - m_j)}{s_j} > h_n(c^*),
\]
that is, whenever \(\bar Y_j > m_j + h_n(c^*) s_j / \sqrt{n}\) for some coordinate \(j\). Replacing \(m_j\) by a larger value (or shifting \(\mu_j\) below \(m_j\)) leaves the centered multiplier covariance unchanged and can only shrink the rejection event. Under the same uniform assumptions as above, the rejection probability is therefore at most \(\alpha\{1 + o(1)\}\) throughout the null hypothesis, with equality to this order at the boundary where all inequalities bind.

Using a deterministic population Gaussian quantile in either construction requires only the corresponding sampling approximation. For data-driven multiplier quantiles at a vanishing level \(\alpha\), the size bound~\eqref{eq:bootsize} also requires control of the failure probability. In particular, for bounded observations under a fixed one-sided gap, Corollary~\ref{thm:gap} gives the sampling approximation for either maximum, and Theorem~\ref{thm:same-sample-size} gives the corresponding size guarantee for multiplier critical values.

By the usual duality between simultaneous confidence regions and multiple testing, the same construction controls the FWER, that is, the probability of falsely rejecting at least one true null hypothesis, when only a subset of the null hypotheses is true. Let \(\mathcal J_0 \subset \{1, \ldots, d\}\) index the true nulls. For every realization of the multipliers, the maximum over all \(d\) coordinates is at least the maximum over \(\mathcal J_0\), so the full conditional critical value \(c^*\) is at least the conditional quantile computed on \(\mathcal J_0\) alone. Centering each coordinate at its own sample mean also removes any nonzero mean shift from the multiplier distribution. Applying the size bound above to the subvector indexed by \(\mathcal J_0\), we conclude that the probability of making any false rejection is at most \(\alpha\{1 + o(1)\}\), provided the regularity conditions hold uniformly across the true-null subvectors.

\subsection{Ultra-small levels, online FWER, and multi-stage union bounds}

In this subsection, we consider ultra-small significance levels and union bounds across many correlated testing blocks. Relative tail accuracy is essential when a familywise test runs at an ultra-small level (such as genome-wide association studies at \(\alpha = 5 \times 10^{-8}\) across markers correlated by linkage disequilibrium, see Dudbridge and Gusnanto~\cite{dg08} and Pe'er et al.~\cite{pyad08}) or when an investigator combines \(M_n\) separate max-\(t\) tests across parameter grids, subsamples, or checkpoints at level \(\alpha_n = \alpha / M_n \to 0\). For example, with \(n = 1{,}000\) and \(M_n = 1{,}000\) outer tests at \(\alpha = 0.05\), each test operates at \(\alpha_n = 5 \times 10^{-5}\), far below a typical additive CLT error. Summing \(M_n\) additive errors of size \(\mathrm{err}_{\mathrm{CLT}}\) yields a total error of \(M_n \cdot \mathrm{err}_{\mathrm{CLT}}\), which need not vanish as \(M_n\) grows.

Suppose instead that each outer testing problem \(r = 1, \ldots, M_n\) has its own vector of Student \(t\)-statistics \(t^{(r)}(\mu^{(r)})\) of dimension \(d_r \le d\), with one-sided or absolute maximum \(M^{(r)}\) and centered multiplier critical value \(c^{*(r)}_{1 - \alpha/M_n}\) calibrated at level \(\alpha_n = \alpha / M_n\). Under the same-sample relative size conditions of Theorem~\ref{thm:same-sample-size}, imposed uniformly with \(H = \log(e n d M_n / \alpha)\), each individual test rejects a true null with probability \((\alpha/M_n)\{1 + o(1)\}\) uniformly in \(r\). Applying a union bound across the \(M_n\) outer tests gives
\[
 \Pp\Bigl(\exists r \le M_n : M^{(r)}\bigl(t^{(r)}(\mu^{(r)})\bigr) > h_n\bigl(c^{*(r)}_{1 - \alpha/M_n}\bigr)\Bigr)
 \le \sum_{r=1}^{M_n} \frac{\alpha}{M_n}\{1 + o(1)\}
 = \alpha\{1 + o(1)\}.
\]
Thus, the outer union bound remains valid without falling back on coordinatewise Bonferroni thresholds inside each correlated block.

Two multiple-testing frameworks share this union-bound structure. First, in online FWER and sequential monitoring across a stream of \(K_n\) experiments (Foster and Stine~\cite{fs08}, Javanmard and Montanari~\cite{jm18}, and Tian and Ramdas~\cite{tr21}), an investigator specifies a deterministic sequence of testing levels \(\alpha_s > 0\) satisfying
\[
 \sum_{s=1}^{K_n} \alpha_s \le \alpha
\]
(for example, \(\alpha_s \propto \alpha / s^2\)), where each step \(s\) tests \(d\) correlated metrics or subgroups via a max-\(t\) statistic. Once \(\alpha_s\) drops below the additive CLT rate, an additive high-dimensional CLT breaks down. Under the same-sample size conditions uniformly over these levels, the probability of a false rejection at step \(s\) is at most \(\alpha_s\{1 + o(1)\}\), and summing across steps keeps the cumulative online FWER at most \(\alpha\{1 + o(1)\}\).

Second, in universally valid post-selection inference (PoSI) across \(M_n\) candidate models (Berk, Brown, Buja, Zhang, and Zhao~\cite{bbbz13}), each model \(r\) carries a vector of correlated parameter estimates. Calibrating each model's max-\(t\) confidence band at level \(\alpha/M_n\) yields simultaneous confidence intervals that remain valid after arbitrary data-driven model selection, without additive error accumulation across the \(M_n\) models and without discarding within-model correlation.

\subsection{Group-level FDR, simultaneous FDP bounds, and \texorpdfstring{\(k\)}{k}-FWER}

In this subsection, we apply relative tail calibration to group-level false discovery rate (FDR) testing and related error criteria. A parallel error-accumulation problem arises under the FDR criterion of Benjamini and Hochberg~\cite{bh95}. To match standard multiple-testing notation, within this subsection we temporarily use \(R\) and \(V\) for total and false rejections, \(G\) for the number of groups, \(q\) for the nominal FDR level, \(S\) for a user-chosen subset, and \(\gamma\) for an FDP exceedance threshold. Given a testing procedure that makes \(R\) total rejections of which \(V\) are false rejections of true nulls, the false discovery proportion (FDP) and FDR are defined by
\[
 \mathrm{FDP} := \frac{V}{\max(R, 1)}, \qquad
 \mathrm{FDR} := \E[\mathrm{FDP}].
\]
For coordinatewise Benjamini--Hochberg (BH) testing of \(d\) scalar \(t\)-statistics, each individual \(p\)-value is compared against the shrinking thresholds \(\alpha_k = (k/d)q\), and scalar self-normalized moderate deviations give the corresponding marginal calibration at these thresholds (Liu and Shao~\cite{ls14}).

High-dimensional relative moderate deviations supply the within-group calibration in group-level or multilayer FDR testing (Barber and Ramdas~\cite{br17}), where an investigator tests \(G\) groups, pathways, policy subgroups, or candidate models \(H_{0,g} : \mu^{(g)} = m^{(g)}\) (\(g = 1, \ldots, G\)). Within each group \(\mathcal C_g\) of size \(d_g \le d_{\max}\), the coordinates are correlated and tested jointly by the max-\(t\) statistic \(M_g := \max_{j \in \mathcal C_g} |t_j(m_j)|\), yielding the group-level multiplier \(p\)-value
\[
 p_g^* := \Pp^*\Bigl\{\max_{j \in \mathcal C_g}|T_j^*| \ge h_n^{-1}(M_g)\Bigr\},
 \qquad 1 \le g \le G.
\]
Here \(h_n^{-1}(+\infty):=\sqrt n\), and we set \(p_g^*=1\) if all empirical variances in the group vanish. Otherwise the conditional Gaussian maximum has a continuous, strictly increasing distribution on its positive support. Writing \(c^{*(g)}_{1-u}\) for its conditional \((1-u)\)-quantile, we have \(p_g^*<u\) precisely when \(h_n^{-1}(M_g)>c^{*(g)}_{1-u}\).

The BH step-up rule at a fixed nominal level \(0<q<1/4\) compares the ordered group \(p\)-values with \(kq/G\), \(1\le k\le G\). Let \(\mathcal G_0\) index the \(G_0\) true-null groups. Under the same-sample conditions of Theorem~\ref{thm:same-sample-size}, imposed uniformly over these groups with \(H=\log(e n d_{\max}G/q)\), we obtain
\[
 \sup_{g\in\mathcal G_0}\ \sup_{q/G\le u\le q}
 \left|\frac{\Pp(p_g^*\le u)}{u}-1\right|\longrightarrow0.
\]
To see this, note that the size bound applies to the strict rejection event at deterministic levels \(u\) and \((1+\varepsilon_n)u\), with \(\varepsilon_n\downarrow0\), and their probabilities bracket \(\Pp(p_g^*\le u)\), including possible ties at \(u\). The zero-variance estimate in Subsection~5.1 makes the exceptional group probability \(o(q/G)\) uniformly.

At a deterministic threshold \(u\in[q/G,q]\), the expected number of false discoveries is therefore \(G_0u\{1+o(1)\}\). If each true-null group \(p\)-value is independent of the other group \(p\)-values jointly, the usual BH argument also gives \(\mathrm{FDR}\le(qG_0/G)\{1+o(1)\}\): setting a true-null \(p\)-value to zero makes the resulting rejection count independent of that \(p\)-value, so the uniform calibration bound applies at each possible BH cutoff. Applications with dependence between groups require the corresponding dependence assumptions of the multiple-testing procedure.

Relative calibration at small deterministic levels also supplies local tests for two related error criteria. First, in simultaneous (post-hoc) FDP control for data-dependent selections (Goeman and Solari~\cite{gs11}), the reference-family construction of Blanchard, Neuvial, and Roquain~\cite{bnr20} uses simultaneous upper bounds on the number of true nulls in prespecified blocks. Let \(\mathcal H_0\) be the set of true-null indices. On an event where \(|\mathcal B_k\cap\mathcal H_0|\le\zeta_k\) for every reference block \(\mathcal B_k\), any selected set \(S\) satisfies
\[
 |S\cap\mathcal H_0|\le \min\!\left\{|S|,\ \min_k\bigl(\zeta_k+|S\setminus\mathcal B_k|\bigr)\right\}.
\]
Dividing by \(\max(1,|S|)\) gives a simultaneous upper bound on the FDP, including for a data-dependent choice of \(S\), and calibrated max-\(t\) tests can serve as local tests of intersection nulls in such constructions. Second, in generalized FWER (\(k\)-FWER) and FDP-exceedance control (Lehmann and Romano~\cite{lr05} and Romano and Wolf~\cite{rw07}), step-down and closed-testing procedures that bound the probability of at least \(k\) false rejections, or the probability that \(\mathrm{FDP} > \gamma\), across \(G\) correlated groups likewise evaluate group max-\(t\) statistics at shrinking thresholds as \(G\) grows, where additive high-dimensional CLT errors accumulate across groups.

\subsection{Penalty calibration by the maximal score}

In this subsection, we apply same-sample relative calibration to the choice of penalty level in high-dimensional penalized estimation, such as the Lasso and Dantzig selector analyzed by Belloni, Chen, Chernozhukov, and Hansen~\cite{bcch12}. In that framework, oracle inequalities use a penalty parameter \(\lambda\) that dominates the maximal studentized score. In the notation above, the score regularization event is
\[
 \mathcal S(\lambda) := \left\{ \max_{1 \le j \le d} \bigl|t_j(\mu_j)\bigr| \le \lambda \right\},
\]
and the penalty is chosen so that its probability is at least \(1-\alpha_n\{1+o(1)\}\), where \(\alpha_n\to0\) (for example, \(\alpha_n=n^{-c_0}\) for fixed \(c_0>0\)).

In Belloni, Chen, Chernozhukov, and Hansen~\cite{bcch12}, scalar self-normalized moderate deviations certify \(\Pp\{\mathcal S(\lambda)^c\} \le \alpha_n\{1 + o(1)\}\) for the marginal Bonferroni penalty \(\lambda_{\mathrm{Bonf}} = \Phi^{-1}(1 - \alpha_n/(2d))\), which ignores correlation among the regressors and can be overly conservative when design columns are strongly dependent. In contrast, calibrating the penalty via a multiplier bootstrap under an additive high-dimensional CLT yields only \(\Pp\{\mathcal S(\lambda)^c\} \le \alpha_n + \mathrm{err}_{\mathrm{CLT}}\), which cannot certify \(O(\alpha_n)\) tail decay once \(\alpha_n\) is smaller than the additive CLT rate. Let \(c^*_{1-\alpha_n}\) be the conditional \((1-\alpha_n)\)-quantile of \(\max_{1\le j\le d}|T_j^*|\). The penalty \(\lambda^*:=h_n(c^*_{1-\alpha_n})\) accounts for the empirical dependence among the scores, and under the same-sample relative size conditions of Theorem~\ref{thm:same-sample-size}, its failure probability satisfies
\[
 \Pp\bigl\{\mathcal S(\lambda^*)^c\bigr\} = \alpha_n\{1 + o(1)\}.
\]

\appendix

\section*{Guide to the Appendices}

The appendices are organized as follows. Appendix~\ref{app:notation} collects the recurring notation in a reference table. Appendix~\ref{app:onegap} proves the conditional Gaussian multiplier comparison over rectangles under a fixed one-sided correlation gap (Proposition~\ref{prop:oneboot}). Appendix~\ref{app:finite} proves the finite-envelope bound in Theorem~\ref{thm}, verifies the sharpness examples, and gives the self-normalized comparison for Theorem~\ref{thm:marginal-gap}. Appendix~\ref{app:transition} proves the relative-error bound at nearby thresholds and gives the matching lower-bound examples. Appendix~\ref{app:boot} gives the proofs of the main multiplier comparisons in Section~\ref{sec:bootstrap} (Theorems~\ref{prop:intrinsic-multiplier}, \ref{thm:bridge}, and~\ref{prop:bootstrap-psi}).

\section{Notation summary}\label{app:notation}

Table~\ref{tab:notation} summarizes the main symbols used throughout the manuscript, grouped by section.

\begin{table}[htbp]\centering\small
\caption{Summary of recurring notation}\label{tab:notation}
\renewcommand{\arraystretch}{1.15}
\begin{tabularx}{\linewidth}{@{}lX@{}}
\toprule
Symbol & Meaning \\
\midrule
\(X_i, W_j, V_j, T_j\) & Independent centered random vectors in \(\R^d\) with unit aggregate variance, normalized sum \(W_j\), empirical second moment \(V_j\), and self-normalized ratio \(T_j = W_j/\sqrt{V_j}\) (Section~\ref{sec:gaussian}). \\
\(G, R\) & Centered Gaussian target \(G \sim N(0, R)\) with correlation matrix \(R = \operatorname{Cov}(W)\). \\
\(M(z)\) & Either \(\max_j z_j\) or \(\max_j |z_j|\), with the same choice for the statistic and its Gaussian reference. \\
\(p(x), p_A\) & Gaussian tail probabilities \(p(x) = \Pp\{M(G) > x\}\) and \(p_A = \Pp(G \notin A)\) for a rectangle \(A \subset \R^d\). \\
\(\phi, \phib, \Lambda(t)\) & Standard normal density \(\phi\), upper tail \(\phib = 1 - \Phi\), and cumulative hazard \(\Lambda(t) = -\log\phib(t)\). \\
\(\ell, H_\alpha, H, J\) & Log scales \(\ell = \log(en)\), \(H_\alpha = \log(e n d/\alpha)\), \(H = H_\alpha\) for rectangles (or \(\log(e n d) + b^2\) for maxima), and \(J = \ell + b^2\). \\
\(M_q, R_q\) & Averaged row-envelope norm \(M_q=(n^{-1}\sum_i\E\|X_i\|_\infty^q)^{1/q}\) and normalized moment sum \(R_q=n^{1-q/2}M_q^q\) (Theorem~\ref{thm:transition}). \\
\(g_R, g_\alpha\) & Gaussian width \(g_R = \E\|G\|_\infty\) and tail-adjusted width \(g_\alpha = g_R + \sqrt{2\log(1/\alpha)}\). \\
\(c_+(R), r_\alpha\) & One-sided correlation gap \(1-\max(\{0\}\cup\{R_{jk}:j<k\})\) and bounded-sum error scale \(B g_\alpha H_\alpha/\sqrt n\). \\
\(\|Y\|_{\psi_\gamma}, \rho_n^{(W)}, \rho_n^{(T)}, U_i, A_n, \widetilde A_n\) & Orlicz norm \(\|Y\|_{\psi_\gamma}\) (\(\gamma \ge 1\)), \(\psi_\gamma\) error scales \(\rho_n^{(W)}, \rho_n^{(T)}\), envelopes \(U_i = \|X_i\|_\infty\), and finite-moment rates \(A_n, \widetilde A_n\) (Section~\ref{sec:gaussian}). \\
\(e_i, T_j^*, G^*, \Pp^*\) & Standard normal multipliers \(e_i\), centered multiplier statistic \(T_j^*\) (and variants \(G^*\)), and conditional probability \(\Pp^*\) given the sample (Section~\ref{sec:bootstrap}). \\
\(\mathcal V, \sigma_v^2, s_R, \Gamma_\alpha\) & Coordinate and pairwise sum/difference contrasts \(\mathcal V\), variance \(\sigma_v^2 = v^\top R v\), contrast width \(s_R\), and squared width \(\Gamma_\alpha = g_\alpha^2\). \\
\(\widehat S_{\mathrm{raw}}, \widehat S, \Delta_{\mathcal V}(S, R), \eta_n(u)\) & Raw and centered empirical covariance matrices \(\widehat S_{\mathrm{raw}}, \widehat S\), relative contrast discrepancy \(\Delta_{\mathcal V}(S, R)\), and intrinsic rate \(\eta_n(u)\) (Section~\ref{sec:simultaneous}). \\
\(\widehat p_A, q^*_{1-\alpha}\) & Conditional multiplier exit probability \(\widehat p_A = \Pp^*(T^* \notin A)\) and conditional \((1-\alpha)\)-quantile \(q^*_{1-\alpha}\). \\
\(P, \widetilde X_{ij}, \widetilde W, \widetilde T, \widetilde A, p_P\) & Convex polyhedron \(P\), standardized face projections \(\widetilde X_{ij}\), projected sums \(\widetilde W, \widetilde T\), rectangle \(\widetilde A\), and exit probability \(p_P = \Pp(G \notin P)\) (Section~\ref{sec:polyhedra}). \\
\(\bar Y_j, s_j^2, t_j(m), h_n\) & Sample mean, sample variance, Student \(t\)-statistic \(t_j(m)\), and exact map \(t_j(\mu_j) = h_n(T_j)\) (Section~\ref{sec:student-applications}). \\
\bottomrule
\end{tabularx}
\end{table}

\section{Gaussian multiplier comparison under a one-sided correlation gap}\label{app:onegap}

A one-sided correlation gap bounds the variance of every coordinate difference from below. A coordinate sum can still have arbitrarily small variance, but each coordinate can belong to at most one nearly opposite pair. We use this fact to compare the multiplier and population Gaussian probabilities of general rectangles.

\begin{proposition}[Conditional rectangle probabilities under a one-sided gap]\label{prop:oneboot}
Let \(X_1,\ldots,X_n\) be independent centered vectors. Suppose their aggregate covariance \(R=n^{-1}\sum_i\E X_iX_i^\top\) has unit diagonal, \(R_{jk}\le1-c_0\) for all \(j\ne k\), and \(\|X_i\|_\infty\le B\) almost surely for every \(i\), where \(0<c_0\le1\). For \(u\ge1\) and \(0<\alpha\le1\), write \(L_u=\log(ed)+u\), \(H_\alpha=\log(end/\alpha)\), and \(g_\alpha=g_R+\sqrt{2\log(1/\alpha)}\), where \(g_R=\E\|G\|_\infty\) for \(G\sim N(0,R)\). Set
\[
 r_{\alpha,u}=g_\alpha\sqrt{H_\alpha L_u/n}+n^{-2}.
\]
With probability at least \(1-2e^{-u}\), the raw and centered Gaussian multiplier vectors \(G^*\), with or without empirical coordinate standardization, simultaneously satisfy
\[
 \sup_{A:\,p_A\ge\alpha}
 \left|\frac{\Pp^*(G^*\notin A)}{p_A}-1\right|
 \le C_{B,c_0}\,r_{\alpha,u}
\]
for all \(\alpha\) with \(r_{\alpha,u}\le c_{B,c_0}\). Here \(A\) ranges over all rectangles and \(p_A=\Pp(G\notin A)\). In particular, taking \(u=2\log(en/\alpha)\) gives the rate \(C_{B,c_0}(g_\alpha H_\alpha/\sqrt n+n^{-2})\) with exceptional probability at most \(2(\alpha/(en))^2\) whenever this rate is sufficiently small.
\end{proposition}

\begin{proof}
Put \(\delta=\sqrt{L_u/n}\). It suffices to consider \(\delta\) sufficiently small, since \(g_\alpha\ge\E|G_1|=\sqrt{2/\pi}\). For \(v\in\mathcal V\), the coordinate and signed pair contrasts of Section~\ref{sec:simultaneous}, put \(Z_i=v^\top X_i\) and \(\sigma_v^2=n^{-1}\sum_i\E Z_i^2\). Since \(|Z_i|\le2B\), we have \(\sum_i\operatorname{Var}(Z_i^2)\le4B^2n\sigma_v^2\). Bernstein's inequality for the squares, Hoeffding's inequality for the means, and a union bound over \(d^2\) contrasts give an event of probability at least \(1-2e^{-u}\) on which
\[
 \left|n^{-1}\sum_i Z_i^2-\sigma_v^2\right|
 \le C_B(\sigma_v\delta+\delta^2),\qquad
 \left|n^{-1}\sum_i Z_i\right|\le C_B\delta
 \quad(v\in\mathcal V).
\]
The first inequality gives \(\big|(n^{-1}\sum_i Z_i^2)^{1/2}-\sigma_v\big|\le C_B\delta\), by taking square roots when \(\sigma_v\le\delta\) and dividing by the sum of the two square roots otherwise. Centering the observations changes the empirical root mean square by at most the absolute sample mean.

Work on this event. Let \(a_j=n^{-1/2}(X_{ij})_{i\le n}\) for the raw multiplier, or \(a_j=n^{-1/2}(X_{ij}-\bar X_j)_{i\le n}\) for the centered multiplier. Each \(\|a_j\|_2\) is within \(C_B\delta\) of one. Thus normalization to \(v_j=a_j/\|a_j\|_2\) moves each vector by at most \(C_B\delta\), and the preceding contrast bounds give
\[
 \left|\|v_j\pm v_k\|_2-\sqrt{2(1\pm R_{jk})}\right|
 \le C_B\delta,\qquad j<k.
\]
Squaring also gives \(\left|\langle v_j,v_k\rangle-R_{jk}\right|\le C_B\delta\).

Consider the pairs \(\{j,k\}\) with \(1+R_{jk}<c_0/8\). To see that these pairs are disjoint, write \(R_{jk}=\langle t_j,t_k\rangle\) for unit vectors \(t_j\). If two pairs shared index \(j\), their other two vectors would both be within \(\sqrt{c_0}/2\) of \(-t_j\), whereas distinct vectors are at least \(\sqrt{2c_0}\) apart. For each such pair, keep \(w_j=v_j\) for its smaller index \(j\) and rotate \(v_k\) to a unit vector \(w_k\) with \(\langle w_j,w_k\rangle=R_{jk}\). Specifically, the angle between \(v_k\) and \(-v_j\) is \(2\arcsin(\|v_j+v_k\|_2/2)\), while the target angle is \(2\arcsin(\sqrt{2(1+R_{jk})}/2)\). The two arguments are bounded away from one, so the angles differ by at most \(C_B\delta\). An extra orthogonal direction can be used when \(v_k=-v_j\). Take \(w_j=v_j\) for unmatched indices. This construction gives
\[
 \max_j\|w_j-v_j\|_2\le C_B\delta,\qquad
 \Delta_{\mathcal V}(R',R)\le C_{B,c_0}\delta,\qquad
 R'_{jk}:=\langle w_j,w_k\rangle.
\]
On each matched pair the covariances agree exactly. On every other pair their difference is at most \(C_B\delta\), and both \(1-R_{jk}\) and \(1+R_{jk}\) are at least \(c_0/8\).

Fix a rectangle \(A\) with \(p=p_A\ge\alpha\) and put \(k=\lfloor1/p\rfloor\). In each of \(k\) independent copies, take inner products of the same standard Gaussian vector with the actual multiplier vectors \(a_j\) or \(v_j\) and the corrected vectors \(w_j\). Each coordinate difference has conditional standard deviation at most \(C_B\delta\). A Gaussian union bound over \(kd\le d/\alpha\) coordinates shows that the maximum difference exceeds \(t=C_B\delta\sqrt{H_\alpha}\) with conditional probability at most \(n^{-2}\), for a sufficiently large constant.

The Gaussian width of the replicated population vector is at most \(g_\alpha\) by Gaussian concentration. Its signed contrasts across distinct blocks have the same variance under \(I_k\otimes R'\) and \(I_k\otimes R\), since both matrices have unit diagonal. The Gaussian comparison of Chernozhukov and Koike~\cite[Proposition~5]{intrinsic} therefore bounds the additive rectangle error between these replicated Gaussian vectors by \(C_{B,c_0}g_\alpha^2\delta\). Apply this comparison to the two rectangles obtained by moving every finite face of \(A^k\) outward or inward by \(t\), taking the inner rectangle to be empty if two faces cross. Gaussian rectangle anti-concentration~\cite[Lemma~1]{cckk} bounds the population probability between these rectangles by \(C g_\alpha t\). Sandwiching the multiplier probability between the two corrected probabilities up to the coupling error gives
\[
 \left|\{1-\Pp^*(G^*\notin A)\}^{k}-(1-p)^k\right|
 \le n^{-2}+C_{B,c_0}g_\alpha^2\delta+Cg_\alpha t
 \le C_{B,c_0}r_{\alpha,u},
\]
where \(g_\alpha\le C\sqrt{H_\alpha}\). Lemma~\ref{lem:root} gives the claimed relative error.
\end{proof}

\section{Finite moments and sharpness}\label{app:finite}

\subsection{Proof of Theorem~\ref{thm}}

We prove the result for general rectangle exits with \(p_A \ge \alpha \in (0, 1]\), writing \(H := \log(e n d / \alpha)\). Either maximum in Theorem~\ref{thm} is a special case obtained by taking \(\alpha := \phib(b)\), for which \(H \asymp \log(e n d) + b^2\). Throughout the proof, we work in two layers of randomness: first we condition on the sigma-field \(\mathcal D\) of all discarded observations (holding their indices and values fixed while averaging over the retained bounded observations), and then we average over \(\mathcal D\) in Steps~4 and~5.

\medskip
\noindent\emph{Step 1: Truncation level and conditioning on large observations.}
We discard each observation \(X_i\) whose envelope \(U_i := \norm{X_i}_\infty\) exceeds a threshold \(\tau\). To balance the error of restoring those discarded observations against the bounded-sum error~\eqref{eq:bounded} on the retained observations, set the truncation cutoff
\[
 \tau := \left(\frac{n}{H}\right)^{1/q}.
\]
With this choice, the two error scales coincide:
\begin{equation}
 A_n := \sqrt{n H}\,\tau^{1-q}
      = \frac{\tau H^{3/2}}{\sqrt{n}} =: B_n,
 \qquad
 A_n^{2q} = \frac{H^{3q-2}}{n^{q-2}} \le c_{K,q}^{2q}
 \label{eq:balance}
\end{equation}
by the scale condition~\eqref{eq:condition}. Choosing \(c_{K,q}\) sufficiently small ensures that \(\tau\) is as large as needed.

Let \(\mathcal D\) denote the sigma-field generated by the indices and values of the discarded observations, and write \(I:=\{i:U_i\le\tau\}\). Conditional on \(\mathcal D\), the retained observations are independent, each with its own law given \(U_i\le\tau\). Write \(\theta_i:=\Pp(U_i\le\tau)\), and let \(\mu_i\) and \(C_i\) denote the mean and covariance under that law. Set \(\Sigma_i:=\operatorname{Cov}(X_i)\). Since \(\E X_i=0\) and \(\max_i\E U_i^q\le K\), truncation gives
\begin{equation}
 1-\theta_i\le K\tau^{-q},\qquad
 \|\mu_i\|_\infty\le C_K\tau^{1-q},\qquad
 \|C_i-\Sigma_i\|_{\max}\le C_K\tau^{2-q}.
 \label{eq:mom}
\end{equation}
Specifically, \(\E[U_i^a\mathbf{1}_{\{U_i>\tau\}}]\le K\tau^{a-q}\) for \(a=1,2\), and \(\theta_i\ge1/2\) for large \(\tau\).

The discarded count is a sum of independent indicators with mean at most \(Kn\tau^{-q}\). For a sufficiently large constant \(L_K\), a Chernoff bound gives
\[
 \Pp(\mathcal E^c)\le e^{-4H},\qquad
 \mathcal E:=\{|I^c|\le L_K n\tau^{-q}\},
\]
since \(n\tau^{-q}=H\). In particular, \(\Pp(\mathcal E^c)\le n^{-2}\alpha\). On \(\mathcal E\) the conditional covariance \(C_I:=n^{-1}\sum_{i\in I} C_i\) of the centered, retained sum satisfies
\[
 \|C_I-R\|_{\max}\le C_K\tau^{2-q}+K^{2/q}|I^c|/n\le C'_K\tau^{2-q},
\]
by~\eqref{eq:mom} and \(\|\Sigma_i\|_{\max}\le K^{2/q}\). Consequently its coordinate standard deviations \(s_j:=\sqrt{(C_I)_{jj}}\) are bounded away from zero, and its correlation matrix \(R_I\) satisfies \(\|R_I-R\|_{\max}\le C_K\tau^{2-q}\). Center each retained coordinate by \(\mu_{ij}\), scale it by \(s_j\), and put zero in the positions indexed by \(I^c\). These independent vectors have unit aggregate coordinate variances and envelope at most \(C\tau\). The bounded comparison~\eqref{eq:bounded} and the balance~\eqref{eq:balance} give additive rectangle error at most \(C_K(A_n+n^{-2})\) for their self-normalized sums, also after replication to any dimension \(D\) with \(\log(e n D)\le C H\).

\medskip
\noindent\emph{Step 2: Removing conditional centering and covariance shifts.}
We next compare the uncentered self-normalized vector \(T_c\) of the retained observations to \(G\sim N(0,R)\). For a centered, standardized retained column \(z\), adding the vector \(a=(\mu_{ij}/s_j)_{i\in I}\) restores its conditional means. The triangle inequality gives
\[
 \left\|\frac{z+a}{\|z+a\|_2}-\frac{z}{\|z\|_2}\right\|_2
 \le \frac{2\|a\|_2}{\|z\|_2}
\]
when the norms are positive. By the bounded-observation denominator bound, all replicated columns satisfy \(\|z\|_2^2\ge n/2\) with conditional probability \(1-O(n^{-2})\). On this event, \(\|a\|_2\le C_K\sqrt n\,\tau^{1-q}\) is smaller than \(\|z\|_2\). Taking the inner product with the vector of ones, whose norm is at most \(\sqrt n\), bounds the displacement of each self-normalized statistic by \(C_K\sqrt n\,\tau^{1-q}\). Gaussian anti-concentration bounds the resulting additive rectangle error by \(C_K\sqrt{nH}\,\tau^{1-q}+O(n^{-2})\).

To compare Gaussian targets, put \(\theta_*:=\min_i\theta_i\). For each \(i\), the matrix
\[
 \Sigma_i-\theta_i C_i
 =\E[X_iX_i^\top\mathbf{1}_{\{U_i>\tau\}}]+\theta_i\mu_i\mu_i^\top
\]
is positive semidefinite. Hence \(S_{\mathrm{rem}}:=R-\theta_* C_I\) is positive semidefinite, and its diagonal entries are at most \(C_K\tau^{2-q}\) on \(\mathcal E\). Take independent \(G_I\sim N(0,R_I)\) and \(Z\sim N(0,S_{\mathrm{rem}})\). Then \(G_j:=\sqrt{\theta_*}\,s_jG_{I,j}+Z_j\) has the required joint law, and each difference \(G_j-G_{I,j}\) has standard deviation at most \(C_K\tau^{1-q/2}\). Across \(D\) replicated coordinates the maximum difference is at most \(C_K\sqrt H\,\tau^{1-q/2}\) outside an event of probability \(O(n^{-2})\). Gaussian anti-concentration bounds the resulting rectangle error by \(C_K H\tau^{1-q/2}+O(n^{-2})\), which is at most \(C_K(A_n+n^{-2})\) by~\eqref{eq:balance}.

Applying Lemma~\ref{lem:root} to these combined additive errors yields, for any fixed \(c_0 > 0\),
\begin{equation}
 \left| \frac{\Pp(T_c \notin A' \mid \mathcal D)}{p_{A'}} - 1 \right|
 \le C_{K,q,c_0}\bigl(A_n + n^{-2}\bigr)
 \label{eq:clean}
\end{equation}
uniformly over all realizations of \(\mathcal D\) in \(\mathcal E\) and all rectangles \(A'\) with \(p_{A'} := \Pp(G \notin A') \ge c_0 \alpha\) (which require at most \(1/(c_0 \alpha)\) copies). Note that \(A'\) is allowed to depend on \(\mathcal D\), because the comparison holds uniformly for every fixed realization of the discarded observations.

One routine check remains before we restore the discarded observations: we need a high-probability lower bound on the uncentered retained sums of squares
\[
 Q_{c,j} := \sum_{i \text{ retained}} X_{ij}^2, \qquad 1 \le j \le d.
\] On \(\mathcal E\), the conditional second moments sum to at least \(n s_j^2\) in every retained column, and each conditional \(q\)th moment is at most \(2K\). Truncating the squares at a sufficiently large fixed constant therefore leaves a total conditional expectation of at least \(n/2\) in every column. Hoeffding's inequality gives \(\min_j Q_{c,j}\ge c n\) except with conditional probability at most \(d e^{-c'n}\), which is at most \(C n^{-2}\alpha\) by~\eqref{eq:condition}. In Steps~4 and~5 we apply the conditional comparison on \(\mathcal E\). Its complement contributes at most \(n^{-2}\alpha\) to the unconditional exit probability.

\medskip
\noindent\emph{Step 3: Classifying the discarded observations by size.}
Represent a rectangle exit as a union of upper exceedances across the \(2d\) signed coordinates, with thresholds \(t_j\). We may restrict to \(|t_j| \le v := \sqrt{8 H}\) without loss of generality. Lowering any threshold above \(v\) down to \(v\) alters either exit probability by at most \(2d\) times a scalar tail at \(v\), which is at most \(2d e^{-4H} \le 2 n^{-3}\alpha\) for \(G\) by Mills' ratio and at most \(C_{K,q} n^{-3}\alpha\) for \(T\) by the scalar self-normalized moderate-deviation theorem of Jing, Shao, and Wang~\cite{jsw} (since \(A_n \le c_{K,q}\) ensures \(v \le c'_{K,q} n^{(s-2)/(2s)}\) for \(s := \min(q, 3)\)). Conversely, if some \(t_j < -v\), the opposite scalar tail bound forces both exit probabilities to lie within \(C_{K,q} n^{-3}\) of \(1\). Denote the resulting trimmed rectangle by \(A\) and set \(p := p_A \ge \alpha\).

Among the discarded observations (\(U_i > \tau\)), call an observation \emph{large} if \(U_i > \sqrt{n}/(1 + v)\) and \emph{intermediate} otherwise. By the scale balance~\eqref{eq:balance}, this second cutoff exceeds \(\tau\) for all large \(n\). Let \(r\) be the number of large observations, and define
\[
 h := \frac{1}{\sqrt{cn}}\sum_{i\text{ intermediate}} U_i, \qquad
 \Delta_n := r + (1 + v) h.
\]
Each discarded observation contributes at most a fixed constant to \(\Delta_n\): a large observation adds \(1\), and an intermediate observation adds at most \((1 + v) \frac{\sqrt{n}/(1 + v)}{\sqrt{cn}} = c^{-1/2}\). In addition,
\[
 \E \Delta_n \le \frac{C(1+v)}{\sqrt n}\sum_{i=1}^n\E\bigl[U_i \mathbf{1}_{\{U_i > \tau\}}\bigr] \le C_K A_n.
\]
Because the observations are independent and each summand in \(\Delta_n\) is uniformly bounded, we have \(\E e^{\lambda \Delta_n} \le \exp(C_\lambda \E \Delta_n) \le 1 + C'_{\lambda,K} A_n\) for every fixed \(\lambda > 0\) whenever \(A_n \le c_{K,q}\). Splitting at the fixed threshold \(1/2\), Markov's inequality gives \(\Pp(\Delta_n > 1/2) \le 2\E\Delta_n \le 2 C_K A_n\), while the elementary inequality
\[
 e^{\lambda \Delta_n}\mathbf{1}_{\{\Delta_n > 1/2\}}
 \le \frac{1}{1 - e^{-\lambda/2}}\bigl(e^{\lambda \Delta_n} - 1\bigr)
\]
gives \(\E\bigl[e^{\lambda \Delta_n}\mathbf{1}_{\{\Delta_n > 1/2\}}\bigr] \le C''_{\lambda,K} A_n\).

\medskip
\noindent\emph{Step 4: Typical realizations (\(\Delta_n \le 1/2\)) and the unequal-threshold hazard bound.}
When \(\Delta_n \le 1/2 < 1\), there are no large observations (\(r = 0\)), and \((1 + v) h = \Delta_n \le 1/2\). On the good denominator event \(\min_j Q_{c,j} \ge cn\), express the numerator contribution of the intermediate observations in signed coordinate \(j\) as \(\zeta_j \sqrt{Q_{c,j}}\) and their sum of squares as \(\xi_j Q_{c,j}\). By definition of \(h\), we have \(|\zeta_j| \le h\) and \(0 \le \xi_j \le h^2\). In terms of the retained self-normalized statistic \(T_{c,j}\), the full exceedance condition \((T_{c,j}\sqrt{Q_{c,j}} + \zeta_j\sqrt{Q_{c,j}})/\sqrt{Q_{c,j}(1 + \xi_j)} > t_j\) rearranges to
\[
 T_{c,j} > t_j\sqrt{1 + \xi_j} - \zeta_j.
\]
Regardless of the sign of \(t_j\), the right-hand side differs from \(t_j\) by at most \(|t_j|(\sqrt{1 + \xi_j} - 1) + |\zeta_j| \le v h^2 + h \le \frac{3}{2}\Delta_n/(1 + v)\). Conditional on \(\mathcal D\), the full exit event is therefore bracketed by shifting every threshold \(t_j\) by \(\pm\frac{3}{2}\Delta_n/(1 + v)\).

Since \(\Lambda'(t) = \phi(t)/\phib(t) \le C(1 + t_+)\), shifting each threshold \(|t_j| \le v\) by this amount changes its cumulative hazard \(\Lambda(t_j)\) by at most \(C'\Delta_n\). Applying Lemma~\ref{lem:rect-hazard} in both directions shows that the two bracketing rectangles have Gaussian exit probabilities between \(e^{-C'\Delta_n} p\) and \(e^{C'\Delta_n} p\) (in particular, at least \(e^{-C'/2}\alpha\)). By the conditional comparison~\eqref{eq:clean}, conditional on \(\mathcal D\), the sample exit probability lies between \(\{1 - C_{K,q}(A_n + n^{-2})\}e^{-C'\Delta_n} p - C n^{-2}\alpha\) and \(\{1 + C_{K,q}(A_n + n^{-2})\}e^{C'\Delta_n} p + C n^{-2}\alpha\). Because \(|e^{\pm C'\Delta_n} - 1| \le C''\Delta_n\) on \([0, 1/2]\) and \(\Pp(\Delta_n > 1/2) \le 2 C_K A_n\), integrating over \(\{\Delta_n \le 1/2\}\) gives a contribution within \(C_{K,q}(A_n + n^{-2}) p\) of \(p\).

\medskip
\noindent\emph{Step 5: Rare realizations (\(\Delta_n > 1/2\)).}
It remains to bound the contribution of the event \(\{\Delta_n > 1/2\}\). If \(p \ge 1/2\), then \(\Pp(\Delta_n > 1/2) \le 2 C_K A_n \le 4 C_K A_n p\) already suffices. Assume therefore that \(p < 1/2\), which forces every threshold \(t_j\) to be positive.

Appending \(r\) large observations to a column can increase the squared positive part of its self-normalized statistic by at most \(r\). To see this, write the column sum as \(S_{\text{old}} + S_{\text{new}}\) and its sum of squares as \(Q_{\text{old}} + Q_{\text{new}}\). On the good denominator event, \(Q_{\text{old}}\ge Q_{c,j}>0\). If \(Q_{\text{new}}=0\), every appended entry in this column is zero and the normalized statistic is unchanged. For \(Q_{\text{new}}>0\), Cauchy--Schwarz gives \(|S_{\text{new}}|\le\sqrt{rQ_{\text{new}}}\). Applying it once more to the two-term sum gives
\[
 \frac{(S_{\text{old}} + S_{\text{new}})_+^2}{Q_{\text{old}} + Q_{\text{new}}}
 \le \frac{(S_{\text{old}})_+^2}{Q_{\text{old}}} + \frac{S_{\text{new}}^2}{Q_{\text{new}}}
 \le \frac{(S_{\text{old}})_+^2}{Q_{\text{old}}} + r.
\]
If \(r \ge 1\) and \(t_j^2 \le r\) for some face \(j\), then \(p \ge \phib(t_j) \ge \phib(\sqrt{r}) \ge e^{-C r}\), so the conditional exit probability is trivially at most \(1 \le e^{C r} p \le e^{C \Delta_n} p\). In all remaining cases, we have \(t_j^2 > r\) for every face (including when \(r = 0\)). An exit at face \(j\) therefore implies \(S_{\text{old}}/\sqrt{Q_{\text{old}}}>\sqrt{t_j^2-r}>0\). Since \(S_{\text{old}}>0\), replacing \(Q_{\text{old}}\) by \(Q_{c,j}\le Q_{\text{old}}\) can only increase this ratio. The intermediate observations contribute at most \(h\) in units of \(\sqrt{Q_{c,j}}\), so the retained statistic satisfies \(T_{c,j}>u_j:=\sqrt{t_j^2-r}-h\).

We bound the cost of lowering \(t_j\) to \(u_j\) in \(\Lambda\)-coordinates in two pieces. First, lowering \(t_j\) to \(\sqrt{t_j^2 - r}\) decreases \(t_j^2\) by \(r\) and decreases \(t_j\) itself by at most \(\sqrt{r}\), so \(\Lambda(t_j) - \Lambda(\sqrt{t_j^2 - r}) \le C r\). Second, lowering the threshold further by \(h\) costs at most \(C(1 + v) h\). By Lemma~\ref{lem:rect-hazard}, the enlarged rectangle \(\{z : \max_j (z_j - u_j) \le 0\}\) has Gaussian exit probability between \(p\) and \(e^{C \Delta_n} p\). Applying the conditional comparison~\eqref{eq:clean} given \(\mathcal D\) bounds the conditional sample exit probability by \(C e^{C \Delta_n} p + C n^{-2}\alpha\). Integrating over \(\{\Delta_n > 1/2\}\) and using \(\E\bigl[e^{C \Delta_n}\mathbf{1}_{\{\Delta_n > 1/2\}}\bigr] \le C''_K A_n\) gives a total contribution of at most \(C_{K,q}(A_n + n^{-2}) p\). Combining Steps~3--5 proves the finite-sample bound~\eqref{eq:result}. \hfill\qedsymbol

\subsection{Tail probabilities in the sharpness example}\label{app:sharp}

We now calculate the sampling, Gaussian, and conditional multiplier tails in the Bernoulli activation construction from Section~\ref{sec:gaussian}. The same calculations also give its \(\psi_\gamma\) (\(\gamma \ge 1\)) and bounded variants.

\medskip
\noindent\emph{Sample tail probability.}
Let \(I_1, \ldots, I_n\) be the activation indicators across the \(n\) observations, and condition on the number \(N := \sum_{i=1}^n I_i\) of activated observations. Given \(N = k\), every unscaled coordinate \(j\) has the exact same sum of squares: \(n - k\) unactivated observations contribute \(1\) each and \(k\) activated observations contribute \(a^2\) each, so every denominator equals \(\sqrt{n - k + k a^2}\). In the numerator, each coordinate equals the sum \(S_{n-k}\) of the \(n - k\) shared unactivated signs plus a sum of \(k\) independent signs multiplied by \(a\), which is at most \(k a\). Therefore, conditional on \(N = k\), the event \(\{M_T > x\}\) implies \(S_{n-k} / \sqrt{n - k} > y_k\), where
\[
 y_k := x\sqrt{1 + \frac{k a^2}{n - k}} - \frac{k a}{\sqrt{n - k}}.
\]

Recall from Section~\ref{sec:gaussian} that \(L = n^{(q-2)/(3q-2)}\) with \(x = \sqrt{L}\), \(\pi_n = L/n\), and \(a = \kappa \pi_n^{-1/q}\). A direct check shows that \(x a L / \sqrt{n} = \kappa\) and \(x^2 k a^2 / n = O(L^{-1})\) uniformly for \(0 \le k \le 4L\). Expanding the square root, we therefore obtain that
\[
 y_k = x - \frac{\kappa k}{x L} + o(x^{-1})
\]
uniformly over \(k \le 4L\). Since \(x = o(n^{1/6})\), the classical moderate-deviation theorem for sums of Rademacher signs together with Mills' ratio yields
\[
 \frac{\Pp(S_{n-k}/\sqrt{n - k} > y_k)}{\phib(x)} = \exp\!\left(\frac{\kappa k}{L}\right) + o(1)
\]
uniformly for \(k \le 4L\).

To evaluate the average over \(N \sim \operatorname{Binomial}(n, L/n)\), note that \(N / L \to 1\) in probability, while the binomial Chernoff bound gives \(\Pp(N > 4L) \le \exp\{-(4\log 4 - 3)L\} = o(\phib(x))\) because \(\phib(x) = \exp\{-(1/2 + o(1))L\}\). For the matching lower bound, observe that whenever \(k \le 1.1 L\), the probability that at least one of the \(d = \lfloor e^L \rfloor\) columns has all \(k\) of its activated signs equal to \(+1\) is \(1 - (1 - 2^{-k})^d\). Since \(d \cdot 2^{-k} \ge \lfloor e^L \rfloor \exp(-1.1 L \log 2) \to \infty\), this probability tends to \(1\) uniformly over \(k \le 1.1 L\). Because that event is independent of \(S_{n-k}\) and achieves the exact numerator upper bound \(k a\), averaging over \(N\) gives \(\Pp(M_T > x)/\phib(x) \to e^\kappa\).

\medskip
\noindent\emph{Gaussian tail probability.}
Turning to \(G \sim N(0, \operatorname{Cov}(X))\), compute the pairwise correlation: for any \(j \ne k\), we have \(\operatorname{Cov}(Y_j, Y_k) = 1 - \pi_n\), so \(G\) has an equicorrelated structure and \(M_G\) has the same distribution as
\[
 \sqrt{1 - s^2}\,Z_0 + s M_Z, \qquad s := \frac{a\sqrt{\pi_n}}{\sigma}, \qquad M_Z := \max_{1 \le j \le d} Z_j,
\]
where \(Z_0, Z_1, \ldots, Z_d\) are independent standard normals. Because \(d = \lfloor e^L \rfloor\), standard extreme-value theory gives \(M_Z / \sqrt{2L} \to 1\) in probability. We also have \(x s \sqrt{2L} \to \sqrt{2}\,\kappa\) and \(x^2 s^2 \to 0\). Conditioning on \(M_Z\) and applying Mills' ratio to \(Z_0\) therefore shows that
\[
 \frac{\Pp(M_G > x \mid M_Z)}{\phib(x)} \longrightarrow e^{\sqrt{2}\,\kappa} \qquad \text{in probability}.
\]
On the event \(\{M_Z \le 3\sqrt{L}\}\), this conditional ratio is uniformly bounded, while the tail event satisfies \(\Pp(M_Z > 3\sqrt{L}) \le d e^{-9L/2} = o(\phib(x))\). 
By dominated convergence, we obtain that \(\Pp(M_G > x)/\phib(x) \to e^{\sqrt{2}\,\kappa}\). Dividing the sample limit by the Gaussian limit proves the claimed ratio \(\exp\{-(\sqrt{2} - 1)\kappa\}\). Both tails decay at the rate \(\exp\{-(1/2 + o(1))L\}\), but with distinct leading constants relative to \(\phib(x)\).

\medskip
\noindent\emph{Conditional multiplier tail probability.}
Given \(N=k\), the \(d\) columns independently draw their active signs from the \(2^k\) possible patterns. The probability that any pattern is missing is at most \(2^k(1-2^{-k})^d\le 2^k\exp(-d2^{-k})=o(1)\), uniformly for \(k\le1.1L\). Since \(N/L\to1\) in probability, with probability tending to one every pattern occurs. On this event we can choose a column whose signs agree with all the active Gaussian multipliers, whatever their realization. Thus the uncentered multiplier maximum with its empirical denominator has the exact conditional law
\[
 M_{\mathrm{raw}}^*\ \stackrel{d}{=} \frac{\sqrt{n-k}\,Z+a B_k}{\sqrt{n-k+ka^2}},\qquad
 B_k:=\sum_{i=1}^{k}|e_i|,
\]
where \(Z,e_1,\ldots,e_k\) are independent standard normals. The inactive observations yield the shared term \(\sqrt{n-k}\,Z\).

For any deterministic sequence \(k/L\to1\), the law of large numbers gives \(B_k/k\to\sqrt{2/\pi}\) in multiplier probability. Given \(B_k\), the threshold for \(Z\) is
\[
 y(B_k):=x\sqrt{1+\frac{ka^2}{n-k}}-\frac{a B_k}{\sqrt{n-k}}.
\]
Since \(xaL/\sqrt n=\kappa\) and \(x^2 ka^2/n=o(1)\), we have \(x\{x-y(B_k)\}\to\kappa\sqrt{2/\pi}\) in multiplier probability. On \(\{B_k\le CL\}\), Mills' ratio bounds \(\phib(y(B_k))/\phib(x)\) uniformly. Gaussian concentration for the \(\sqrt{k}\)-Lipschitz function \(B_k\) gives \(\Pp^*(B_k>CL)=o(\phib(x))\) for a sufficiently large fixed \(C\). Averaging the tail ratio and using \(N/L\to1\) gives \(\Pp^*(M_{\mathrm{raw}}^*>x)/\phib(x)\to e^{\kappa\sqrt{2/\pi}}\) in probability.

It remains to center the data columns in the multiplier statistic. For the unscaled column \(y_j=(Y_{1j},\ldots,Y_{nj})^\top\), the common norm satisfies \(\|y_j\|_2/\sqrt n\to1\) in probability. Moreover, \(\max_j|\bar Y_j|\le (|S_{n-k}|+ka)/n=O_{\Pp}(n^{-1/2})\). Replacing \(y_j/\|y_j\|_2\) by the corresponding centered unit vector changes it in Euclidean norm by at most \(2\sqrt n\,|\bar Y_j|/\|y_j\|_2\). Let \(b\) be the maximum of these distances, so \(b=O_{\Pp}(n^{-1/2})\). Using the same normal multipliers in the two statistics, a Gaussian union bound shows that their maxima differ by at most \(3b\sqrt L\) except with conditional probability at most \(2d e^{-9L/2}=o(\phib(x))\). Since \(x b\sqrt L=o_{\Pp}(1)\), the Gaussian hazard inequality~\eqref{eq:hazard} for the raw unit-variance coordinates shows that shifting \(x\) by \(\pm3b\sqrt L\) changes the raw tail by a relative factor \(1+o_{\Pp}(1)\). This comparison proves the same limit for the centered multiplier maximum \(M^*\).

\medskip
\noindent\emph{\(\psi_\gamma\) and bounded variants.}
The exact same mechanism distinguishes our two stronger envelope assumptions:
\begin{itemize}
\item \emph{\(\psi_\gamma\) envelope (\(\gamma \ge 1\)):} Choose
\[
 L := \bigl(n / (\log n)^{2/\gamma}\bigr)^{1/3}, \qquad x := \sqrt{L}, \qquad \pi_n := \frac{L}{n}, \qquad a := \kappa (\log n)^{1/\gamma}.
\]
Again \(xaL/\sqrt n=\kappa\). For a sufficiently large fixed \(B\), the active observations contribute \(o(1)\) to the exponential moment, giving
\[
 \E\exp\!\left(\frac{\|X\|_\infty^\gamma}{B^\gamma}\right)
 = (1-\pi_n)e^{(1/(B\sigma))^\gamma}+\pi_n e^{(a/(B\sigma))^\gamma}\le 2
\]
for large \(n\). The three tail limits above therefore also hold at \(x=o(n^{1/6})\).
\item \emph{Bounded envelope:} Choose
\[
 a := 1, \qquad L := n^{1/3}, \qquad x := \sqrt L=n^{1/6}, \qquad \pi_n := \frac{L}{n}.
\]
Every denominator is now deterministically equal to \(\sqrt{n}\), and \(x L / \sqrt{n} = 1\). For symmetric Rademacher signs the scalar relative Gaussian approximation holds uniformly up to \(o(n^{1/4})\) (Su and Zhao~\cite[Corollary~5.1]{sz}), which includes \(x=n^{1/6}\). The calculations above therefore apply with \(\kappa=1\), giving a sampling-to-Gaussian tail ratio of \(e^{1-\sqrt2}\) when both \(\log d\) and \(\log(1/\Pp(M_G>x))\) have order \(n^{1/3}\). To place the threshold strictly inside the scalar range, take \(L=n^{1/3}w_n\) and \(x=n^{1/6}/w_n\), with \(w_n\to\infty\) arbitrarily slowly and \(w_n=o(n^{1/6})\). Then \(xL/\sqrt n=1\), \(x\to\infty\), and \(x^2=o(L)\). The same limiting ratios follow, since the exceptional probabilities of order \(e^{-cL}\) remain negligible relative to \(\phib(x)\).
\end{itemize}
In the finite-\(q\) example, \(\log d\) and \(\log(1/\Pp(M_G > x))\) both have order \(n^{(q-2)/(3q-2)}\) while all pairwise correlations approach \(1\), so there is no conflict with Corollary~\ref{thm:gap}.

\subsection{Self-normalized comparison with different observation covariances}\label{app:hetero}

We prove the additive comparison used in Theorem~\ref{thm:marginal-gap}. Work in dimension \(D\), put \(L:=\log(2enD)\), and let \(\Sigma_i:=\operatorname{Cov}(X_i)\). Our starting point is the weighted expansion of the self-normalized statistic in Su and Zhao~\cite[Lemmas~5.7--5.10 and Proposition~5.1]{sz}. Their replacement proposition allows different laws with a common covariance. We verify the denominator and Gaussian comparison estimates for different \(\Sigma_i\), and then track the smoothing constants to obtain an explicit error.

\emph{Replacing a single observation.}
Let \(Y_i\sim N(0,\Sigma_i)\) be independent of each other and of the data. In the successive replacements \(X_i\mapsto Y_i\), delete observation \(i\) and denote the sum and sum of squares of the remaining observations in coordinate \(j\) by \(S_j,Q_j\). Every mixed sample has the same coordinate variance total before deletion, namely \(n\). Since \(\max_{i,j}(\Sigma_i)_{jj}\le K^{2/q}\), the remaining total lies between \(n-K^{2/q}\) and \(n\). The original and Gaussian coordinates have \(q\)th moments bounded by a constant \(K'\) depending only on \(q,K\).

These facts give uniform control of the denominators and of the retained ratios \(t_j:=S_j/\sqrt{Q_j}\), with \(0/0:=0\). To verify this, truncate each retained square at a fixed \(B^2\), taking \(K'B^{2-q}\le1/8\). For all sufficiently large \(n\), the expectations of the truncated squares sum to at least \(3n/4\). Hoeffding's inequality thus gives \(\Pp(Q_j<n/2)\le e^{-cn}\). By the scalar inequality of Lai, Shao and Wang~\cite[Lemma~3.2, (3.5)]{lsw11}, if \(B_j^2:=\E Q_j\), then
\[
 \Pp\{|S_j|\ge u\sqrt{Q_j+5B_j^2}\}\le\sqrt{2}\,e^{-u^2/8},\qquad u>0 .
\]
On \(Q_j\ge n/2\), we have \(Q_j+5B_j^2\le11Q_j\). A union bound and integration up to the deterministic bound \(|t_j|\le\sqrt n\) therefore give, for each coordinate group \(C_g\),
\begin{equation}\label{eq:hetero-max}
 \E\bigl(1+\max_{j\in C_g}|t_j|\bigr)^q
 \le C\{\log(e|C_g|)\}^{q/2}+C|C_g|n^{q/2}e^{-cn}.
 \end{equation}
All these estimates apply to every deletion and every stage of replacement.

On \(\min_j Q_j\ge n/2\), the incoming observation \(y\) changes \(t_j\) to \(v_{t_j}(y_j/\sqrt{Q_j})\), where \(v_t(u):=(t+u)/\sqrt{1+u^2}\). Its first two derivatives at zero are \(1\) and \(-t\). For a smooth test \(F\) of the vector of ratios the conditional quadratic Taylor polynomial is consequently
\[
 F(t)+\sum_j F_j(t)\frac{y_j}{\sqrt{Q_j}}
 +\frac12\sum_{j,k}\bigl\{F_{jk}(t)-\mathbf{1}_{\{j=k\}}t_jF_j(t)\bigr\}
               \frac{y_jy_k}{\sqrt{Q_jQ_k}}.
\]
The incoming observations \(X_i\) and \(Y_i\) have identical conditional expectations of this polynomial because both have mean zero and covariance \(\Sigma_i\).

\emph{The Gaussian endpoint.}
After all replacements \(W_j:=n^{-1/2}\sum_iY_{ij}\) has joint law \(N(0,R)\). Put \(V_j:=n^{-1}\sum_iY_{ij}^2\) and \(a_{ij}:=(\Sigma_i)_{jj}\). The variable \(nV_j\) is distributed as \(\sum_i a_{ij} Z_i^2\) for independent standard normals \(Z_i\), with \(\sum_i a_{ij}=n\) and \(\sum_i a_{ij}^2\le K^{2/q}n\). Bernstein's inequality for these weighted squares and the Gaussian tail bound for \(W_j\) show that, outside probability \(O(n^{-2})\),
\[
 \max_j |V_j-1|\le C_K\{\sqrt{L/n}+L/n\},\qquad \max_j |W_j|\le C\sqrt L .
\]
For \(L/n\) small, moving from \(W_j\) to \(W_j/\sqrt{V_j}\) therefore changes the score \(g(t):=(t+\sqrt{t^2+1})^2/4\) by at most \(C_K L^{3/2}/\sqrt n\) uniformly in \(j\), since \(|g'(t)|\le C(1+|t|)\).

\emph{Quantitative smoothing under a single gap.}
We record the dependence on the smoothing parameters for the single-gap class.
Pass to signed coordinates, placing upper and lower faces in two separate groups.
There are at most two groups, each of dimension at most \(D\), and distinct
coordinates in the same group have correlation at most \(1-a\), where \(a:=c_0\).
Deleting infinite constraints or taking monotone limits covers unbounded
rectangles. Using the signed coordinate indices and their finite upper thresholds \(b_j\), write
\[
 g(t):=\tfrac14(t+\sqrt{1+t^2})^2,\qquad
 z_j(t):=g(t_j)-g(b_j),\qquad Y(t):=\max_j z_j(t).
\]
Thus \(Y(t)\le0\) gives the original rectangle event. Su and Zhao~\cite[Lemma~5.4]{sz} give \(\Pr(Y(G)\in I)\le C|I|\) for every interval \(I\), because the ratio of the normal hazard to \(g'\) is bounded on \(\mathbb R\): \(g'(t)\asymp |t|^{-3}\) as \(t\to-\infty\), while the normal
hazard decays exponentially there, and the normal hazard and \(g'\) have linear growth
at \(+\infty\).

For a group \(C\) and \(\lambda\ge1\), put
\[
 A_C=\lambda^{-1}\log\sum_{j\in C}e^{\lambda z_j},\qquad
 B_C=(2\lambda)^{-1}\log\sum_{j\in C}e^{2\lambda z_j},
 \qquad A_*=\max_C A_C,\quad B_*=\max_C B_C .
\]
Then \(Y\le B_*\le A_*\) and \(2B_*-A_*\le Y\), since in a group
attaining \(B_*\), the ratio of the sums at \(2\lambda\) and \(\lambda\)
is at most \(\exp(\lambda Y)\).

We need a Gaussian estimate uniform also when the rectangle probability is
very small. For \(s\in\mathbb R\) write \(K_s=\{Y(G)\le s\}\) in Gaussian
factor space and \(p_s=\Pr(K_s)\). For \(p_s>0\), the entropy identity of Su and Zhao~\cite[Lemma~5.9]{sz} supplies \(V_s\ge0\) with
\(\int_{K_s}V_s\,d\gamma=2p_s\log(1/p_s)\). The proof of that lemma gives,
for \(x\in K_s\), each group \(C\), and \(r\ge0\),
\[
 \#\{j\in C:s-z_j(x)\le r\}
 \le \exp\{(C_1/a)[1+r+V_s(x)+\log(1/p_s)]\}.
\]
Here the dependence on \(p_s\) can be seen directly in its proof. The
coordinates with shifted thresholds \(g^{-1}(s+g(b_j))\le4\sqrt{1+r}\)
have count \(m\) with
\(\sqrt{a\log m}\le C(\sqrt{1+r}+\sqrt{\log(1/p_s)})\), by
Sudakov's lower bound and Gaussian concentration, since their common
upper-bound event contains \(K_s\). If \(m\le1\) this count is immediate.
For the remaining coordinates the high-threshold band argument of that
lemma gives \(\log m_\ell\le C(1+r+V_\ell)/a\) in each nonempty band,
where the nonnegative \(V_\ell\) sum to at most \(V_s(x)\), and the number of nonempty bands is at most \(C\exp(C(1+r))V_s(x)\). To see why these estimates are uniform in \(p_s\), put \(w:=1+r\) and divide thresholds above \(4\sqrt w\) into bands \([2^\ell 4\sqrt w,2^{\ell+1}4\sqrt w)\). By Su and Zhao~\cite[(5.32)]{sz}, a counted face in such a band lies within \(2r/b\) of its threshold \(b\). The contribution \(V_\ell\) of the disjoint time interval \([4^{-\ell}/16,4^{-\ell}/8]\) in Su and Zhao~\cite[(5.35)]{sz} is therefore at least \(c\E[(\kappa M_\ell-C\sqrt w)_+^2]\), with absolute \(c,\kappa>0\) and \(M_\ell\) the maximum of the band normals evaluated on a standard Gaussian vector. Sudakov's inequality gives the stated bound for \(\log m_\ell\), and the tail of any one of those normals gives \(V_\ell\ge ce^{-Cw}\) in every nonempty band. Adding the counts proves the display.

On \(K_s\) all deficits \(s-z_j(x)\) are nonnegative. Integrating the last
count against \(\lambda e^{-\lambda r}\,dr\), for \(\lambda\ge2C_1/a\),
bounds \(\log\sum_{j\in C}\exp\{-\lambda(s-z_j(x))\}\) by
\(C[1+V_s(x)+\log(1/p_s)]/a\), simultaneously in \(C\).
Markov's inequality and \(p_s\log(1/p_s)\le1/e\) therefore give
\[
 \Pr\{Y(G)\le s,\ A_*(G)>s+u\}\le C/(a\lambda u),\qquad u>0.
\]
This estimate holds also for \(p_s=0\), when the event is null.

For \(0<\tau<1\), smooth the maximum of the one or two group values via
\(F_\tau(v)=\tau\log\sum_C e^{v_C/\tau}\), and put
\(\widetilde A=F_\tau((A_C)_C)\), \(\widetilde B=F_\tau((B_C)_C)\).
Each differs from the corresponding maximum by a number in \([0,\tau]\).
Fix a smooth nonincreasing cutoff \(\chi\) equal to one on
\((-\infty,0]\) and zero on \([1,\infty)\). The functions
\[
 H^-=\chi(1+\widetilde A/\tau),\qquad
 H^+=\chi((2\widetilde B-\widetilde A-2\tau)/\tau)
\]
satisfy \(H^-\le{\bf1}_{\{Y\le0\}}\le H^+\).
For the lower test, \(Y\le-3\tau\) and \(A_*\le-2\tau\) imply \(H^-=1\).
The strip bound and the preceding count estimate bound its Gaussian loss
by \(C\{\tau+1/(a\lambda\tau)\}\).
For the upper test, \(Y>5\tau\) and \(H^+>0\) imply \(B_*-4\tau>\tau\)
and \(2B_*-A_*<4\tau\). Let \(r_k=\tau(3/2)^k\). On
\(r_k<B_*-4\tau\le3r_k/2\), we have \(Y\le s_k:=4\tau+3r_k/2\)
and \(A_*>s_k+r_k/2\). The count estimate and
\(\sum_{k\ge0} r_k^{-1}=3/\tau\) give the same Gaussian loss for the
upper test, including the strip \(0<Y\le5\tau\).

We detail the constants in the smooth replacement step because fixed-parameter
convergence alone cannot justify the choice of \(\lambda\) below.
Retain all observations except the incoming one and write \(t_j\) for
their self-normalized statistic and \(Q_j\) for their sum of squares.
In each group put \(v_C=1+\max_{j\in C}|t_j|\).
An incoming signed coordinate \(y_j\) changes \(t_j\) to
\((t_j+u)/\sqrt{1+u^2}\), with \(u=y_j/\sqrt{Q_j}\). Denote this
map by \(v_{t_j}(u)\) and use scaled coordinates \(h_j=v_Cu\).
For \(\nu=1,2\) write
\[
 R_{\nu j}(h)=\exp\{\nu\lambda[g(v_{t_j}(h/v_C))-g(t_j)]\}.
\]
Equation~(5.24) of Su and Zhao~\cite{sz} gives \(R_{\nu j}(0)=1\) and \(0<R_{\nu j}\le e^{3\lambda}\) globally. The chain rule as in the proof of their Proposition~5.1 gives \(\sup_{|h|\le1}|R_{\nu j}^{(k)}(h)|\le e^{C\lambda}\) for \(k=1,2,3\), since the first three scaled derivatives of \(g(v_{t_j}(h/v_C))\)
are bounded by absolute constants, and differentiating the exponential
contributes at most \(C(1+\lambda)^3e^{3\lambda}\).

Let \(w_{\nu Cj}\) be the original normalized weights in the exponential
sum of group \(C\) at \(\nu\lambda\). The change of the corresponding normalized log sum after adding the incoming
coordinate vector is \((\nu\lambda)^{-1}\log S_{\nu C}\), with
\(S_{\nu C}=\sum_{j\in C}w_{\nu Cj}R_{\nu j}(h_j)\).
Writing the test as a function \(\Psi(S)\) of these at most four sums,
we have \(|\Psi|\le1\), and on \([1/2,\infty)^4\) its derivatives through
order three have norm at most \(C\tau^{-3}\). In fact, the derivatives
of \(F_\tau\) of order \(k\le3\) are \(O(\tau^{1-k})\), those of
\(\chi(\cdot/\tau)\) are \(O(\tau^{-k})\), and the derivatives through
order three of \((\nu\lambda)^{-1}\log S_{\nu C}\) are bounded on this set.

Put \(B=\sum_{\nu,C,j}w_{\nu Cj}|h_j|^q\) and \(U=e^{C\lambda}\), enlarging
the absolute constant when necessary. Taylor expansion of each scalar
\(R_{\nu j}\) gives \(S={\bf1}+A+E+R\), where \(A,E\) are its weighted
linear and quadratic Taylor terms. Uniformly over the four coordinates,
\(|A|\le CU B^{1/q}\), \(|E|\le CU B^{2/q}\), and \(|R|\le CU B\).
The last bound uses the cubic remainder for \(|h|\le1\), boundedness of
\(R_{\nu j}\) for \(|h|>1\), and \(2<q\le3\). For \(B\le cU^{-q}\),
\(S\) and \({\bf1}+A+E\) have all coordinates at least \(1/2\). Taylor's
formula about \({\bf1}\) then bounds the error after its quadratic
polynomial in \(h\) by \(C\tau^{-3}U^3B\), using
\(B^{3/q}\le B\) in this case. For \(B>cU^{-q}\), use
\(|\Psi|\le1\) and bound the polynomial by
\(C[1+\tau^{-3}(U B^{1/q}+U^2 B^{2/q})]\), which is
at most \(C\tau^{-3}U^{q+2}B\). Thus a uniform remainder constant is
\(C\tau^{-3}e^{C\lambda}\). The linear and quadratic terms have equal
conditional expectations for the incoming observation and its Gaussian
replacement with matching covariance.

To sum the remainders, condition on the retained observations. On \(\min_j Q_j\ge n/2\), each family's weights sum to one, so the conditional expectation of \(B\) is at most \(C_{q,K} n^{-q/2}\sum_C v_C^q\). By~\eqref{eq:hetero-max}, summing over the \(n\) replacements costs at most \(C_{q,K}\tau^{-3}e^{C\lambda}\{r+nD e^{-cn}\}\), where \(r:=n^{1-q/2}L^{q/2}\). This includes the bad denominator events, on which we use boundedness of the tests. Both tests are \(C/\tau\)-Lipschitz in the scores under the maximum norm. The Gaussian endpoint comparison therefore adds at most \(C_K\tau^{-1}L^{3/2}/\sqrt n+O(n^{-2})\). For \(r\) sufficiently small, \(L\le n\), \(L^{3/2}/\sqrt n\le r\) since \(q\le3\), and \(nDe^{-cn}+n^{-2}\le C r\). Combining with the Gaussian sandwich gives additive rectangle error at most
\[
 C\{\tau+1/(a\lambda\tau)+\tau^{-3}e^{C\lambda}r\}.
\]
For sufficiently small \(r\), take \(\lambda=c\log(1/r)\) with
\(c>0\) sufficiently small and \(\tau=\lambda^{-1/2}\).
This gives \(C_a\{\log(e/r)\}^{-1/2}\). The bound with an enlarged
constant covers the remaining \(r\le1\) by the trivial additive error one.

\emph{Prescribed groups.}
When the number of groups can grow we use the fixed-smoothing comparison of Su and Zhao~\cite[Proposition~5.1 and the proof of Theorem~5.1]{sz}. We give the dependence on the group sizes that is needed for replication. Under the prescribed within-group gap, place positive and negative faces in separate copies of each group. This at most doubles the sum \(\sum_g\{\log(e|C_g|)\}^{q/2}\). Use their smooth maximum of group scores (equation~(5.26)) in the two test functions. At fixed smoothing parameters, their Lemmas~5.7 and~5.8 bound the Taylor remainder by a constant independent of the number of groups times \(\sum_{\nu,g,j} w_{\nu gj}|h_j|^q\), in the notation above. Covariance matching, the denominator estimate and~\eqref{eq:hetero-max} hence give a total replacement error bounded by a fixed multiple of
\[
 n^{1-q/2}\sum_g\{\log(e|C_g|)\}^{q/2}+n D e^{-cn}.
\]
If the first term tends to zero, the number of groups is \(o(n^{(q-2)/2})\) and \(\log\max_g|C_g|=o(n^{(q-2)/q})\). It follows that \(L=o(n^{(q-2)/q})\), so the exponential term and the Gaussian endpoint error tend to zero. The Gaussian comparison with the two test functions now proceeds as in Su and Zhao~\cite[\S5.5.5]{sz}, since the Gaussian vector has covariance \(R\) and only its within-group gaps enter the argument. First pass to the limit with the smoothing parameters fixed, then let the temperature parameter \(\lambda\) increase and the transition width decrease. This yields an additive \(o(1)\) uniformly over the stated arrays and rectangles whenever the displayed group condition holds.

\section{Relative error at nearby positive thresholds}\label{app:transition}
\subsection{Gaussian derivatives near the face thresholds}\label{sec:local-face}
For a rectangle whose finite thresholds are near $x>0$, we first bound derivatives of its Gaussian probability in units of its own exit probability. The empty set of signed faces is excluded throughout. We write $(j,\sigma)$ for an included face and use a single subscript when enumerating the faces.

Let $v_1,\ldots,v_D$ be the signed unit face normals of a coordinate rectangle with any subset of signed faces. Thus $D\le 2d$. Two opposite faces of the
same coordinate are called incompatible. For every other pair assume
$|v_i^\top v_j|\le 1-c$, where $0<c\le1$. With $Z$ a standard Gaussian on
the factor space, put
\[
 g(t)=\Pr\{v_i^\top Z\le t_i\text{ for all }i\},
 \qquad p(t)=1-g(t).
\]
Write $\partial_{i_1\cdots i_k}$ for differentiation in these threshold
coordinates, allowing repeated indices.

\begin{lemma}[Three relative derivative bounds]\label{lem:local-face}
For every $a>0$ and $0<c\le1$, set $\epsilon_c=c/12$. There is a constant $C_{a,c}$ with the following property.
Suppose $x>0$, $x^2\ge a\log(ed)$, and
$\max_i|t_i-x|\le\epsilon_c x$. Then for $k=1,2,3$,
\begin{equation}
 \sum_{i_1,\ldots,i_k}|\partial_{i_1\cdots i_k}g(t)|
 \le C_{a,c}\,p(t)(1+x)^k
 \label{eq:three-relative}.
\end{equation}
The derivative bounds hold directly when the covariance matrix of the unsigned
coordinates is positive definite. Their Taylor and finite-difference
consequences extend by regularization to singular covariance matrices. For
fixed $d$ the constants are uniform on compact subsets of $x>0$.
\end{lemma}

\begin{proof}
Work first with a positive definite covariance matrix for the unsigned
coordinates. Opposite endpoints of the same coordinate cannot be active
together, since $t_i>0$. For a set $S$ of distinct compatible faces, let
$V_S$ be their matrix of columns, $H_S=V_S^\top V_S$, and
$r_S^2=t_S^\top H_S^{-1}t_S$. Write
\[
 q_S=(\det H_S)^{-1/2}
 \int_{V_S^\top z=t_S,\ v_j^\top z\le t_j\ (j\notin S)}
       \phi(z)\,d\mathcal H(z),
\]
where $\phi$ is the standard Gaussian density on the factor space and the
integral uses Euclidean volume on the indicated affine subspace. This is the
density on the face in threshold coordinates. In particular,
\begin{equation}
 q_S\le (2\pi)^{-|S|/2}(\det H_S)^{-1/2}e^{-r_S^2/2}.
 \label{eq:q-marginal}
\end{equation}

We first control face sums whose determinants stay above a fixed
$\delta>0$. Set $R=K(1+x)$ with $K$ sufficiently large in terms of $a$.
Fix $k\le3$, let $|S|=k$, and suppose $r_S\le R$. From a point $y$ in the
relative interior of this face, move to the points $y+V_S u$ with
$0<u_i<R^{-1}$. Each such point lies outside the rectangle in factor space
and has unique Euclidean projection $y$ onto it. This follows from
$V_Su$ belonging to the outward normal cone at $y$. The resulting sets for
the relative interiors of distinct faces are disjoint. In the orthogonal
coordinates formed by the tangent and normal spaces, the volume element is
$(\det H_S)^{1/2}\,d\mathcal H(y)\,du$. In addition,
\[
 \phi(y+V_Su)/\phi(y)
 =\exp\{-t_S^\top u-\|V_Su\|_2^2/2\}\ge C_k^{-1},
\]
since $|t_i|\le r_S$ and $R\ge1$. It follows that the sum of
$R^{-k}(\det H_S)q_S$ over such faces is at most $C_k p(t)$.
For $r_S>R$ and $\det H_S\ge\delta$, equation~\eqref{eq:q-marginal}
bounds each $q_S(1+r_S)^j$ by $C_{j,\delta}e^{-R^2/4}$, for $j\le2$.
There are at most $(2d)^3$ face sets of a given size. Since
$\log(ed)\le x^2/a$ and
$p(t)\ge\bar\Phi((1+\epsilon_c)x)$, choosing $K$ sufficiently large
makes their total at most $C_{a,\delta} p(t)$. We have proved that
\begin{equation}
 \sum_{|S|=k,\ \det H_S\ge\delta}q_S(1+r_S)^j
 \le C_{a,\delta}\,p(t)(1+x)^{k+j},
 \qquad k\le3,\quad j\le2 .
 \label{eq:relative-face-good}
\end{equation}

All compatible singletons and pairs have determinants bounded below by
$c(2-c)$. For a triple $S$ the determinant can approach zero, but the
quadratic form in the Gaussian exponent compensates for that possibility.
The identity
\[
 \mathbf1^\top\operatorname{adj}(H_S)\mathbf1
 =\det\operatorname{Gram}(v_2-v_1,v_3-v_1)\ge 2c^3
\]
follows by writing the Gram determinant as four times the squared area of
the triangle with these three vertices. Its side lengths are at least
$\sqrt{2c}$ and its circumradius is at most one because its planar
circumcircle lies on the unit sphere. To quantify the allowable threshold variation, put $B=\operatorname{adj}(H_S)$, $a_{ij}=\|v_i-v_j\|_2$, and let $r$ be the circumradius. Twice the triangle area is
$D_S=\sqrt{\mathbf1^\top B\mathbf1}=a_{12}a_{13}a_{23}/(2r)$.
For each permutation $(i,j,k)$ of $(1,2,3)$,
$\sqrt{B_{ii}}=\sqrt{1-(v_j^\top v_k)^2}\le a_{jk}$, so
$\sqrt{B_{ii}}/D_S\le 2r/(a_{ij}a_{ik})\le1/c$. Write $e=t_S/x-\mathbf1$.
Since $B$ is positive semidefinite and $\|e\|_\infty\le c/12$,
\[
 \|B^{1/2}e\|_2\le\|e\|_\infty\sum_i\sqrt{B_{ii}}\le D_S/4 .
\]
The reverse triangle inequality gives $t_S^\top B t_S\ge(3D_S/4)^2x^2\ge c^3x^2$. Thus a triple with
$u=\det H_S$ satisfies
\[
 q_S\le C u^{-1/2}\exp\{-c^3x^2/(2u)\}.
\]
Choose $0<\delta<c(2-c)$ sufficiently small in terms of $a,c$.
As $x^2\ge a$, uniformly for $u\le\delta$ the prefactor is absorbed by
$C_{a,c}\exp\{c^3x^2/(4u)\}$. We can therefore arrange
$(2d)^3\sup_{0<u\le\delta}q_S\le C_{a,c}\bar\Phi((1+\epsilon_c)x)$,
using again $\log(ed)\le x^2/a$. This controls the remaining triple sum
by $C_{a,c}p(t)$.

For completeness, repeated derivatives introduce only bounded coefficients
and the already estimated radial weights. For $j\notin S$,
$\partial_j q_S=q_{S\cup\{j\}}$ by Gaussian slicing, with value zero for
incompatible faces. For $j\in S$,
\[
 \partial_j q_S=-(H_S^{-1}t_S)_j q_S
 -\sum_{b\notin S}(H_S^{-1}V_S^\top v_b)_j q_{S\cup\{b\}} .
\]
Conditional on $V_S^\top Z=t_S$, the component of $Z$ in the span
of $V_S$ equals $V_S H_S^{-1}t_S$. Differentiating this translation
and the marginal density gives the formula. We use it only for
$|S|\le2$, for which $\lambda_{\min}(H_S)\ge c$.
Starting with $\partial_i g=q_{\{i\}}$ gives
\begin{align*}
 \sum_i|\partial_i g|&\le\sum_{|S|=1}q_S,\\
 \sum_{ij}|\partial_{ij}g|&\le C_c\left[
   \sum_{|S|=1}(1+r_S)q_S+\sum_{|S|=2}q_S\right],\\
 \sum_{ijk}|\partial_{ijk}g|&\le C_c\left[
   \sum_{|S|=1}(1+r_S)^2q_S+
   \sum_{|S|=2}(1+r_S)q_S+\sum_{|S|=3}q_S\right].
\end{align*}
Each face in these sums has at most a fixed number of orderings and repeated
indices that produce it. The face estimates now prove
\eqref{eq:three-relative}. For singular covariance add independent Gaussian
noise in each unsigned coordinate and renormalize its variance to one.
All the bounds are uniform in the noise variance. Rectangle probabilities
converge at each threshold because every marginal is continuous, so
uniform Taylor bounds pass to the limit.
\end{proof}

If two threshold vectors in this neighborhood differ by
$s\le C/(1+x)$ in maximum norm, integrating the first derivative bound
for $\log p$ along their line segment shows that their exit probabilities
differ by a factor at most $\exp(C_{a,c}(1+x)s)$. The higher derivatives
in \eqref{eq:three-relative} can consequently be bounded using the exit
probability at either endpoint.

We will also use the Hessian bound to compare Gaussian exits as a covariance matrix varies. Suppose that throughout a covariance interpolation the marginal variances stay bounded above and below, the standardized correlation gap stays fixed, and every standardized signed threshold lies in the band of Lemma~\ref{lem:local-face}. For covariance endpoints $S_0,S_1$ and a fixed threshold vector $t$, Gaussian covariance differentiation gives
\begin{equation}\label{eq:band-covariance}
 \left|\log\frac{\Pp\{G_{S_1}\notin A(t)\}}{\Pp\{G_{S_0}\notin A(t)\}}\right|
 \le C(1+x)^2\|S_1-S_0\|_{\max},\qquad G_S\sim N(0,S).
\end{equation}
The covariance derivative contracts $S_1-S_0$ with half the spatial Hessian. Each signed threshold changes with one translation coordinate and a bounded inverse standard deviation, so the sum of the absolute Hessian entries is at most $C p(t)(1+x)^2$. Integration and regularization prove the claim.

\subsection{Replacing bounded shifts at relative cost}
\label{sec:relative-shifts}

The conditional Gaussian exit probability can vary substantially with the
discarded observations. A relative derivative estimate allows each Taylor
remainder to be paid for in units of the conditional exit probability itself.

\begin{lemma}[Multiplicative replacement]\label{lem:multiplicative}
Let $F:\mathbb R^m\to(0,1]$ be smooth. For $k=1,2,3$, suppose
$\sum_{j_1,\ldots,j_k}|\partial_{j_1\cdots j_k}F(w)|
\le A_k F(w)$ at every $w$. Let $D_i$ be independent centered vectors
with $\|D_i\|_\infty\le t$, $A_1t\le C_0$, and put
$\beta_D=\sum_i\mathbb E\|D_i\|_\infty^3$. If $A_3\beta_D$ is
sufficiently small, then, uniformly in deterministic $v$,
\begin{equation}
 \left|\log\frac{\mathbb E F(v+\sum_i D_i)}
                    {\mathbb E F(v+N)}\right|
 \le C_{C_0} A_3\beta_D,
 \qquad N\sim N(0,\textstyle\sum_i\operatorname{Cov}(D_i)).
 \label{eq:tr-mult}
\end{equation}
For centered Gaussians $N_1,N_2$ with covariances $S_1,S_2$ we also have
\begin{equation}
 \left|\log\frac{\mathbb E F(v+N_1)}{\mathbb E F(v+N_2)}\right|
 \le A_2\|S_1-S_2\|_{\max}/2 .
 \label{eq:tr-gauss}
\end{equation}
\end{lemma}
\begin{proof}
Integrating the derivative of $\log F$ yields
$F(w+u)/F(w)\le\exp(A_1\|u\|_\infty)$.
For one replacement, fix the partial sum $w$. Let $D_i',D_i''$
be independent copies of $D_i$, and compare $D_i$ with
$D_i^*=(D_i'+D_i'')/\sqrt2$. Their first two moments agree. The two
Taylor remainders at $w$ are bounded in expectation by
$C_{C_0}A_3\mathbb E\|D_i\|_\infty^3 F(w)$, since
$\|D_i^*\|_\infty\le\sqrt2t$.
The same logarithmic derivative bound gives
$F(w)\le e^{C_0}\mathbb E F(w+D_i)$ and an analogous inequality for
$D_i^*$. Integration over $w$ converts this into a logarithmic relative
change of at most $C_{C_0}A_3\mathbb E\|D_i\|_\infty^3$.
After $j$ generations the summands are $2^{-j/2}$ times
$2^j$ independent copies of each row. Their summed third moments are
$2^{-j/2}\beta_D$, and their individual bounds are no larger than $t$.
Summing the logarithmic changes and taking the ordinary multivariate CLT
limit proves \eqref{eq:tr-mult}. For \eqref{eq:tr-gauss}, interpolate linearly between $S_1$ and $S_2$.
The Gaussian differentiation identity, the assumption on the Hessian and
positivity of $F$ bound the absolute derivative of the logarithm of its
expectation by the displayed right side. Regularization treats singular
covariances.
\end{proof}

\subsection{Relative comparison for the clipped observations}

Let $H\ge1$ with $\log(end)+x^2\le C_0 H$, and write $z=1+x$. Assume $x\ge1$ and $x^2\ge a\log(ed)$. Let the independent observations $Y_i$ have raw aggregate second moment
\[
 \sum_i\mathbb E Y_iY_i^\top=\Sigma_*,
\]
where $\Sigma_*$ has unit diagonal and a fixed two-sided correlation gap. Let the finite signed thresholds $u=(u_f)_{f\in\mathcal I}$ obey $|u_f-x|\le\rho_c x$, where $c$ is a lower bound on the two-sided gap of $\Sigma_*$ and $\rho_c=\epsilon_{c/4}/4=c/192$. This leaves room for the conditional changes in thresholds and covariances. Write $p_*=\Pp\{G_{\Sigma_*}\notin A(u)\}$. At least one face is present, so $p_*\ge\phib((1+\rho_c)x)\ge e^{-C_1H}$. Our choices of the outer and inner truncation levels are
\[
 v=\varepsilon z/H,\qquad h=K\beta H/z^2,\qquad
 \theta=\beta(H/z)^3 ,
\]
where $\beta$ bounds $\sum_i\mathbb E\|Y_i\|_\infty^3$. We assume $\|Y_i\|_\infty\le v$ almost surely and $\sum_i\|\mathbb E Y_i\|_\infty\le C_2\beta/v^2$. Choose $m$ sufficiently large relative to $C_0$ and $C_1$. Choose $K$ sufficiently large and $\varepsilon$ sufficiently small in terms of the gap and $a,C_0,C_2,m$. We then assume $\theta$ sufficiently small in terms of these same constants. In particular $h/v=(K/\varepsilon)\theta/H$ is small. The outer cutoff keeps individual observations below order $1/z$. This permits a multiplicative Taylor estimate even when the Gaussian exceedance probability is small.

Set $W=\sum_iY_i$, $Q_j^{\rm emp}=\sum_iY_{ij}^2$ and $T_j=W_j/\sqrt{Q_j^{\rm emp}}$ with $0/0=0$. We will show
\begin{equation}\label{eq:sharp-output}
 \left|\frac{\Pp\{T\notin A(u)\}}{p_*}-1\right|
 \le C\{\theta+e^{-mH}/p_*\}.
\end{equation}

Retain row $i$ if $\|Y_i\|_\infty\le h$ and that event has probability at least $1/2$. Otherwise discard it. Let $\mathcal F_i$ reveal the retention indicator and the entire discarded row. Write
\begin{align*}
 D_i&=\mathbb E(Y_i\mid\mathcal F_i), & V_i&=\mathbb E(Y_i^{\odot2}\mid\mathcal F_i),\\
 D&=\sum_i D_i, & \overline V&=\sum_i V_i,\\
 Q&=\sum_i\operatorname{Cov}(Y_i\mid\mathcal F_i), & Q_0&=\mathbb E Q .
\end{align*}
Here the square $Y_i^{\odot2}$ is taken entrywise, and the conditioning concerns the clipped array $Y_i$. Conditional covariance decomposition gives $Q_0+\operatorname{Cov}(D)=\operatorname{Cov}(W)$. We will use
\[
 \|\operatorname{Cov}(D)\|_{\max}\le C(\beta/h+\beta/v),
 \qquad \|Q_0-\Sigma_*\|_{\max}
 \le C(\beta/h+\beta/v).
\]
To check the first inequality, the sum of the discarded second envelope moments is at most $2\beta/h$, including forced discards. For the latter, the event below $h$ has no larger probability than the complementary event, so its second moment costs at most that above $h$. If $r_i\ge1/2$ is a retention probability and $\mu_i$ its conditional mean, use $r_i\mu_i=\mathbb E Y_i-\mathbb E[Y_i\mathbf1_{\rm discard}]$. Cauchy--Schwarz bounds $r_i\|\mu_i\|_\infty^2$ by the discarded second envelope moment and $\|\mathbb EY_i\|_\infty^2$, up to an absolute factor. The latter quantities sum to at most $v\sum_i\|\mathbb EY_i\|_\infty\le C\beta/v$. This also proves the second inequality using the raw second moment assumption. In particular $Q_0$ has a fixed standardized gap. Its diagonal entries can be kept arbitrarily close to one, since $\beta/h=z^2/(KH)\le C_0\,4/K$ and $\beta/v=\theta z^2/(\varepsilon H^2)$.

Fix a small $r>0$ in terms of the gap. Outside a set of probability $C e^{-mH}$ we have
\begin{equation}\label{eq:sharp-corridor}
 \|D\|_\infty\le rx,\qquad \|\overline V-\mathbf1\|_\infty\le r,qquad
 \|Q-Q_0\|_{\max}\le \delta_Q:=C_m(\sqrt{h\beta H}+h^2H).
\end{equation}
For the first claim, centered increments have maximum norm at most $2v$, while the largest coordinate variance of their sum is at most $C z^2/(KH)+C\beta/v$. The Bernstein exponent at radius $rx/2$ exceeds $(m+2C_0+2)H$ on taking $K$ large and $\varepsilon$ small. Here $x\asymp z$ and $\|\mathbb ED\|_\infty\le C\beta/v^2=C\theta z/(\varepsilon^2H)$ is small compared with $rx$. For $\overline V$, independent increments are bounded by $v^2$, and the largest sum of their variances is at most $\sum_i\mathbb E\|Y_i\|_\infty^4\le C v\beta$. Its mean equals $\mathbf1$ by the raw second moment assumption. The Bernstein exponent at radius $r/2$ also exceeds $(m+2C_0+2)H$, since $v^2\le C_0\,4\varepsilon^2/H$ and $v\beta=\varepsilon\theta z^4/H^4$. For the last claim, each conditional covariance is a retention indicator times a deterministic matrix with entries bounded by $h^2$. Conditional Jensen bounds their summed entrywise variances by $\sum_i\mathbb E[\|Y_i\|_\infty^4\mathbf1_{\rm retain}]\le C h\beta$. The maximal Bernstein inequality proves \eqref{eq:sharp-corridor}.

Conditional on all $\mathcal F_i$, only retained rows contribute randomness to $Q_j^{\rm emp}$. The sum of their conditional second moments in a coordinate is bounded by $2\sum_i\mathbb E Y_{ij}^2\le C$, and their squares are bounded by $h^2$. Consequently
\[
 \max_j|Q_j^{\rm emp}-\overline V_j|
 \le t=C_m(h\sqrt H+h^2H)
\]
except for conditional probability $C e^{-mH}$. On \eqref{eq:sharp-corridor}, sandwich the sample exit by the two conditional ordinary-sum exits at thresholds $u_f\sqrt{\overline V_j}\pm Cxt$ for each $f=(j,\sigma)\in\mathcal I$. Conditional on these row data, the mean of the ordinary sum is $D$, and its centered retained rows are bounded by $2h$. Write $P_{D,V}$ for the corresponding Gaussian exit at thresholds $u_f\sqrt{\overline V_j}$ for $D+G_{Q_0}$. For small $r$, the standardized signed thresholds of both sandwiches and of this exit lie within $\epsilon_c x$ of $x$. In particular all three exit probabilities for $Q_0$ are at least $e^{-Cz^2}$. Lemma~\ref{lem:local-face}, integrated in the threshold direction, bounds the sandwich errors relative to $P_{D,V}$ by $C zxt$.

On the event in \eqref{eq:sharp-corridor}, the interpolating covariances from $Q_0$ to $Q$ have marginal variances close to one and standardized gap bounded below. The standardized thresholds, including the translation by $D$, remain within the band of Lemma~\ref{lem:local-face} by the choices of $r,K,\rho_c$. Equation~\eqref{eq:band-covariance} therefore bounds the relative covariance error by $C z^2\delta_Q$. For each conditional rectangle with Gaussian exit probability $p$ under $Q$, apply Lemma~\ref{lem:root} and Theorem~1(i) of the companion paper~\cite{onesidedgap} on the replicated array. Centering the retained rows costs at most a factor of two in their envelope, and translation preserves the rectangle class. Since $p\ge e^{-C z^2}$ and $\log(ed)\le x^2/a$, the replicated log dimension satisfies $\log(ed/p)\le C z^2$. The relative error for replacing the retained sum by its Gaussian counterpart is thus at most $Ch [\log(ed/p)]^{3/2}\le Chz^3$. Thus the conditional sample tail differs from $P_{D,V}$ by at most
\begin{equation}\label{eq:sharp-cond-relative}
 C P_{D,V}(h z^3+z^2\delta_Q+zxt)+C e^{-mH}.
\end{equation}
Each error in parentheses is $O(\theta)$ because $z^2\le C H$. We retain the factor $P_{D,V}$ itself until the conditional shifts have been averaged.

To average these shifts, put $U=z(\overline V-\mathbf1)$. Choose a smooth scalar saturation $s$ equal to the identity on $[-rx,rx]$, with range $[-2rx,2rx]$ and derivatives of orders $1,2,3$ bounded by $C,C/x,C/x^2$. Choose $\widetilde s$ of the same type at scale $rz$. Define $F(w,y)$ as the Gaussian exit for the signed standardized coordinates of $G_{Q_0}$ with thresholds
\[
 t_{j,\sigma}(w,y)=
 \frac{u_{(j,\sigma)}\sqrt{1+\widetilde s(y_j)/z}-\sigma s(w_j)}
      {\sqrt{(Q_0)_{jj}}}.
\]
Only $(j,\sigma)\in\mathcal I$ enter this Gaussian exit. All square roots are positive, and every threshold lies in the band $|t_{j,\sigma}-x|\le\epsilon_c x$ globally. On \eqref{eq:sharp-corridor} we have $F(D,U)=P_{D,V}$. Each threshold depends on at most two inputs, with its first three derivatives bounded by constants uniform in $x\ge1$. Applying the chain rule to Lemma~\ref{lem:local-face} now gives
\begin{equation}\label{eq:sharp-self-derivative}
 \sum_{i_1,\ldots,i_j}|\partial_{i_1\cdots i_j}F(w,y)|
 \le C F(w,y) z^j,\qquad 1\le j\le3 .
\end{equation}
In particular $F$ is positive and its logarithm is $Cz$-Lipschitz in maximum norm.

Let $(D^*,U^*)$ be Gaussian with the joint mean and covariance of $(D,U)$. The centered row increments of $(D_i,zV_i)$ have aggregate third envelope moment at most $C\beta$ by conditional Jensen, $zv\le C\varepsilon$, and $\sum_i\mathbb E\|Y_i\|_\infty^3\le C\beta$. Each increment has maximum norm at most $C v\le C'/z$. Lemma~\ref{lem:multiplicative} and \eqref{eq:sharp-self-derivative} therefore imply
\[
 |\log\mathbb E F(D,U)-\log\mathbb E F(D^*,U^*)|\le C\beta z^3.
\]

Translate the Gaussian to zero mean by integrating \eqref{eq:sharp-self-derivative} for the first derivative. The first mean has norm at most $C\beta/v^2$, and the second is zero. Their aggregate cost in log probability is at most $C\theta$. Set the covariance blocks involving $U^*$ to zero by interpolating between the two positive semidefinite joint covariance matrices, keeping $\operatorname{Cov}(D)$ fixed. Every entry of the removed blocks is $O(z\beta+z^2 v\beta)$, by conditional H\"older for $D_i,V_i$ and $\sum_i\mathbb E\|Y_i\|_\infty^4\le C v\beta$. Gaussian covariance differentiation, followed by the Hessian estimate in \eqref{eq:sharp-self-derivative}, bounds the derivative of the log expectation by $C z^2(z\beta+z^2 v\beta)$. Its integral is $O(\beta z^3)=O(\theta)$.

For a centered Gaussian $D_0^*$ with covariance $\operatorname{Cov}(D)$, the probability of $\|D_0^*\|_\infty>rx$ is at most $C e^{-mH}$ by the diagonal variance bound and the choice of $K$. On its complement $F(D_0^*,0)$ is exactly the conditional exit of $D_0^*+G_{Q_0}$ from $A(u)$, with $G_{Q_0}$ independent. This sum has covariance $\operatorname{Cov}(W)$, whose distance from $\Sigma_*$ is at most $C\beta/v$. Applying \eqref{eq:band-covariance} at the original thresholds costs relative error at most $C z^2\beta/v=O(\theta)$. Thus $\mathbb E F(D,U)/p_*=1+O(\theta+e^{-mH}/p_*)$. Integrating \eqref{eq:sharp-cond-relative}, and charging the complement of \eqref{eq:sharp-corridor} its absolute probability, proves \eqref{eq:sharp-output}.

For a singular Gaussian covariance apply the local derivative estimates first to a regularized covariance, with independent coordinate noise added and aggregate variances standardized. The uniform estimates pass to expectations by continuity of the coordinate marginals and bounded convergence. Gaussian covariance interpolation can likewise be regularized at each endpoint in the augmented variables before taking its limit.

\subsection{Restoring observations with large row maxima}

We complete the proof of Theorem~\ref{thm:transition}. Write $\xi_i=X_i/\sqrt n$, $H=H_x$, and $z=1+x$. Choose $v=\varepsilon z/H$, with $\varepsilon$ small enough that the comparison in the preceding subsection also applies with twice this row bound. Mark row $i$ if $Z_i:=\|\xi_i\|_\infty>v$. The number $N$ of marks has mean at most $\lambda:=R_q/v^q=\varepsilon^{-q}\eta$. Take $\eta_0$ sufficiently small that $\lambda$ is small. Conditional on a specified set $J$ of $k$ marks, the remaining rows are independent, each with its own law conditional on $Z_i\le v$.

First determine how much a deleted row can change an exit. For one signed coordinate let $(S_1,Q_1)$ and $(S_2,Q_2)$ be the numerators and sums of squares from the unmarked and marked rows. Since $S_2\le\sqrt{kQ_2}$, Cauchy--Schwarz gives
\[
 \frac{(S_1+S_2)_+^2}{Q_1+Q_2}\le\frac{(S_1)_+^2}{Q_1}+k,
\]
including the zero-denominator convention. With $\delta_c=c/1024$, take $\tau_c=c/2048$. Then $\delta_c+2\tau_c=c/512<\rho_{c/2}=c/384$, so the lowered thresholds remain within the band for the clipped comparison with gap $c/2$. For $k\le\tau_c x^2$ every full-sample exit through a face $f$ implies a remaining-sample exit through that same face at
\[
 b_f^{(k)}=\sqrt{b_f^2-k},\qquad
 0\le b_f-b_f^{(k)}=\frac{k}{b_f+b_f^{(k)}}\le\frac{2k}{x}.
\]
In particular $|b_f^{(k)}-x|\le(\delta_c+2\tau_c)x$ simultaneously for all faces. The same bound thus accommodates different displacements of the upper and lower faces of a single coordinate.

Let $M_J$ be the sum of the conditional raw second-moment matrices of the unmarked rows, and $R_J$ the result of standardizing $M_J$ to unit diagonal. We have
\[
 \|M_J-R\|_{\max}\le C R_q v^{2-q}+k R_q^{2/q},\qquad
 \sum_{i\notin J}\|\E(\xi_i\mid Z_i\le v)\|_\infty\le C R_q v^{1-q}.
\]
Each retention probability is at least $1-\lambda$. The sum of tail second moments is bounded by $R_qv^{2-q}$, and renormalizing retained moments costs at most $C v^2\sum_i\Pp(Z_i>v)$. Each omitted original second moment is at most $R_q^{2/q}$ by Lyapunov's inequality. Centering of the original rows gives the mean bound. For $k\le\tau_c x^2$, the bound on $\|M_J-R\|_{\max}$ is small since $z^2 R_qv^{2-q}\le C\eta$ and $z^2R_q^{2/q}\le C\eta^{2/q}$. Thus $R_J$ has gap at least $c/2$ and differs from $R$ by at most the same order in maximum norm. Coordinate rescaling leaves each self-normalized statistic and all its thresholds unchanged.

After rescaling, the remaining rows are bounded by $2v$, their aggregate third envelope moment is at most $\beta=C R_q v^{3-q}$, and the sum of the norms of their means is at most $C\beta/v^2$. Apply \eqref{eq:sharp-output} with thresholds $b^{(k)}$ and reference $R_J$. The resulting relative error is $O(\eta)$, since $\beta(H/z)^3\le C\eta$. To absorb the exponential remainder use $p_{R_J}(b^{(k)})\ge\phib((1+\delta_c)x)$ and $R_q\ge n^{1-q/2}$, the latter by Lyapunov's and Jensen's inequalities applied to any one standardized coordinate.

The Gaussian probabilities can be compared before averaging over $J$. Along the segment joining $R$ to $R_J$, the diagonal remains one and the gap at least $c/2$. Gaussian covariance differentiation and the threshold Hessian bound in Lemma~\ref{lem:local-face} give
\[
 \left|\log\frac{p_{R_J}(b^{(k)})}{p_R(b^{(k)})}\right|
 \le C z^2\|R_J-R\|_{\max}\le C(\eta+k\eta^{2/q}).
\]
The signs of the faces only change the signs of terms in the spatial Hessian. The entire segment from $b$ to $b^{(k)}$ stays inside the threshold band. Integrating the first derivative bound for $\log p_R$ on that segment gives $p_R(b^{(k)})/p_R(b)\le\exp(Cz k/x)\le e^{C'k}$. Consequently the conditional exit probability when $k=0$ is $p_R(b)(1+O(\eta))$. For $1\le k\le\tau_c x^2$, the conditional full-sample exit is at most $C e^{Ck}p_R(b)$.

Independence of the marks implies $\E[e^{CN}\mathbf1_{N\ge1}]\le C'\lambda$ by the product moment generating function. Finally, $\Pp(N>\tau_c x^2)\le C\lambda p_R(b)$. For bounded $x$ this follows from Markov's inequality and $p_R(b)\ge\phib((1+\delta_c)x)$. For large $x$, take $j=\lfloor\tau_c x^2\rfloor+1$ in $\Pp(N\ge j)\le\lambda^j/j!$. Choosing $\lambda$ sufficiently small in terms of $\tau_c$ gives $\lambda^j\le\lambda\exp(-2x^2)$ for all sufficiently large $x$, which proves the claim. The contribution of $N\ge1$ is therefore $O(\eta p_R(b))$. The event $N=0$ has probability at least $1-\lambda$ and gives a lower bound $p_R(b)(1-O(\eta))$. This proves the theorem.

\subsection{A matching lower bound for both maxima}
\label{sec:matching-transition-lower}

For $2<q\le3$, the transition rate is attained for both maxima, even for centrally symmetric rows and identity correlation. We allow the envelope to grow to determine how it enters both the error and the range. Fix any sequence $B_n\ge1$ and choose $x=x_n\to\infty$ with $x^2\asymp\log d$ and $s=B_n^q n^{1-q/2}x^q\to0$. Put $z=\bar\Phi(x)$ for the positive maximum and $z=2\bar\Phi(x)$ for the absolute maximum. Suppose $dz\to\lambda$ for some $0\le\lambda<\infty$. When $\lambda>0$, this includes each fixed limiting significance level $1-e^{-\lambda}$.

Fix $t>0$. Take independent indicators $I_i$ of mean $s/n$. Independently let $\epsilon_{ij}$ be independent fair signs and form the raw observations
\[
 Y_{ij}=\epsilon_{ij}\bigl(1-I_i+I_i\,t\sqrt n/x\bigr).
\]
Set $X_{ij}=Y_{ij}/\sigma_n$, where $\sigma_n^2=1-s/n+st^2/x^2\to1$. This rescaling leaves each self-normalized statistic unchanged. Distinct coordinates have correlation zero, and the rows are iid within each sample size and centrally symmetric. Since every coordinate in the same row has the same absolute value,
\[
 M_q^q=\frac{1-s/n+t^q B_n^q}{(1-s/n+st^2/x^2)^{q/2}}\asymp B_n^q.
\]
The comparison constants depend only on $t$ and $q$. Conditional on $N=\sum_i I_i$, the coordinate statistics are independent and identically distributed because the common location of the exceptional rows has no effect on their conditional laws.

Let $f(z)=1-(1-z)^d$, so $p_G(x)=f(z)$. When $N=0$, the ratio of either marginal exit probability to $z$ is $1+o(s)$. By the expansion of Wang~\cite[Theorem~1.1]{wang}, the cubic term vanishes for the fair signs and relative remainder $O((1+x)/\sqrt n)=o(s)$ since $s\to0$ implies $x=o(n^{(q-2)/(2q)})$. Strict inequalities follow by taking right limits. By concavity of $f$ and $f(0)=0$ the conditional maximum tail is therefore $p_G(x)(1+o(s))$.

On $N=1$, condition on the exceptional sign in a single column. The remaining $n-1$ signs have variance one, and their normalized sum must exceed one of the thresholds
\[
 y_\pm=x\sqrt{1+\frac{t^2 n}{x^2(n-1)}}\mp\frac{t}{x}\sqrt{\frac n{n-1}}
      =x+\frac{t^2/2\mp t+o(1)}{x}.
\]
The scalar moderate-deviation formula and Mills' ratio give $\Pr(T_j>x\mid N=1)/\bar\Phi(x)\to r(t)$, where
\[
 r(t)=e^{-t^2/2}\cosh(t)<1.
\]
The inequality follows from $\log\cosh(t)<t^2/2$ for $t>0$. Symmetry gives the same ratio for the absolute tail. Thus the ratio of the conditional maximum tail to $p_G(x)$ converges to
\[
 g_\lambda(r(t))=
 \begin{cases}
 (1-e^{-\lambda r(t)})/(1-e^{-\lambda}),&\lambda>0,\\
 r(t),&\lambda=0.
 \end{cases}
\]

For any configuration of the indicators, each conditional statistic is a weighted sum of independent fair signs whose squared weights sum to one. The Gaussian tail comparison of Bentkus and Dzindzalieta~\cite{BD} bounds its one-sided tail by $3.18\bar\Phi(x)$. Symmetry gives twice this bound for the absolute tail. The conditional maximum tail is thus at most $3.18 dz\le C_\lambda p_G(x)$ for all large $n$. Since $\Pr(N=1)=s+O(s^2)$ and $\Pr(N\ge2)=O(s^2)$, the latter configurations contribute $O(s^2)$ in relative units. Consequently, for either maximum,
\[
 \frac{\Pr\{M(T)>x\}}{p_G(x)}-1
 =-\{1-g_\lambda(r(t))\}s+o(s).
\]
The factor $1-g_\lambda(r(t))$ is positive also when $\lambda=0$. Since $s\asymp M_q^q n^{1-q/2}x^q$, the lower bound tracks the envelope even when $B_n\to\infty$.

The same construction exhibits failure at the boundary. Take $s\to s_0\in(0,\infty)$ in place of $s\to0$, retaining $x\to\infty$ and $dz\to\lambda<\infty$. Then $M_q\asymp B_n$ as above, and $x=O(n^{1/6})$ since $q\le3$ and $B_n\ge1$. Given $N=k$ for fixed $k$, condition on the exceptional signs in a column and write $L_k$ for their sum. The remaining standardized sign sum is compared at the threshold
\[
 x\sqrt{1+\frac{kt^2n}{x^2(n-k)}}-
 \frac{tL_k}{x}\sqrt{\frac{n}{n-k}}
 =x+\frac{kt^2/2-tL_k+o(1)}{x}.
\]
Wang's symmetric sign bound and Mills' ratio give conditional marginal tail ratio $e^{-kt^2/2}\E e^{tL_k}=r(t)^k$ in the limit. The corresponding maximum tail ratio thus tends to $g_\lambda(r(t)^k)$. The preceding uniform bound $C_\lambda$ on the conditional maximum ratio and the Poisson limit of $N$ now give
\[
 \frac{\Pr\{M(T)>x\}}{p_G(x)}
 \longrightarrow \E\big[g_\lambda(r(t)^K)\big]<1,
 \qquad K\sim\mathrm{Poisson}(s_0).
\]
The strict inequality follows from $\Pr(K>0)>0$ and $r(t)<1$. Taking $x^2\gtrsim\log n$ places the example in the transition of Corollary~\ref{cor:transition}. Thus relative convergence can fail already when $M_q x\asymp n^{1/2-1/q}$.

\subsection{Nearly opposite coordinates under a one-sided gap}\label{sec:transition-antipodal}

The lower correlation gap has a direct effect in the transition region for the absolute maximum. To see it, take $m=n$ independent columns of fair signs $e_{i\ell}$, and let $I_i$ be independent Bernoulli variables of mean $\nu/n$, independent of the signs, for a fixed small $0<\nu<1/16$. Form $d=2m$ columns in pairs, with raw rows
\[
  X_{i,\ell,\pm}=\pm e_{i\ell}+n^{1/q}(I_i-\nu/n),\quad
  h=n^{1/q-1/2},\quad N=\sum_i I_i,\quad J_n=N-\nu .
\]
For every fixed $q>2$ the $q$th raw row-envelope moment is uniformly bounded. All row variances equal $1+h^2 v_n$, with $v_n=\nu(1-\nu/n)$, and we may divide each column by that common standard deviation. Within a pair the correlation tends to $-1$. Across distinct pairs the correlation is $h^2v_n/(1+h^2v_n)$. Hence the upper correlation gap is uniform.

Choose $x=x_n$ by $2m\bar\Phi(x)=1/\log n$, so $x^2\sim2\log m$. The following estimates also hold if this last right side is any fixed positive constant. Define $U_\ell=\sum_i e_{i\ell}/\sqrt n$ and $p_0(t)=1-(1-2\bar\Phi(t))^m$. Up to the random column norms, the sample event is exactly an exceedance by $\max_\ell|U_\ell|+h|J_n|$. In fact the unstandardized column square sums divided by $n$ differ from one, uniformly in the $2m$ columns, by at most
\[
 h^2\sum_i(I_i-\nu/n)^2+
 2h n^{-1/2}\Big(N+\nu\Big)
 \le C h^2(N+1).
\]
The sample exit is consequently sandwiched at thresholds $x-h|J_n|\pm Cxh^2(N+1)$ for the base maximum $\max_\ell |U_\ell|$, on $N\le \log n$. The probability of the exceptional event is $o(n^{-J})$ for any fixed $J$ by the binomial factorial moment bound.

Conditional on the indicators, the base columns are independent. Their maximum has tail $p_0(t)[1+O((1+x)^3/\sqrt n)]$ at each of these thresholds. This follows from the scalar self-normalized estimate and concavity of $w\mapsto1-(1-w)^m$. The relative error $O((1+x)^3/\sqrt n)$ is $o(hx)$ for fixed $q>2$. On $N\le\log n$ all threshold displacements $s$ satisfy $x|s|=o(1)$ uniformly. The derivative
\[
 |p_0'(t)|=2m\phi(t)(1-2\bar\Phi(t))^{m-1}
\]
has ratio $1+o(1)$ to $|p_0'(x)|$ throughout this interval, by Mills' ratio and boundedness of $2m\bar\Phi(x)$. The denominator contribution $O(xh^2\mathbb E(N+1))$ is $o(h)$. Averaging the sandwiches therefore gives sample exit
\[
 p_0(x)+|p_0'(x)|h\,\mathbb E|J_n|+o(p_0(x)hx).
\]
The Gaussian comparator equals $(\pm Z_\ell+h\sqrt{v_n}Z_0)/\sqrt{1+h^2v_n}$ with all $Z_\ell,Z_0$ independent standard normals. Its absolute maximum therefore equals $(\max_\ell|Z_\ell|+h\sqrt{v_n}|Z_0|)/\sqrt{1+h^2v_n}$. The same expansion, using $|Z_0|\le\log n$, gives Gaussian exit $p_0(x)+|p_0'(x)|h\sqrt{2v_n/\pi}+o(p_0(x)hx)$. Here $|p_0'(x)|/(xp_0(x))\to1$ when $2m\bar\Phi(x)\to0$, and tends to $s/(e^s-1)>0$ when $2m\bar\Phi(x)\to s>0$.

Finally $\mathbb E|J_n|=2\nu(1-\nu/n)^n\to2\nu e^{-\nu}$, which is strictly smaller than $\sqrt{2\nu/\pi}$ for our $\nu$. Hence under the one-sided correlation gap the relative error can have order $x n^{-1/2+1/q}$ in the transition region, even when the Gaussian exit tends to zero. In particular the $q=3$ order is $n^{-1/6}\sqrt{\log n}$. Under the two-sided gap the transition theorem instead gives $O(n^{-1/2}\log^{3/2} n)$. In this example taking the absolute maximum permits the member of each pair whose displacement points outward to determine the exceedance.

\section{Proofs for the Gaussian multiplier bootstrap}\label{app:boot}

The bootstrap proof uses an empirical covariance bound for a sample from a single law. To apply it to observations with different laws, write \(P_i\) for the law of \(X_i\) and draw \(Y_1,\ldots,Y_n\) independently from the mixture \(\bar P:=n^{-1}\sum_i P_i\). The mixture has mean zero and covariance \(R\). Given a finite class \(\mathcal F\) of integrable real functions, write
\[
 D_{\mathcal F}(x_1,\ldots,x_n):=
 \max_{f\in\mathcal F}\left|n^{-1}\sum_{i=1}^n f(x_i)-\bar P f\right|,
 \qquad \bar P f:=\int f\,d\bar P .
\]
The comparison inequality of Montgomery-Smith and Pruss~\cite[Theorem~1]{msp} gives, for an absolute constant \(C\ge1\) and every \(t>0\),
\begin{equation}\label{eq:mixture-transfer}
 \Pp\{D_{\mathcal F}(X_1,\ldots,X_n)\ge Ct\}
 \le C\,\Pp\{D_{\mathcal F}(Y_1,\ldots,Y_n)\ge t\}.
\end{equation}
To see this, apply their inequality in the maximum norm to the vectors \((f(X_i)-\bar P f)_{f\in\mathcal F}\). The average of their laws is the law of \((f(Y_1)-\bar P f)_{f\in\mathcal F}\). Integration gives the corresponding expectation bound.

\begin{proof}[Proof of Theorem~\ref{prop:intrinsic-multiplier}]
Fix a rectangle \(A\) with \(p_A \ge \alpha\) and let \(k := \lfloor 1/p_A \rfloor\). Consider \(k\) conditionally independent draws of the Gaussian multiplier vector given the same sample \(X_1, \ldots, X_n\). Their joint conditional covariance matrix is block diagonal with \(k\) identical empirical blocks. On any subset of representative coordinates, Chernozhukov and Koike~\cite[Proposition~5]{intrinsic} bound the additive Gaussian rectangle error on the replicated space by \(C \Gamma_\alpha\) times the relative covariance discrepancy on those representatives.

When \(a > 0\), standardized contrasts of nearly coincident faces can be large, so we cannot bound \(\Delta_{\mathcal V}(\widehat S, R)\) directly on all \(d\) coordinates. Following the proof of Chernozhukov and Koike~\cite[Theorem~3 and Appendix~D]{intrinsic}, choose a subset of representative coordinates at resolution \(\tau := n^{-2}\), and use that \emph{same} representative set in all \(k\) blocks. For every contrast \(v\) on the representatives with \(\sigma_v>0\), put \(h_v(x):=v^\top x/\sigma_v\), and take \(\mathcal F:=\{h_v,h_v^2\}_v\). Under the mixture, \(\bar P h_v=0\), \(\bar P h_v^2=1\), and the same uniform contrast bounds hold. The representative set and the width \(s_R\) depend only on \(R\). The proof of Lemma~D.1 and the packing estimate in Appendix~D of Chernozhukov and Koike~\cite{intrinsic} therefore bound \(D_{\mathcal F}(Y_1,\ldots,Y_n)\) by \(C_{B,K,a}\eta_n(u)\) outside probability \(2e^{-u}\). Apply~\eqref{eq:mixture-transfer} with the confidence parameter increased by \(\log C\). Since \(u\ge1\), this gives the same bound up to a constant for \(D_{\mathcal F}(X_1,\ldots,X_n)\), with probability at least \(1-2e^{-u}\). This discrepancy bounds the raw relative variance error for each contrast. Centering subtracts the squared sample mean of \(h_v\), which is at most \(D_{\mathcal F}(X_1,\ldots,X_n)^2\). A contrast of zero aggregate variance vanishes in every observation almost surely. Thus both empirical covariance matrices obey the required bound whenever \(\eta_n(u)\) is sufficiently small. Because this event depends only on the original \(d\)-dimensional representatives, it holds simultaneously across all \(k\) blocks and all \(\alpha\).

To restore the discarded coordinates, approximate each discarded coordinate by its signed representative inside each block. Setting \(z := \log k + 2\ell\), the two Gaussian couplings from the proof of Chernozhukov and Koike~\cite[Theorem~3]{intrinsic} show that, outside events of total probability at most \(2 k e^{-z} = 2 n^{-2} e^{-2}\), the maximum displacement between the discarded coordinates and their signed representatives over all \(k\) blocks is at most
\[
 C\bigl\{ \tau (s_R + \sqrt{z}) + K \tau \log^a(e + 1/\tau)(\sqrt{n} + \sqrt{z}) \bigr\}.
\]
By Gaussian anti-concentration on the replicated space, shifting all retained faces by this amount changes the exit probability by at most \(C\sqrt{\Gamma_\alpha}\) times the displacement. Since the smallness assumption on \(\Gamma_\alpha \eta_n(u)\) ensures \(\log k \le n\), both this displacement error and the exceptional probability \(2 k e^{-z}\) are absorbed into \(C_{B,K,a} \Gamma_\alpha \eta_n(u)\).

It remains to incorporate empirical coordinate standardization. Let \(\widehat\Omega := \operatorname{diag}(\widehat\sigma_j)\), where \(\widehat\sigma_j\) is the empirical standard deviation (raw or centered) of coordinate \(j\). Every discarded coordinate differs from its signed representative by at most \(C_a K \tau \log^a(e + 1/\tau)\) almost surely, so combining this with the variance estimates on the representatives gives \(\max_j |\log \widehat\sigma_j| \le C_{B,K,a} \eta_n(u)\) on the same sample event. To compare the standardized multiplier vector \(\widehat\Omega^{-1} G^*_{\text{raw}}\) with \(G\) on \(A^k\), first compare \(G^*_{\text{raw}}\) with \(G\) on the rescaled rectangle \((\widehat\Omega A)^k\) using the bound just proved, and then deform the population thresholds from \(\widehat\Omega A\) back to \(A\) along the path \(b_j(t) := \widehat\sigma_j^t b_j\) (\(0 \le t \le 1\)) on the signed faces. By the weighted first-derivative bound of Chernozhukov and Koike~\cite[Appendix~C]{intrinsic}, this deformation adds at most \(C \Gamma_\alpha \max_j |\log \widehat\sigma_j|\) to the replicated rectangle error. Applying Lemma~\ref{lem:root} completes the proof.
\end{proof}

\begin{proof}[Proof of Theorem~\ref{thm:bridge}]
Write \(U_i := \|X_i\|_\infty\). In the finite-moment case, truncate each observation as a vector by setting
\[
 Y_i := X_i \mathbf{1}_{\{U_i \le \tau\}}, \qquad \tau := \left(\frac{n}{H}\right)^{1/q}.
\] This choice balances the bounded-sum error against the Gaussian perturbation from omitting the tail second moments:
\begin{equation}
 \frac{\tau H^{3/2}}{\sqrt{n}} = H \tau^{1 - q/2}
 = \left(\frac{H^{3q-2}}{n^{q-2}}\right)^{1/(2q)} \le \delta_n.
 \label{eq:bridgescales}
\end{equation} In the bounded case, simply take \(Y_i := X_i\) and \(\tau := B\), omitting all tail terms below. Define the truncated population and empirical second-moment matrices by
\[
 S := \frac{1}{n}\sum_{i=1}^n \E\bigl[Y_i Y_i^\top\bigr], \qquad
 \widehat S := \frac{1}{n}\sum_{i=1}^n Y_i Y_i^\top.
\] When we later multiply \(Y_i\) by symmetric Rademacher signs, each summand is automatically centered, so the second-moment matrices \(S\) and \(\widehat S\) determine the covariances directly.

\medskip
\noindent\emph{Step 1: Justifying covariance substitutions on \(\nu\) copies.}
Let \(1\le\nu\le 2/\alpha\) be an integer and set \(D := \nu d\), so \(\log(e n D) \le C H\). The sign comparison in Step~2 averages over the sample. It therefore suffices to bound the \emph{expected} rectangle error from replacing the full conditional multiplier by its truncated version.

For \(s=1,2\), write \(a_s:=n^{-1}\sum_i\E[U_i^s\mathbf1_{\{U_i>\tau\}}]\). In the finite-moment case, \(a_s\le K\tau^{s-q}\), and in the bounded case both terms vanish. The omitted population second moment \(R-S=n^{-1}\sum_i\E[X_iX_i^\top\mathbf1_{\{U_i>\tau\}}]\) is positive semidefinite, with diagonal entries at most \(a_2\). Within each block, couple \(N(0,S)\) to \(N(0,R)\) by adding an independent Gaussian vector with this residual covariance. Across the \(D\) coordinates, the maximum displacement is at most \(C\sqrt{H a_2}\) outside probability \(O(n^{-2})\). Gaussian rectangle anti-concentration for the full vector, whose marginal variances equal one, bounds the resulting additive error by \(C H\sqrt{a_2}+O(n^{-2})\le C\delta_n\), by the truncation balance~\eqref{eq:bridgescales} in the finite-moment case.

To compare the empirical multipliers, we first control the retained means and second moments. Write \(\bar Y := n^{-1}\sum_i Y_i\). Since the original observations are centered, \(\|\E\bar Y\|_\infty\le a_1\), and since their aggregate coordinate variances equal one, \(n^{-1}\sum_i\E Y_{ij}^4\le \tau^2\). Bernstein's inequality and a union bound now give a sample event \(\mathcal E\) of probability \(1-O(n^{-2})\) on which
\[
 \max_{j\le d}|\widehat S_{jj}-S_{jj}|
 \le C\left(\tau\sqrt{H/n}+\tau^2 H/n\right),\qquad
 \|\bar Y\|_\infty\le C\left(\sqrt{H/n}+\tau H/n\right)+a_1.
\]
Because \(1-a_2\le S_{jj}\le1\), all truncated empirical marginal variances \(\widehat S_{jj}\) are at least \(1/2\) on \(\mathcal E\) when \(\delta_n\) is sufficiently small.

Let \(x_j,y_j\in\R^n\) be the full and truncated sample columns, and let \(P_0\) denote orthogonal projection onto the space perpendicular to the constant vector. Coupling the full and truncated multipliers with the same Gaussian weights expresses their \(j\)th coordinates as inner products of these weights with the vectors
\[
 v_j := P_0x_j/\|P_0x_j\|_2,\qquad w_j:=y_j/\sqrt n
\]
(for the full and truncated statistics, with \(v_j=0\) when \(P_0x_j=0\)). Define \(R_2:=n^{-1}\sum_i U_i^2\mathbf1_{\{U_i>\tau\}}\), so \(\E R_2=a_2\). The triangle inequality and its reverse give
\[
 \|v_j-w_j\|_2
 \le 2\|P_0x_j/\sqrt n-w_j\|_2 + |1-\|w_j\|_2|
 \le 2\sqrt{R_2}+2|\bar Y_j|+|1-\sqrt{\widehat S_{jj}}|.
\]
Here the second inequality uses the contraction of \(P_0\) on \(x_j-y_j\), and the constant component of \(y_j/\sqrt n\) has norm \(|\bar Y_j|\). For the unstandardized raw or centered multiplier \(G^*\) (taking \(v_j := x_j/\sqrt{n}\) or \(P_0 x_j/\sqrt{n}\)), the same bound holds without the \(|1-\sqrt{\widehat S_{jj}}|\) term.

Conditionally on the data, \(\|v_j-w_j\|_2\) is the standard deviation of the difference in coordinate \(j\). A Gaussian union bound over the \(D\) coordinates and anti-concentration for the truncated vector on \(\mathcal E\) bound the conditional rectangle error by \(CH\max_j\|v_j-w_j\|_2+O(n^{-2})\). To take expectations, use \(H\E\sqrt{R_2}\le H\sqrt{a_2}\le C\delta_n\). For the other two terms, the Bernstein bounds on \(\mathcal E\) and \(|1-\sqrt{\widehat S_{jj}}|\le |1-\widehat S_{jj}|\) give
\[
 H\bigl(\|\bar Y\|_\infty+\max_j|1-\sqrt{\widehat S_{jj}}|\bigr)
 \le C H\left(\sqrt{H/n}+\tau H/n +a_1+\tau\sqrt{H/n}+\tau^2 H/n+a_2\right)
 \le C\delta_n .
\]
The last inequality uses the truncation balance~\eqref{eq:bridgescales} in the finite-moment case and fixed \(\tau=B\) in the bounded case. On \(\mathcal E^c\) the probability difference is at most one. Thus the expected error of the empirical substitution is at most \(C\delta_n\) on the replicated space.

\medskip
\noindent\emph{Step 2: Rademacher-sign bridge and second-moment convergence.}
Fix a rectangle \(A\) with \(p_A \ge \alpha\) and let \(k := \lfloor 1/p_A \rfloor\). We apply the covariance substitutions above with \(\nu = k\) and \(\nu = 2k\). Draw independent Rademacher signs \(\epsilon_{ir}\) for \(1 \le i \le n\) and \(1 \le r \le \nu\), independent of the observations, and form the \(\nu\) signed copies
\[
 W^{(r)} := n^{-1/2}\sum_{i=1}^n \epsilon_{ir} Y_i, \qquad 1 \le r \le \nu.
\]
Concatenate \((W^{(1)}, \ldots, W^{(\nu)})\) into a single sum in \(\R^{\nu d}\). Conditional on the data, the summands are independent and centered with envelope \(\tau/\sqrt{n}\), and their sum has covariance \(I_\nu \otimes \widehat S\). On \(\mathcal E\), the standardized envelope is at most \(C\tau/\sqrt{n}\), so the CCKK bounded-sum bound~\eqref{eq:bounded} gives an additive error of at most \(C\delta_n\) for \(\{(W^{(1)}, \ldots, W^{(\nu)}) \in A^\nu\}\) relative to \(N(0, I_\nu \otimes \widehat S)\).

Now view the same concatenated sum \emph{unconditionally}. The \(n\) summands are again independent and centered with the same envelope \(\tau/\sqrt{n}\). Distinct blocks \(r \ne r'\) are uncorrelated because \(\E[\epsilon_{ir}\epsilon_{ir'}] = 0\), so the unconditional covariance matrix is \(I_\nu \otimes S\). (Note that the CCKK theorem requires independence across observations \(i = 1, \ldots, n\), not independence across the \(\nu\) blocks.) Applying the bounded-sum bound~\eqref{eq:bounded} unconditionally therefore gives an additive error of at most \(C\delta_n\) for \(\{(W^{(1)}, \ldots, W^{(\nu)}) \in A^\nu\}\) relative to \(N(0, I_\nu \otimes S)\).

Write \(F := 1 - p_A\) and \(\widehat F := 1 - \widehat p_A\). Because all probability differences are bounded by \(1\), combining Step~1 with the conditional and unconditional comparisons of \((W^{(1)}, \ldots, W^{(\nu)}) \in A^\nu\) and taking expectations via the tower property yields
\[
 \bigl|\E[\widehat F^\nu] - F^\nu\bigr| \le C\delta_n
 \qquad \text{for } \nu = k \text{ and } \nu = 2k.
\]
Expanding the square gives \(\E[(\widehat F^k - F^k)^2] = \E[\widehat F^{2k}] - 2 F^k \E[\widehat F^k] + F^{2k} \le C'\delta_n\). For any \(0 < \varepsilon \le 1/2\), Lemma~\ref{lem:root} ensures that \(|\widehat F^k - F^k| \le \varepsilon/16\) implies \(|\widehat p_A / p_A - 1| \le \varepsilon\). Applying Chebyshev's inequality therefore yields
\[
 \Pp_P\!\left(\left|\frac{\widehat p_A}{p_A} - 1\right| > \varepsilon\right)
 \le \Pp_P\bigl(|\widehat F^k - F^k| > \varepsilon/16\bigr)
 \le \frac{256}{\varepsilon^2}\,\E[(\widehat F^k - F^k)^2]
 \le \frac{C''}{\varepsilon^2}\,\delta_n,
\]
proving both finite-sample bounds. Finally, under the corresponding sampling assumptions, pairing this concentration bound with Theorem~\ref{thm:bounded-ordinary}, Theorem~\ref{prop:bounded}, or Theorem~\ref{thm} replaces \(p_A\) by \(\Pp_P(W \notin A)\) or \(\Pp_P(T \notin A)\).
\end{proof}

\begin{proof}[Proof of Theorem~\ref{prop:bootstrap-psi}]
The key ingredient that allows truncation at \(\ell^{1/\gamma}\) rather than \(H^{1/\gamma}\) is a conditional tail bound showing that Gaussian multipliers stay of order \(\sqrt{\ell}\) even when a linear Gaussian vector exits a rare rectangle.

\medskip
\noindent\emph{Step 1: Conditional multiplier bound via exponential tilting.}
Let \(Z_j := \sum_{i=1}^n a_{ij} e_i\) be a centered Gaussian vector with unit marginal variances, where \(e_1, \ldots, e_n\) are independent standard normals, and set \(a_{\max} := \max_{i,j} |a_{ij}|\). Write the rectangle exit in signed coordinates as \(E := \{\exists j : Z_j > b_j\}\), where \(|b_j| \le v\). For any \(t \ge 0\), moving every threshold inward by \(t\) decreases each normal cumulative hazard \(\Lambda(b_j)\) by at most \(C(1 + v) t\), so Lemma~\ref{lem:rect-hazard} increases the exit probability by at most a factor of \(\exp\{C(1 + v) t\}\).

Now fix an index \(i\), a sign \(\pm\), and a tilting parameter \(s \ge 0\). Completing the square in the standard normal density shows that multiplying by \(e^{\pm s e_i - s^2/2}\) tilts the distribution of \(e_i\) from \(N(0, 1)\) to \(N(\pm s, 1)\) while leaving the other multipliers unchanged. This mean shift moves each coordinate \(Z_j\) by \(\pm s a_{ij}\), which has magnitude at most \(s a_{\max}\). Therefore,
\[
 \Pp(\pm e_i > u, E)
 \le e^{-s u} \E\bigl[e^{\pm s e_i} \mathbf{1}_E\bigr]
 = e^{-s u + s^2/2}\,\Pp(E_{\text{tilted}})
 \le \exp\bigl\{-s u + s^2/2 + C(1 + v) s a_{\max}\bigr\}\,\Pp(E).
\]
Dividing by \(\Pp(E)\), setting \(u := C_0\sqrt{\ell}\) and \(s := u/2\), and summing over \(i = 1, \ldots, n\) and both signs shows that whenever \((1 + v) a_{\max} = o(1)\) and \(C_0\) is large enough, \(\Pp(\max_i |e_i| > u \mid E) \to 0\). The same argument applies to any slightly displaced rectangle.

\medskip
\noindent\emph{Step 2: Truncating at \(\tau = C_{K,\gamma} \ell^{1/\gamma}\) and applying the sign bridge.}
Set the truncation cutoff \(\tau := C_{K,\gamma} \ell^{1/\gamma}\), and split each entry into \(Y_{ij} := X_{ij}\mathbf{1}_{\{|X_{ij}| \le \tau\}}\) and \(D_{ij} := X_{ij} - Y_{ij}\). Because \(\gamma \ge 1\), setting \(s_1 := \tau^{\gamma - 1} / (2 K^\gamma)\) gives \(s_1 |X_{ij}| \le |X_{ij}|^\gamma / (2 K^\gamma)\) whenever \(|X_{ij}| > \tau\). Choosing \(C_{K,\gamma}\) large enough, the marginal \(\psi_\gamma\) assumption gives
\[
 \max_{i,j} \E\exp\bigl(s_1 |D_{ij}|\bigr) \le 1 + C n^{-8}, \qquad
 \max_{i,j} \E D_{ij}^2 \le C_{K,\gamma} n^{-6}.
\]

Because the observations are independent and \(s_1 \ge c_{K,\gamma} \ell^{1 - 1/\gamma} \ge c_{K,\gamma}\), a Chernoff bound on \(\sum_i |D_{ij}|\) and a union bound over all \(d\) coordinates and \(n\) observations show that, with probability tending to \(1\),
\[
 \max_{1 \le j \le d} \sum_{i=1}^n |D_{ij}| \le C_{K,\gamma} H \ell^{1/\gamma - 1}, \qquad
 \max_{i,j} |X_{ij}| \le C_{K,\gamma} H^{1/\gamma}.
\]
From these bounds we also obtain that \(\max_j n^{-1}\sum_{i=1}^n D_{ij}^2 \le C_{K,\gamma} H^{1 + 1/\gamma} / n\). Applying Bernstein's inequality to the bounded squares \(Y_{ij}^2\) (each at most \(\tau^2\)) and combining with the remainder bound shows that all raw and truncated empirical marginal variances stay within \(\kappa\) of \(1\) on an event of probability tending to \(1\), where
\[
 \kappa := C_{K,\gamma}\left( \sqrt{\frac{H}{n}} + \frac{\ell^{2/\gamma} H}{n} + \frac{H^{1 + 1/\gamma}}{n} + n^{-6} \right).
\]
In the range \(H = o\bigl(n^{1/3}/\ell^{2/(3\gamma)}\bigr)\), we have \(H \kappa = o(1)\) because \(\gamma \ge 1\) ensures both \(H^{2 + 1/\gamma} \le H^3 = o(n)\) and \(\ell^{2/\gamma} H^2 = o(n)\).

Now apply the Rademacher-sign bridge from the proof of Theorem~\ref{thm:bridge} to the truncated array \(Y_{ij}\), which has envelope \(C_{K,\gamma} \ell^{1/\gamma}\) and aggregate second-moment matrix \(S := n^{-1}\sum_{i=1}^n \E[Y_i Y_i^\top]\). Because the Rademacher signs center each summand, the truncated variables \(Y_{ij}\) need not have mean zero. Their aggregate marginal second moments differ from \(1\) by \(O_{K,\gamma}(n^{-6})\), and on the replicated array of dimension \(kd\), the bounded-sum comparison error~\eqref{eq:bounded} is \(O_{K,\gamma}\bigl(\ell^{1/\gamma} H^{3/2}/\sqrt{n}\bigr) = o(1)\). Coupling the population Gaussian vectors for \(Y\) and \(X\) via the joint second moments of \((Y_i, X_i)\) gives coordinate differences of variance at most \(C_{K,\gamma} n^{-6}\), so their maximum difference is \(O(n^{-3}\sqrt{H})\) outside an event of probability \(o(\alpha)\). The Gaussian face-shift bound transfers the truncated population target to \(G\), showing that the conditional raw multiplier exit probability for \(Y\) estimates \(p_A\) to relative error \(o_\Pp(1)\).

\medskip
\noindent\emph{Step 3: Restoring the tail \(D_{ij}\), standardization, and centering.}
From this point on, condition on the sample and couple the multiplier vectors for \(X\) and \(Y\) using the \emph{same} normal weights \(e_1, \ldots, e_n\). On the event \(\{\max_i |e_i| \le C_0\sqrt{\ell}\}\), the raw multiplier sums for \(X\) and \(Y\) differ in every coordinate by at most
\[
 n^{-1/2}\max_{1 \le j \le d} \sum_{i=1}^n |e_i|\,|D_{ij}|
 \le C_{K,\gamma} H \frac{\ell^{1/\gamma - 1/2}}{\sqrt{n}}.
\]
As in Step~3 of Appendix~\ref{app:finite}, we may restrict to signed thresholds satisfying \(|b_j| \le v := C\sqrt{H}\), since any face below \(-v\) drives both exit probabilities to \(1\) while dropping faces above \(v\) changes either exit probability by \(o(\alpha)\) by marginal Gaussian bounds. Standardizing a raw empirical multiplier vector by its empirical standard deviation moves each retained threshold by \(O(v \kappa)\).

For both standardized empirical multiplier vectors, the largest multiplier coefficient \(a_{\max} = \max_{i,j}|a_{ij}|\) is \(O_{K,\gamma}(H^{1/\gamma}/\sqrt{n})\), so \((1 + v) a_{\max} = O_{K,\gamma}(H^{1/2 + 1/\gamma}/\sqrt{n}) = o(1)\) since \(\gamma \ge 1\). Step~1 therefore shows that the event \(\{\max_i |e_i| > C_0\sqrt{\ell}\}\) has probability \(o(1)\) times the exit probability for either vector. Sandwiching the \(X\)-exit between the \(Y\)-exits at thresholds shifted by \(\pm\{C_{K,\gamma} H \ell^{1/\gamma - 1/2}/\sqrt{n} + O(v\kappa)\}\) changes the relative probability by \(o(1)\), because
\[
 (1 + v)\bigl\{C_{K,\gamma} H \ell^{1/\gamma - 1/2}/\sqrt{n} + O(v\kappa)\bigr\} = o(1).
\]
This sandwiching argument establishes the result for the raw empirical covariance, both before and after coordinate standardization.

Finally, to pass from the raw empirical covariance to the centered empirical covariance, note that the raw covariance equals the centered covariance plus \(\bar X \bar X^\top\). We can therefore couple the two conditional Gaussian vectors by adding the independent rank-one vector \(Z \bar X\), where \(Z \sim N(0, 1)\). By Bernstein's inequality, \(\|\bar X\|_\infty = O_\Pp(\sqrt{H/n} + H/n)\). Since \(|Z| \le C\sqrt{H}\) outside a set of conditional probability \(o(\alpha)\), the resulting threshold shift costs \(O_\Pp(H\|\bar X\|_\infty) = o_\Pp(1)\) in relative probability. Centering changes the marginal variances by at most \(\|\bar X\|_\infty^2\), which is already absorbed into \(\kappa\).
\end{proof}


\begin{thebibliography}{34}\small\setlength{\itemsep}{1pt}\setlength{\parskip}{0pt}
\bibitem{br17} R.~F. Barber and A. Ramdas (2017). The \(p\)-filter: Multilayer false discovery rate control for grouped hypotheses. \emph{Journal of the Royal Statistical Society, Series B} 79, 1247--1268.
\bibitem{bcch12} A. Belloni, D. Chen, V. Chernozhukov and C. Hansen (2012). Sparse models and methods for optimal instruments with an application to eminent domain. \emph{Econometrica} 80, 2369--2429.
\bibitem{bh95} Y. Benjamini and Y. Hochberg (1995). Controlling the false discovery rate: A practical and powerful approach to multiple testing. \emph{Journal of the Royal Statistical Society, Series B} 57, 289--300. [doi:10.2307/2346101].
\bibitem{bbbz13} R. Berk, L. Brown, A. Buja, K. Zhang and L. Zhao (2013). Valid post-selection inference. \emph{Annals of Statistics} 41, 802--837. [doi:10.1214/12-AOS1077].
\bibitem{bnr20} G. Blanchard, P. Neuvial and E. Roquain (2020). Post hoc confidence bounds on false positives using reference families. \emph{Annals of Statistics} 48, 1281--1303. [doi:10.1214/19-AOS1847].
\bibitem{chang} W. Chang, K. Takatsu, K. Urban and A.~K. Kuchibhotla (2025). The Berry--Esseen bound for high-dimensional self-normalized sums. [arXiv:2501.08979].
\bibitem{cck13} V.~Chernozhukov, D.~Chetverikov and K.~Kato (2013). Gaussian approximations and multiplier bootstrap for maxima of sums of high-dimensional random vectors. \emph{Annals of Statistics} 41, 2786--2819. [doi:10.1214/13-AOS1161].
\bibitem{cck} V. Chernozhukov, D. Chetverikov and K. Kato (2015). Comparison and anti-concentration bounds for maxima of Gaussian random vectors. \emph{Probability Theory and Related Fields} 162, 47--70. [doi:10.1007/s00440-014-0565-9].
\bibitem{cckmi} V.~Chernozhukov, D.~Chetverikov and K.~Kato (2019). Inference on causal and structural parameters using many moment inequalities. \emph{Review of Economic Studies} 86, 1867--1900. [doi:10.1093/restud/rdy065].
\bibitem{cckk22} V.~Chernozhukov, D.~Chetverikov, K.~Kato and Y.~Koike (2022). Improved central limit theorem and bootstrap approximations in high dimensions. \emph{Annals of Statistics} 50, 2562--2586. [doi:10.1214/22-AOS2193].
\bibitem{cckk23} V. Chernozhukov, D. Chetverikov, K. Kato and Y. Koike (2023). High-dimensional data bootstrap. \emph{Annual Review of Statistics and Its Application} 10, 427--449. [doi:10.1146/annurev-statistics-040120-022239].
\bibitem{cckk} V. Chernozhukov, D. Chetverikov, K. Kato and Y. Koike (2026). Sharp high-dimensional Gaussian approximations over rectangles without covariance restrictions. [arXiv:2611.21474], 12 December revision.
\bibitem{intrinsic} V. Chernozhukov and Y. Koike (2026). Intrinsic geometry for Gaussian concentration, bootstrap and approximations. Working paper.
\bibitem{das} D. Das (2024). Central limit theorem and near classical Berry--Esseen rate for self normalized sums in high dimensions. \emph{Bernoulli} 30, 278--303. [doi:10.3150/23-BEJ1597].
\bibitem{dl} D. Das and S. Lahiri (2025). Necessary and sufficient conditions for high dimensional central limit theorem under moment conditions. [arXiv:2512.22312], revised 21 November 2026.
\bibitem{dg08} F. Dudbridge and A. Gusnanto (2008). Estimation of significance thresholds for genomewide association scans. \emph{Genetic Epidemiology} 32, 227--234. [doi:10.1002/gepi.20297].
\bibitem{fhy} J.~Fan, P.~Hall and Q.~Yao (2007). To how many simultaneous hypothesis tests can normal, Student's \(t\) or bootstrap calibration be applied? \emph{Journal of the American Statistical Association} 102, 1282--1288. [doi:10.1198/016214507000000969].
\bibitem{fs08} D.~P. Foster and R.~A. Stine (2008). \(\alpha\)-investing: A procedure for sequential control of expected false discoveries. \emph{Journal of the Royal Statistical Society, Series B} 70, 429--444.
\bibitem{gs11} J.~J. Goeman and A. Solari (2011). Multiple testing for exploratory research. \emph{Statistical Science} 26, 584--597. [doi:10.1214/11-STS356].
\bibitem{jm18} A. Javanmard and A. Montanari (2018). Online rules for control of false discovery rate and false discovery exceedance. \emph{Annals of Statistics} 46, 526--554. [doi:10.1214/17-AOS1559].
\bibitem{jsw} B.-Y. Jing, Q.-M. Shao and Q. Wang (2003). Self-normalized Cram\'er-type large deviations for independent random variables. \emph{Annals of Probability} 31, 2167--2215. [doi:10.1214/aop/1068646382].
\bibitem{kock26} A.~B. Kock (2026). A sharp dimension barrier for uniform Gaussian approximations. [arXiv:2611.27777], 20 November.
\bibitem{msp} S. Montgomery-Smith and A. R. Pruss (2001). A comparison inequality for sums of independent random variables. \emph{Journal of Mathematical Analysis and Applications} 254, 35--42.

\bibitem{kc} A.~K. Kuchibhotla and A. Chakrabortty (2022). Moving beyond sub-Gaussianity in high-dimensional statistics: Applications in covariance estimation and linear regression. \emph{Information and Inference: A Journal of the IMA} 11, 1389--1456.
\bibitem{kmb} A.~K. Kuchibhotla, S. Mukherjee and D. Banerjee (2021). High-dimensional CLT: Improvements, non-uniform extensions and large deviations. \emph{Bernoulli} 27, 192--217. [doi:10.3150/20-BEJ1233].
\bibitem{lr05} E.~L. Lehmann and J.~P. Romano (2005). Generalizations of the familywise error rate. \emph{Annals of Statistics} 33, 1138--1154. [doi:10.1214/009053605000000084].
\bibitem{ls14} W. Liu and Q.-M. Shao (2014). Phase transition and regularized bootstrap in large-scale \(t\)-tests with false discovery rate control. \emph{Annals of Statistics} 42, 2003--2025. [doi:10.1214/14-AOS1249].
\bibitem{lm} M.~E. Lopes and R. Masini (2026). High-dimensional Gaussian and bootstrap approximation: Near \(1/\sqrt n\) rates with general covariance. [arXiv:2611.17923].
\bibitem{pyad08} I. Pe'er, R. Yelensky, D. Altshuler and M.~J. Daly (2008). Estimation of the multiple testing burden for genomewide association studies of nearly all common variants. \emph{Genetic Epidemiology} 32, 381--385. [doi:10.1002/gepi.20303].
\bibitem{qcs} J. Qiu, S.~X. Chen and Q.-M. Shao (2025). Self-normalized Cram\'er type moderate deviation theorem for Gaussian approximation. \emph{Annals of Statistics} 53, 1319--1346. [doi:10.1214/25-AOS2507].
\bibitem{rw07} J.~P. Romano and M. Wolf (2007). Control of generalized error rates in multiple testing. \emph{Annals of Statistics} 35, 1378--1408. [doi:10.1214/009053606000001622].
\bibitem{shao99} Q.-M.~Shao (1999). A Cram\'er type large deviation result for Student's \(t\)-statistic. \emph{Journal of Theoretical Probability} 12, 385--398. [doi:10.1023/A:1021626127372].
\bibitem{sz} Z.-Y. Su and Y.-K. Zhao (2026). Sharp high-dimensional self-normalized central limit theorems. [arXiv:2611.31060], 23 November.
\bibitem{tr21} J. Tian and A. Ramdas (2021). Online control of the familywise error rate. \emph{Statistical Methods in Medical Research} 30, 976--993.
\bibitem{wang} Q. Wang (2005). \href{https://emis.de/ft/42273}{Limit theorems for self-normalized large deviation}. \emph{Electronic Journal of Probability} 10, 1260--1285.
\bibitem{BD} V. K. Bentkus and D. Dzindzalieta (2015). \href{https://doi.org/10.3150/14-BEJ603}{A tight Gaussian bound for weighted sums of Rademacher random variables}. \emph{Bernoulli} 21, 1231--1237.
\bibitem{wu} W.~B.~Wu (2026). A counterexample to Gaussian approximation for maxima of self-normalized sums. [Preprint].
\bibitem{onesidedgap} \emph{High-dimensional Gaussian approximation over rectangles under a pairwise correlation gap}. Working draft V4, 1 December 2026.
\bibitem{lsw11} T.~L. Lai, Q.-M. Shao and Q. Wang (2011). Cram\'er type moderate deviations for Studentized \(U\)-statistics. \emph{ESAIM: Probability and Statistics} 15, 168--179. [doi:10.1051/ps/2009014].
\bibitem{cck17sets} V. Chernozhukov, D. Chetverikov and K. Kato (2017). Central limit theorems and bootstrap in high dimensions. \emph{Annals of Probability} 45, 2309--2352. [doi:10.1214/16-AOP1113].
\end{thebibliography}
\end{document}